\documentclass[11pt,a4paper,reqno]{amsart}
\usepackage[T1]{fontenc}
\usepackage{lmodern}
\usepackage{amssymb,mathtools,mathrsfs}
\usepackage[expansion=false]{microtype}
\usepackage[a4paper,textwidth=150mm,textheight=232mm,centering,
            headheight=13pt,headsep=15pt,footskip=24pt]{geometry}
\usepackage{array,booktabs,enumitem,graphicx,caption}
\usepackage{tikz}
\usetikzlibrary{arrows.meta,positioning}
\definecolor{linkblue}{gray}{.18}
\definecolor{tabred}{gray}{.18}
\usepackage[hidelinks,bookmarksnumbered,bookmarksdepth=2]{hyperref}

\makeatletter
\renewcommand{\l@section}{\@tocline{1}{3pt}{1pc}{}{}}

\renewcommand{\section}{\@startsection{section}{1}{\z@}%
  {-1.12\linespacing\@plus.3\linespacing\@minus.15\linespacing}%
  {0.52\linespacing}%
  {\normalfont\fontsize{14}{17}\selectfont\bfseries
   \let\@secnumfont\bfseries\raggedright}}
\renewcommand{\subsection}{\@startsection{subsection}{2}{\z@}%
  {-0.8\linespacing\@plus.2\linespacing\@minus.1\linespacing}%
  {0.32\linespacing}%
  {\normalfont\fontsize{12}{14.5}\selectfont\bfseries
   \let\@secnumfont\bfseries\raggedright}}
\makeatother
\AtBeginEnvironment{thebibliography}{\clearpage}
\AtBeginDocument{\lefthyphenmin=2\relax\righthyphenmin=3\relax}
\AtBeginEnvironment{table}{}
\setlist{itemsep=3pt,topsep=5pt}
\numberwithin{equation}{section}
\usepackage{needspace}
\newif\ifSeparateLemmaHeads
\SeparateLemmaHeadsfalse
\newtheoremstyle{displayhead}
  {}{}{\itshape}{}{\bfseries}{}{\newline}{}
\theoremstyle{displayhead}
\newtheorem{maintheorem}{Main Theorem}

\newtheorem{theorem}{Theorem}[section]
\ifSeparateLemmaHeads\else\theoremstyle{plain}\fi
\newtheorem{lemma}[theorem]{Lemma}
\newtheorem{proposition}[theorem]{Proposition}
\newtheorem{corollary}[theorem]{Corollary}
\BeforeBeginEnvironment{maintheorem}{\Needspace{10\baselineskip}}
\BeforeBeginEnvironment{theorem}{\Needspace{6\baselineskip}}
\ifSeparateLemmaHeads
  \newcommand{\ResultHeadRoom}{4.5\baselineskip}
\else
  \newcommand{\ResultHeadRoom}{4\baselineskip}
\fi
\BeforeBeginEnvironment{lemma}{\Needspace{\ResultHeadRoom}}
\BeforeBeginEnvironment{proposition}{\Needspace{\ResultHeadRoom}}
\BeforeBeginEnvironment{corollary}{\Needspace{\ResultHeadRoom}}
\theoremstyle{definition}
\newtheorem{definition}[theorem]{Definition}
\newtheorem{example}[theorem]{Example}
\newtheorem{problem}[theorem]{Open Problem}
\theoremstyle{remark}
\newtheorem{remark}[theorem]{Remark}

\newcommand{\Q}{\mathbb Q}
\newcommand{\Z}{\mathbb Z}
\newcommand{\N}{\mathbb N}
\newcommand{\cS}{\mathcal S}
\newcommand{\cR}{\mathcal R}
\newcommand{\cI}{\mathcal I}
\newcommand{\cW}{\mathcal W}
\newcommand{\wt}{\operatorname{wt}}
\newcommand{\ch}{\operatorname{ch}}

\newcommand{\Hess}{\operatorname{Hess}}
\newcommand{\Sym}{\operatorname{Sym}}
\newcommand{\sort}{\operatorname{sort}}
\newcommand{\eps}{\varepsilon}
\newcommand{\ind}{\mathbf 1}
\DeclareMathOperator{\Ad}{Ad}

\newcommand{\R}{\mathbb R}
\newcommand{\cC}{\mathcal C}
\newcommand{\cE}{\mathcal E}
\newcommand{\cF}{\mathcal F}

\newcommand{\cV}{\mathcal V}
\newcommand{\cH}{\mathcal H}

\newcommand{\asc}{\operatorname{asc}}
\newcommand{\id}{\mathrm{id}}
\newcommand{\sgn}{\operatorname{sgn}}

\newcommand{\an}{\mathrm{anc}}
\newcommand{\ee}{\varepsilon}

\newcommand{\bk}{\mathbf k}
\newcommand{\one}{\mathbf 1}
\newcommand{\coef}[1]{[x_{#1}]}

\newcommand{\inv}{\operatorname{inv}}

\newcommand{\mult}{\operatorname{mult}}
\newcommand{\cA}{\mathcal A}

\allowdisplaybreaks[1]
\newcommand{\ManuscriptAuthor}{Hyeondeok Jeong and Seung Jin Lee}
\hypersetup{pdftitle={hh-positivity for regular semisimple Hessenberg varieties of type C},
pdfauthor={\ManuscriptAuthor},pdfsubject={Algebraic combinatorics},
pdfkeywords={hh-positivity, Hessenberg variety, dot action, chromatic quasisymmetric function, signed permutation, modular law, quantum torus}}
\title[$hh$-positivity for type $C$ Hessenberg varieties]
  {$hh$-positivity for regular semisimple\\ Hessenberg varieties of type $C$}
\author{Hyeondeok Jeong}
\author{Seung Jin Lee}
\date{December 31, 2026}

\begin{document}
\begin{abstract}
We prove \(hh\)-positivity for the graded Frobenius characteristic of
the dot action on the cohomology of regular semisimple Hessenberg
varieties of type~\(C_n\). In its expansion in products
\(h_\lambda[X]h_\mu[Y]\) of complete homogeneous symmetric functions,
every coefficient lies in \(\mathbb N[q]\). For ideals containing
only difference roots, setting \(Y=0\) recovers \(h\)-positivity in type~\(A\).

Using reflected colorings, we express these coefficients as signed
sums over pairs of decreasing path covers. To obtain a cancellation-free
formula, we extend OpenAI's quantum torus method to natural unit interval
graphs with a marked final segment. The coefficient of
\(q^d h_\lambda[X]h_\mu[Y]\) counts the admissible signed permutations
of degree \(d\) to which our rule assigns the bipartition \((\lambda,\mu)\).
The basic and 4T relations generate all linear relations
among these characters over \(\mathbb Q(q)\) and, at \(q=1\), over~\(\mathbb Q\).
\end{abstract}
\maketitle
\tableofcontents
\clearpage

\section{Introduction}\label{sec:introduction}
In a preprint dated September~24, 2026, OpenAI~\cite[Theorem~1.1]{OAI}
proved that the chromatic quasisymmetric function of every natural
unit interval graph is \(e\)-positive over \(\N[q]\), resolving the
positivity part of a conjecture of Shareshian and
Wachs~\cite[Conjecture~1.3]{SW}. Explicitly, for such a graph \(G\)
on \([n]\),
\[
 \chi_G[Z;q]=\sum_{\lambda\vdash n}a_\lambda(q)\,e_\lambda[Z],
 \qquad a_\lambda(q)\in\N[q],
\]
where \(e_\lambda=\prod_i e_{\lambda_i}\) is a product of elementary
symmetric functions and \(\N=\{0,1,2,\ldots\}\).

Let \(\Hess_G^A\) be the regular semisimple Hessenberg variety of
type~\(A_{n-1}\) associated with \(G\). Shareshian and
Wachs~\cite[Conjecture~1.4]{SW} conjectured that \(\omega\chi_G\)
is the graded Frobenius characteristic of Tymoczko's dot action.
Brosnan and Chow~\cite{BC} proved this conjecture, and
Guay-Paquet~\cite{GPHopf} gave a second proof. Since \(\omega\) sends
\(e_r\) to the complete homogeneous symmetric function \(h_r\), we obtain
\[
 H_G[Z;q]
 =\sum_{d\ge0}q^d\ch H^{2d}(\Hess_G^A;\Q)
 =\omega\chi_G[Z;q]
 =\sum_{\lambda\vdash n}a_\lambda(q)\,h_\lambda[Z].
\]
Thus \(H_G\) is \emph{\(h\)-positive} in every degree.
Equivalently, \(H^{2d}(\Hess_G^A;\Q)\) is a direct sum of Young
permutation modules, with \([q^d]a_\lambda(q)\) copies of
\(\Q[\mathfrak S_n/\mathfrak S_\lambda]\) for
\(\mathfrak S_\lambda=\prod_i\mathfrak S_{\lambda_i}\).

At \(q=1\), \(\chi_G\) is Stanley's chromatic symmetric function.
The Stanley--Stembridge conjecture asserts its \(e\)-positivity for
incomparability graphs of \((3+1)\)-free posets~\cite[Conjecture~1.1]{SW}.
Hikita~\cite{Hikita} proved the conjecture using Guay-Paquet's reduction
to unit interval graphs. For natural unit interval graphs, this gives
\(a_\lambda(1)\ge0\), while graded \(e\)-positivity gives
\([q^d]a_\lambda(q)\ge0\) for every \(d\).

\subsection{The two-alphabet problem in type \texorpdfstring{\(C\)}{C}}
Combinatorial formulas for the full graded character are less well
understood outside type~\(A\). We prove \emph{\(hh\)-positivity} in
type~\(C_n\), which is stronger than the \(h\)-positivity of \(H_G\).

The irreducible representations \(V^{\lambda,\mu}\) of the signed
permutation group \(W_n=W(C_n)\) are indexed by bipartitions
\((\lambda,\mu)\) of \(n\). We use the convention
\(\ch V^{\lambda,\mu}=s_\lambda[X]s_\mu[Y]\), where \(X\) and \(Y\)
correspond to the trivial and nontrivial characters of \(\mathbb Z/2\),
respectively.

Let \(\Hess_I\) be the regular semisimple Hessenberg variety associated
with a lower ideal \(I\subseteq\Phi^+=\Phi^+(C_n)\). The dot action on its
cohomology has graded Frobenius characteristic
\[
 F_I^C[X,Y;q]
 =\sum_{d\ge0}q^d\ch H^{2d}(\Hess_I;\Q)
 =\sum_{|\lambda|+|\mu|=n} b^I_{\lambda,\mu}(q)\,h_\lambda[X]h_\mu[Y].
\]
By \(hh\)-positivity we mean that \(b^I_{\lambda,\mu}(q)\in\N[q]\)
for every bipartition \((\lambda,\mu)\) of \(n\).

For a natural unit interval graph \(G\), the lower ideal
\(I_G=\{e_i-e_j:i<j,\,ij\in E(G)\}\) omits \(2e_n\).
Proposition~\ref{geom:levi} with \(k=n\) gives \(F_{I_G}^C[X,Y;q]=H_G[X+Y;q]\).
Setting \(Y=0\) recovers \(H_G[X;q]\) with \(a_\lambda(q)=b^{I_G}_{\lambda,\varnothing}(q)\).

In 2024, the second author formulated the \(hh\)-positivity conjecture
for type~\(C\) and privately shared it with D.~Lee.
Lesnevich~\cite[Question~A.4]{Lesnevich} asked whether it holds
and proved the degree-one case. Brosnan, Hong, and
Lee~\cite[Conjecture~9.3(1)]{BHL} conjectured positivity and unimodality.
Brosnan, Hong, D.~Lee, and E.~Lee~\cite[Theorems~A and~C, Corollary~5.9]{BHLL}
computed the characters for abelian Hessenberg spaces and proved
both assertions for two families.

Our proof has two parts. First, we express \(F_I^C\) via reflected
colorings and derive a signed formula for \(b^I_{\lambda,\mu}(q)\)
using pairs of decreasing path covers. Second, we extend OpenAI's
quantum torus method to natural unit interval graphs with a marked
final segment. This yields a cancellation-free formula indexed by
signed permutations and proves \(hh\)-positivity.

\Needspace{6\baselineskip}
To state the positive formula, define two statistics on \(g\in W_n\) by
\begin{equation}\label{eq:wstats}
\begin{aligned}
 D_I(g)&=\{1\le j<n:g^{-1}(e_j-e_{j+1})\in\Phi^+\setminus I\},\\
 d_I(g)&=\#\{\beta\in I:g\beta\in-\Phi^+\}.
\end{aligned}
\end{equation}
We call \(g\) \emph{admissible} if \(D_I(g)=\varnothing\)
and call \(d_I(g)\) its degree.

\begin{maintheorem}[Signed permutation formula]\label{main:witness}
For every \(I\), a deterministic finite rule assigns a bipartition
\((\lambda(g),\mu(g))\) of \(n\) to each \(g\in W_n\) with
\(D_I(g)=\varnothing\) so that
\begin{equation}\label{signed}
 F_I^C[X,Y;q]=
 \sum_{\substack{g\in W_n\\D_I(g)=\varnothing}}
 q^{d_I(g)}h_{\lambda(g)}[X]h_{\mu(g)}[Y].
\end{equation}
The rule can be evaluated on a single input without a table of the final coefficients.
\end{maintheorem}

This proves \(hh\)-positivity.

\subsection{A signed formula from reflected colorings}
Restriction to \(\mathfrak S_n\) sets \(X=Y=Z\). Liao, Precup, and
Shareshian~\cite{LPS} express it as a graded sum of type~\(A\) dot
actions. Marking their graphs separates the two alphabets.

On \(1<\cdots<n<\bar n<\cdots<\bar1\), set \(e_{\bar i}=-e_i\)
and join \(u<v\) if \(e_u-e_v\in I\) to form \(\Gamma(I)\).
In a proper coloring by nonzero integers with \(c_{\bar i}=-c_i\),
the positively colored vertices form a \emph{section}, one from each
pair \(\{i,\bar i\}\). The signs \(\eps_i=\sgn(c_i)\) determine
its induced ordered graph \(G_\eps\). Using coordinate labels, set
\[
 \delta_I(\eps)=\#\{\alpha\in I:\langle\alpha,\eps\rangle<0\},
 \qquad
 M_\eps=\{i:\eps_i=-1\ \text{or}\ 2e_i\in I\}.
\]
Each \(G=G_\eps\) is a natural unit interval graph with marked suffix
\(M=M_\eps\). Let \(e_G(A,B)\) count edges from \(A\) to \(B\) in increasing
order. The following identities determine \(\cC_{G,M}\) and \(S_{G,M}\)
since \(X=qU+V,\ Y=U+V\) is plethystically invertible over \(\Q(q)\).
\[
\begin{aligned}
 \cC_{G,M}[X,Y;q]
 &=\sum\nolimits_{A\sqcup B=V(G)} q^{e_G(A,B)+|A\cap M|}
     \chi_{G[A]}[U;q]\,\chi_{G[B]}[V;q],\\
 S_{G,M}[X,Y]
 &=\sum\nolimits_{A\sqcup B=V(G)} q^{e_G(A,B)+|A\cap M|}
     H_{G[A]}[U;q]\,H_{G[B]}[V;q].
\end{aligned}
\]
The first line defines the marked coloring function~\eqref{eq:def}.
We color \(A\) from \(U\) and \(B\) from \(V\), with \(U\) preceding \(V\).
Theorem~\ref{thm:local} shows that replacing \(\chi\) by \(H=\omega\chi\)
gives the sum \(S_{G,M}\) over pairs of decreasing path covers in~\eqref{eq:section}.

Write \(\cS_I\) and \(\mathbb X^C_{\Gamma(I)}\) for the sums of
\(S_{G_\eps,M_\eps}\) and \(\cC_{G_\eps,M_\eps}\), respectively,
over sections with weights \(q^{\delta_I(\eps)}\). Let \(\Omega=\omega_X\omega_Y\).

\begin{maintheorem}[Reflected coloring formula]\label{main:signed}
For every lower ideal \(I\) of type \(C_n\),
\begin{align}
 F_I^C[X,Y;q]&=\cS_I[X,Y;q]
 =\sum_{\eps\in\{\pm1\}^n}q^{\delta_I(\eps)}S_{G_\eps,M_\eps}[X,Y],
 \label{eq:intro-sections}\\
 \Omega F_I^C[X,Y;q]&=\mathbb X^C_{\Gamma(I)}[X,Y;q]
 =\sum_{\eps\in\{\pm1\}^n}q^{\delta_I(\eps)}
             \cC_{G_\eps,M_\eps}[X,Y;q].\label{eq:intro-marked}
\end{align}
These identities hold for independent alphabets. The path expression
specializes termwise at \(q=1\).
\end{maintheorem}

This gives the coloring formula sought by
Skandera~\cite[Problem~12.7(2)]{Skandera} and Lesnevich~\cite[Question~A.6]{Lesnevich}.
Since \(\Omega\) commutes with the substitution, \(S_{G,M}=\Omega\cC_{G,M}\)
and \(\cS_I=\Omega\mathbb X^C_{\Gamma(I)}\) (Proposition~\ref{prop:forest-chromsym}).
At \(q=1\) the substitution identifies \(X\) and \(Y\), but the path
formula keeps them independent. Each \(Y\)-part from \(h_r[X-Y]\)
contributes a minus sign by~\eqref{eq:cut}.

Both \(\cS_I\) and \(F_I^C\) satisfy the \emph{basic relation},
the three-term modular law of Precup and Sommers~\cite{PS}, and
the \emph{4T relation}, a four-term identity arising from the symmetric
square on three consecutive coordinates. Together they give a type~\(C\)
analogue of the presentation of Abreu and Nigro~\cite{AN}.
Let \(p(a)\) count the partitions of \(a\), with \(p(0)=1\).

\begin{maintheorem}[Modular uniqueness]\label{main:uniqueness}
Let \(\Bbbk=\Q(q)\), or let \(\Bbbk=\Q\) with \(q=1\).
The \(\Bbbk\)-vector space with basis the lower ideals of type \(C_n\),
modulo the basic and 4T relations of Section~\ref{sec:two-relations}, has dimension
\[
 p_2(n)=\sum_{a+b=n}p(a)p(b).
\]
The map \([I]\mapsto F_I^C\) identifies this quotient with the character
space of \(W(C_n)\) over \(\Bbbk\). The classes of the canonical ideals
\(I_{(\alpha,\mu)}\) of \eqref{rank:canonical}, indexed by bipartitions
of \(n\), form a basis.
\end{maintheorem}

For Main Theorem~\ref{main:signed}, Corollary~\ref{rank:relative-comparison}
suffices. Both families satisfy the same restriction formula under
\((X,Y)\mapsto(X+Z,Y+Z)\). By induction their difference depends
only on \(X-Y\). It vanishes on ideals omitting a simple root and
acquires a factor of \(q\) upon adjoining a long root. The corollary
forces it to vanish identically (Section~\ref{cmp:section}).
Appendix~\ref{app:canon} proves Main Theorem~\ref{main:uniqueness}.

\subsection{From a signed sum to \texorpdfstring{\(hh\)}{hh}-positivity}
For the path \(P_3\) with last vertex marked, the signed formula
gives \(1+q\) and \(-1\) as contributions to the coefficient of
\(h_1[X]h_2[Y]\) (Example~\ref{sec:examples}). After cancellation,
\[
 \Omega\cC_{P_3,\{3\}}[X,Y;q]=h_3[X]+(q+q^2)h_3[Y]+q\,h_1[X]h_2[Y].
\]
Setting \(X=Y=Z\) recovers
\(H_{P_3}[Z;q]=(1+q+q^2)h_3[Z]+q\,h_2[Z]h_1[Z]\).

Fix a natural unit interval graph \(G\). If every adjacent ascent
of a permutation \(w\) of its vertices is an edge, the unmarked
rule of~\cite[Theorem~6.7]{OAI} assigns \(w\) a partition
\(\Lambda_G(w)\). Theorem~\ref{graph} refines this rule simultaneously
for all marked suffixes \(M\) of \(G\).
The contribution of \(w\) to \(\cC_{G,M}\) is
\[
 q^{\inv_G(w)}e_{\lambda_M(w)}[X]e_{\mu_M(w)}[Y],
 \qquad
 \lambda_M(w)\sqcup\mu_M(w)=\Lambda_G(w),
\]
where \(\inv_G(w)\) counts inverted edges and \(\sqcup\) combines and
sorts the parts. Thus the degree and the multiset of parts are
independent of \(M\) for each \(w\).

In Sections~\ref{sec:torus}--\ref{sec:finish} we encode the suffix
by conjugation with a monomial in a quantum torus. After reduction
to an independent set, its exponent pairs with each vertex of that
set to give \(\eta\in\{0,1\}\). The factor \(e_k[V+q^\eta U]\)
in~\eqref{eq:split} therefore equals \(e_k[Y]\) or \(e_k[X]\),
giving elementary positivity for each section (Theorem~\ref{thm:graph}).

The word \(w\) defined by \(g^{-1}e_j=e_{w_j}\) orders a section.
The set of positions of its ascents across nonedges is \(D_I(g)\), and
\(d_I(g)=\delta_I(\eps)+\inv_{G_\eps}(w)\). Hence
Main Theorem~\ref{main:signed} and Theorem~\ref{graph} give
Main Theorem~\ref{main:witness} (Section~\ref{sec:typeC}).
Evaluating the rule may require listing all histories of a fixed partition and degree
(Section~\ref{sec:words}).

Keeping track of \(D_I(g)\) for all \(g\in W_n\) gives positive
expansions in Poirier's signed fundamental functions
(Corollary~\ref{signedfund}). Section~\ref{sec:applications} relates
the right dot action to unicellular LLT polynomials.

\section{Preliminaries}\label{sec:notation}

\subsection{Root ideals and the graded dot action}\label{sec:cohomology}

Write \([n]=\{1,\ldots,n\}\), with \([0]=\varnothing\). In \(\mathbb R^n\)
we use the standard basis \(e_1,\ldots,e_n\) and the usual inner product
\(\langle\cdot,\cdot\rangle\). We take
\[
 \Phi^+(C_n)=\{e_i\pm e_j:1\leq i<j\leq n\}
              \cup\{2e_i:1\leq i\leq n\}.
\]
We call \(2e_i\) a \emph{long root}. The positive short roots are the
\emph{difference roots} \(e_i-e_j\) and the \emph{sum roots} \(e_i+e_j\)
with \(i<j\).
For \(n>0\) the simple roots are \(\alpha_i=e_i-e_{i+1}\) for \(i<n\)
and \(\alpha_n=2e_n\). We write \(\beta\leq\alpha\) if \(\alpha-\beta\) is a nonnegative
integer combination of simple roots.

\Needspace{3\baselineskip}
A subset \(I\subseteq\Phi^+(C_n)\) is a \emph{lower ideal} if \(\alpha\in I\)
and \(\beta\leq\alpha\) imply \(\beta\in I\). Since \(2e_1>\cdots>2e_n\),
the set \(L(I)\coloneqq\{i\in[n]:2e_i\in I\}\) is a final segment of \([n]\).

In \(G_{\mathrm{alg}}=\mathrm{Sp}_{2n}(\mathbb C)\), fix a Borel subgroup
\(B\) and a maximal torus \(T\subset B\) corresponding to this choice
of positive roots. Let \(\mathfrak g,\mathfrak b,\mathfrak t\) be their
respective Lie algebras and \(\mathfrak g_\alpha\) the root space of
\(\alpha\). Fix \(s_{\mathrm{reg}}\in\mathfrak t\) on which no root
vanishes. The Hessenberg space and the associated regular semisimple
Hessenberg variety are
\[
 \mathfrak H_I=\mathfrak b\oplus\bigoplus_{\alpha\in I}\mathfrak g_{-\alpha},
 \qquad
 \Hess_I=\{gB:\Ad(g^{-1})s_{\mathrm{reg}}\in\mathfrak H_I\}.
\]
Here \(\Ad\) denotes the adjoint action. The irreducible representations
\(V^{\lambda,\mu}\) of \(W(C_n)=(\mathbb Z/2)^n\rtimes\mathfrak S_n\)
are indexed by bipartitions of \(n\). We normalize the Frobenius
characteristic \(\ch\) using the Schur functions \(s_\lambda\) by
\[
 \ch V^{\lambda,\mu}=s_\lambda[X]s_\mu[Y].
\]
We write the graded Frobenius characteristic of the dot action as
\begin{equation}\label{eq:frobenius}
 F_I^C[X,Y;q]=\sum_{d\geq0}q^d\ch H^{2d}(\Hess_I;\Q).
\end{equation}
The alphabets \(X\) and \(Y\) correspond to the trivial and nontrivial
characters of the coordinate sign group of order two, respectively.
In particular, the trivial representation of \(W(C_n)\) has characteristic
\(h_n[X]\). The involution \(\Omega=\omega_X\omega_Y\) corresponds to
tensoring with the sign character pulled back from \(\mathfrak S_n\).

For the restriction and long-root formulas in Section~\ref{geom:section},
we recall the description of the dot action in terms of splines. Write
\[
 W=W_n=W(C_n)=K\rtimes\mathfrak S_n,\qquad
 K=\{\pm1\}^n,\qquad
 P=\Q[x_1,\ldots,x_n],\qquad \deg x_i=1,
\]
and set \(P_0=P^K=\Q[x_1^2,\ldots,x_n^2]\). Polynomial degree is half
the cohomological degree. Identifying \(e_i\) with \(x_i\) gives the
action of \(W\) on \(P\) by signed permutations of the variables. Write
\(s_\alpha\) for reflection in the hyperplane orthogonal to \(\alpha\).

The Hessenberg graph in the sense of Goresky, Kottwitz and MacPherson
(GKM) has vertex set \(W\). For \(w\in W\) and \(\alpha\in I\), its edge
\(w\leftrightarrow ws_\alpha\) has label \(w\alpha\), defined up to sign.
A \emph{spline} assigns a polynomial to each vertex so that the difference
across each edge is divisible by its label. These splines form the \(P\)-module
\begin{equation}
 \mathcal M_I=
 \{f:W\longrightarrow P:
       f(w)-f(ws_\alpha)\in(w\alpha)
       \text{ for }w\in W,\ \alpha\in I\}.
 \label{geom:splines}
\end{equation}
The dot action on splines is given by
\begin{equation}
 (g\cdot f)(w)=g\bigl(f(g^{-1}w)\bigr).
 \label{geom:dot}
\end{equation}
This action is semilinear over \(P\), that is,
\(g\cdot(pf)=g(p)(g\cdot f)\) for \(p\in P\).
The GKM description identifies \(\mathcal M_I\) with
\(H_T^{2\bullet}(\Hess_I;\Q)\), the equivariant cohomology of \(\Hess_I\).
Equivariant formality allows us to recover ordinary cohomology by
setting the equivariant parameters \(x_i\) to zero. Thus, with
\(P_+=(x_1,\ldots,x_n)\), we have an isomorphism of graded \(W\)-modules
\begin{equation}
 V_I:=\mathcal M_I/P_+\mathcal M_I
       \simeq H^{2\bullet}(\Hess_I;\Q).
 \label{geom:ordinary}
\end{equation}

For the GKM description and the action \eqref{geom:dot}, see
\cite[Proposition~8.2 and Section~8.3, especially (8.5) and Lemma~8.7]{AHMMS}.
By \cite[Theorem~3.4]{AHMMS}, \(\Hess_I\) is smooth, its odd cohomology
vanishes, and \(\dim H^{2d}(\Hess_I;\Q)\) counts the elements \(w\in W\)
with \(d_I(w)=d\). The vanishing of odd cohomology implies equivariant
formality and freeness of \(\mathcal M_I\) over \(P\). These identifications
hold over \(\Q\) since cohomology, restriction and the kernels of the
GKM congruences commute degree by degree with extension of scalars to
\(\mathbb R\), which detects isomorphisms.

Write \(\Sym[X]\) for the ring of symmetric functions over \(\Q\) in
the alphabet \(X\). We extend scalars to \(\Q(q)\) when \(q\) is
indeterminate. For a composition \(\lambda\), let \(|\lambda|\)
be the sum of its parts and \(\ell(\lambda)\) their number. We write
\(\lambda\vdash n\) if the parts are weakly decreasing and sum to \(n\). We write \(h_\lambda=\prod_i h_{\lambda_i}\) and
\(e_\lambda=\prod_i e_{\lambda_i}\), with \(h_0=e_0=1\).
A plethystic substitution is determined by
its values on the power sums \(p_d\). For \(d\ge1\) we use
\begin{equation}\label{eq:plethysm}
 \begin{gathered}
 p_d[X-Y]=p_d[X]-p_d[Y],\qquad p_d[qX]=q^d p_d[X],\\
 p_d\!\left[\frac{T}{q-1}\right]=\frac{p_d[T]}{q^d-1}.
 \end{gathered}
\end{equation}
In particular, \(-Y\) denotes the additive inverse of \(Y\) as a
virtual alphabet, so \(p_d[-Y]=-p_d[Y]\) for every \(d\).
The involution \(\omega\) acts by \(\omega p_d=(-1)^{d-1}p_d\).
For \(r\in\mathbb Z\) and \(d\geq0\), we write
\[
 [r]_q=\frac{1-q^r}{1-q},\qquad [d]_q!=\prod_{j=1}^{d}[j]_q.
\]
The corner weights in Section~\ref{sec:covers} use \(q\)-integers with
negative indices. At \(q=1\) we set \([r]_1=r\) by continuity. Empty
products have value \(1\), as do the empty cover and the graph functions
and Frobenius characteristics in rank zero.

\subsection{Reflected graphs and sections}\label{sec:graphs}

For the coloring model we associate two vertices to each coordinate.
The roots in \(I\) index the edge orbits of the resulting graph, just
as they index the edges at a fixed vertex of the GKM graph. We also
use the signed graph \(\Sigma_I\) on \([n]\) with a positive edge \(ij\)
for \(e_i-e_j\in I\), a negative edge \(ij\) for \(e_i+e_j\in I\), and a
negative loop at \(i\) for \(2e_i\in I\).

\begin{definition}[Reflected graph and sections]
Let \(V_n\) be the ordered set
\[
 1<2<\cdots<n<\bar n<\cdots<\bar2<\bar1.
\]
Equip \(V_n\) with the order-reversing involution \(v\mapsto\bar v\), where
\(\overline{\bar i}=i\). A \emph{reflected graph} on \(V_n\) is a simple
graph \(\Gamma=(V_n,E)\) satisfying
\[
 \{u,v\}\in E \quad\Longleftrightarrow\quad
 \{\bar u,\bar v\}\in E.
\]
An \emph{edge orbit} consists of an edge and its image under this
involution, which coincide for an edge \(\{i,\bar i\}\).
For \(A\subseteq\Phi^+(C_n)\), let \(\Gamma(A)\) be the graph on \(V_n\)
whose edge orbits are those indexed by \(A\) in Table~\ref{tab:roots}.

\begin{table}[htbp]
\centering\normalfont\small
\caption{Edge orbits for positive roots, with \(i<j\) for short roots.
The last column gives the condition under which a root in \(I\) contributes
to \(\delta_I(\eps)\) in \eqref{eq:mark-cost}.}
\label{tab:roots}
\setlength{\tabcolsep}{13pt}
\begin{tabular}{@{}cll@{}}
\toprule
Root \(\alpha\)&Edge orbit&\(\langle\alpha,\eps\rangle<0\)\\
\midrule
\(e_i-e_j\)&\(\{i,j\},\{\bar j,\bar i\}\)&\((\eps_i,\eps_j)=(-,+)\)\\
\(e_i+e_j\)&\(\{i,\bar j\},\{j,\bar i\}\)&\((\eps_i,\eps_j)=(-,-)\)\\
\(2e_i\)&\(\{i,\bar i\}\)&\(\eps_i=-1\)\\
\bottomrule
\end{tabular}
\end{table}

Each orbit of unordered pairs of distinct vertices occurs exactly once
in Table~\ref{tab:roots}. Hence \(A\mapsto\Gamma(A)\) gives a bijection
between subsets of \(\Phi^+(C_n)\) and reflected graphs on \(V_n\).

Fix a lower ideal \(I\) and consider the reflected graph \(\Gamma(I)\).
A \emph{section} consists of one representative of each pair
\(\{i,\bar i\}\). The coordinate signing \(\eps\in\{\pm1\}^n\subseteq\mathbb R^n\)
determines the section
\[
 S_\eps=\{i:\eps_i=1\}\cup\{\bar i:\eps_i=-1\}.
\]
We write \(G[S]\) for the subgraph induced by \(S\) with its inherited
order. The \emph{section graph} \(G_\eps=\Gamma(I)[S_\eps]\) has this
order, called the \emph{section order}. We label the chosen representative
of \(\{i,\bar i\}\) by \(i\).
\end{definition}

Extend the notation \(e_i\) to \(V_n\) by setting \(e_{\bar i}:=-e_i\) for
\(i\in[n]\). Then \(u<v\) if and only if \(e_u-e_v\in\Phi^+(C_n)\).
For \(u<v\), Table~\ref{tab:roots} gives the edge criterion
\[
 \{u,v\}\in E(\Gamma(I))\quad\Longleftrightarrow\quad
 e_u-e_v\in I.
\]
Forgetting the vertex order gives the symmetric graph of Aval and Melgar
\cite[Section~2.3, Definition~2.7]{AvalMelgar} associated with \(\Sigma_I\).
Each long root contributes one edge and each short root two, giving
\(2|I|-|L(I)|\) edges on \(2n\) vertices.

In the section order, the positive representatives \(i\) occur in
increasing order of their indices, followed by the negative representatives
\(\bar i\) in decreasing order. A difference root \(e_i-e_j\in I\) gives
an edge of \(G_\eps\) precisely when \(\eps_i=\eps_j\), and a sum root
\(e_i+e_j\in I\) does so precisely when \(\eps_i=-\eps_j\).
A long-root edge has only one endpoint in the section.
Equivalently, switching \(\Sigma_I\) by \(\eps\) replaces the sign
\(\sigma\) of an edge \(ij\) by \(\eps_i\sigma\eps_j\)
\cite[Section~2.1]{AvalMelgar}. Keeping all vertices and only the
positive edges then gives the underlying graph of \(G_\eps\).

We define the marked set and the degree shift of a section by
\begin{equation}\label{eq:mark-cost}
 M_\eps=\{i:\eps_i=-1\ \text{or}\ 2e_i\in I\},\qquad
 \delta_I(\eps)=\#\{\alpha\in I:\langle\alpha,\eps\rangle<0\}.
\end{equation}
We identify \(M_\eps\) with the corresponding subset of the section.
Table~\ref{tab:roots} gives the sign conditions defining
\(\delta_I(\eps)\).

The graph \(\Gamma(I)\) is the type~\(C\) graph of Liao, Precup, and
Shareshian~\cite[Definition~3.4]{LPS}. Write \(S_\eps=\{a_1<\cdots<a_n\}\)
and define \(v_\eps\in W\) by \(v_\eps^{-1}e_j=e_{a_j}\). Since
\(v_\eps^{-1}\) sends every positive difference root to a positive root,
\(v_\eps\) has minimum length in \(\mathfrak S_n v_\eps\). Relabeling
\(a_j\) by \(j\) identifies \(G_\eps\) with their graph
\(\Gamma_{H,v_\eps}\) for \(H=\mathfrak H_I\) \cite[Lemma~3.5]{LPS}.
For \(u<v\), the pairing \(\langle e_u-e_v,\eps\rangle\) is negative
precisely when \(u\notin S_\eps\) and \(v\in S_\eps\). Counting each such
edge orbit once gives \(\delta_I(\eps)=\ell_H(v_\eps)\)
by \cite[Corollary~3.6]{LPS}.

An ordered graph \(G\) is a \emph{natural unit interval graph}
(NUIG) if
\[
 u<v<w,\quad uw\in E(G)\quad\Longrightarrow\quad uv,vw\in E(G).
\]
A \emph{marked suffix} is a final segment of the vertex order,
possibly empty or equal to the entire vertex set.

The map \(I\mapsto\Gamma(I)\) restricts to a bijection between lower
ideals and reflection-invariant NUIGs on \(V_n\). Indeed, the root of
an edge \(u<v\) is \(e_u-e_v\). Consecutive differences along
\(V_n\) are simple roots, so containment of intervals implies the
corresponding inequality in the root order. It follows that the graph
of a lower ideal is a NUIG. Conversely, Table~\ref{tab:roots} associates
a set of positive roots to any reflection-invariant NUIG. For each of the
three root types, subtracting a simple root, when the result is a positive
root, amounts to shortening a representative interval at one end. The
interval property therefore makes this set a lower ideal.

In particular, \(G_\eps\) is a NUIG. Among its positive representatives,
the marked ones form a final segment because \(L(I)\) is a suffix of
\([n]\). All negative representatives follow them and are marked.
Thus \(M_\eps\) is a suffix in the section order. Both properties pass to
induced subgraphs with the inherited order and marks.

\begin{example}[A marked path in rank three]\label{ex:path}
Take \(I_\circ=\{e_1-e_2,\,e_2-e_3,\,e_2+e_3,\,2e_3\}\) and \(\eps=(+,+,-)\).
The edges of the section \(1<2<\bar3\) correspond to \(e_1-e_2\)
and \(e_2+e_3\), both of which pair to zero with \(\eps\).
The remaining pairings are \(\langle e_2-e_3,\eps\rangle=2\) and
\(\langle 2e_3,\eps\rangle=-2\), so \(\delta_{I_\circ}(\eps)=1\).
The vertex \(\bar3\) satisfies both marking conditions but is marked
only once. Relabeling in order gives the path \(P_3\) with \(M=\{3\}\).
\end{example}
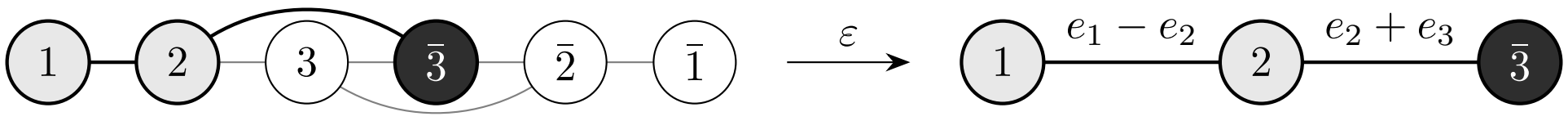
\begin{figure}[htbp]
\centering
\begin{tikzpicture}[font=\small,vertex/.style={circle,draw,fill=white,minimum size=19pt,inner sep=0pt},active/.style={vertex,fill=black!9,thick}]
\draw[gray] (0,0)--(5.25,0);
\draw[gray] (2.1,0) to[bend right=42] (4.2,0);
\draw[thick] (0,0)--(1.05,0) to[bend left=44] (3.15,0);
\foreach \i/\j in {2/3,4/\bar2,5/\bar1}{\node[vertex] at (1.05*\i,0){\(\j\)};}
\node[active] at (0,0){\(1\)};
\node[active] at (1.05,0){\(2\)};
\node[active,fill=black!82,text=white] at (3.15,0){\(\bar3\)};
\draw[-{Stealth[length=2mm]}] (6,0)--node[above]{\(\eps\)} (7,0);
\draw[thick] (7.75,0)--node[above]{\(e_1-e_2\)} (9.85,0)
  --node[above]{\(e_2+e_3\)} (11.95,0);
\node[active] at (7.75,0){\(1\)};
\node[active] at (9.85,0){\(2\)};
\node[active,fill=black!82,text=white] at (11.95,0){\(\bar3\)};
\end{tikzpicture}
\caption{The section of \(\Gamma(I_\circ)\) for \(\eps=(+,+,-)\).
The bold edges on the left form the section graph shown on the right.
The shaded vertex is marked.}\label{fig:section}
\end{figure}

\subsection{Type A characteristics and weighted convolution}\label{sec:star}

For an ordered graph \(G\), define its chromatic quasisymmetric function by
\[
 \chi_G[T;q]
 =\sum_{f\ {\rm proper}}q^{\asc_G(f)}\prod_{i\in V(G)}t_{f(i)},\qquad
 \asc_G(f)=\#\{ij\in E(G):i<j,\ f(i)<f(j)\}.
\]
Here \(T=(t_1,t_2,\ldots)\), and the sum runs over all maps
\(f:V(G)\to\mathbb Z_{>0}\) assigning distinct colors to adjacent
vertices. For a NUIG, \(\chi_G\) is symmetric
\cite[Theorem~4.5]{SW}. In this case set
\[
 H_G[T;q]=\omega \chi_G[T;q].
\]
By \cite{BC,GPHopf}, this is the graded Frobenius characteristic of
the type~\(A\) dot action. For disjoint vertex sets \(A,B\), define
\[
 e_G(A,B)=\#\{ij\in E(G):i<j,\ i\in A,\ j\in B\}.
\]

For \(G=G_\eps\), the inequality \(i<j\) refers to the section order.

For functions \(f,g\) on subsets of \(V(G)\) with values in a commutative
\(\Q(q)\)-algebra, define their convolution by
\begin{equation}\label{eq:convolution}
 (f\star g)(C)=
 \sum_{A\sqcup B=C}q^{e_G(A,B)}f(A)g(B).
\end{equation}
Here \(A\sqcup B=C\) ranges over ordered decompositions, allowing
empty parts. The exponent counts the ascents of the two-coloring that
assigns the first color to \(A\) and the second to \(B\), as in the
coproduct on ordered graphs \cite[Eq.~(10)]{GPHopf}.
For an ordered triple of disjoint subsets \(A,B,C\), both
parenthesizations give exponent \(e_G(A,B)+e_G(A,C)+e_G(B,C)\).
Thus \(\star\) is associative. Its unit takes the value \(1\) on the
empty set and \(0\) elsewhere. For each \(M\subseteq V(G)\), the
operator \(D_M\) defined by \((D_M f)(A)=q^{|M\cap A|}f(A)\) is an
automorphism of the convolution algebra defined by \eqref{eq:convolution},
since \(|M\cap C|=|M\cap A|+|M\cap B|\) for \(A\sqcup B=C\) and
the inverse rescales \(f(A)\) by \(q^{-|M\cap A|}\). We write
\[
 D_{\mathrm{all}}:=D_{V(G)},\qquad
 (D_{\mathrm{all}} f)(A)=q^{|A|}f(A).
\]

For a NUIG \(G\), write \(H[U]\) for the family
\(H[U](A)=H_{G[A]}[U;q]\), with \mbox{\(H[U](\varnothing)=1\)}.
We suppress \(q\) in family notation when the parameter is fixed.
On restricting to \(A\), we replace \(M\) by \(M\cap A\).
Order the colors of \(U\) before those of \(V\). Grouping proper
colorings by the set of vertices colored from \(U\) and applying
\(\omega\) gives
\begin{equation}\label{eq:ordinary-coproduct}
 H[U]\star H[V]=H[U+V].
\end{equation}
Equation~\eqref{eq:ordinary-coproduct} extends to virtual alphabets by
plethystic substitution. Since \(H[0]\) is the convolution unit,
\(H[-U]\) is the convolution inverse of \(H[U]\).

\section{Reflected colorings and marked paths}\label{sec:construction}

Fix a section with graph \(G=G_\eps\) and marked suffix \(M=M_\eps\).
The two contributions in Main Theorem~\ref{main:signed} arise from
different decompositions of \(V(G)\). For \(\cC_{G,M}\), a coloring
splits the vertices according to their palettes. For \(S_{G,M}\),
one set carries a marked path cover and its complement an ordinary
path cover. Theorem~\ref{thm:local} converts the path sum into a sum
over palettes. We then obtain \(S_{G,M}=\Omega\cC_{G,M}\) for each
section before summing over signings.

\subsection{Reflected proper colorings}\label{sec:colorings}

We first work with two finite ordered palettes \(U=(u_1,\ldots,u_r)\)
and \(V=(v_1,\ldots,v_s)\). Set \(N=r+s\) and write
\[
 (z_1,\ldots,z_N)=(u_1,\ldots,u_r,v_1,\ldots,v_s).
\]
The signed colors are ordered by
\[
 -N<\cdots<-1<1<\cdots<N.
\]
The magnitude of a signed color \(a\) is \(|a|\), and its associated
variable is \(z_{|a|}\). We regard the first \(r\) magnitudes as belonging
to \(U\) and the remaining \(s\) as belonging to \(V\). The passage to
infinite alphabets is justified by the stability assertion in
Proposition~\ref{prop:palette-decomposition} below.

A \emph{reflected proper coloring} of \(\Gamma(I)\) assigns a signed
color \(c_i\) to each coordinate \(i\in[n]\) and extends to the reflected
vertices by \(c_{\bar i}=-c_i\), with distinct colors at the ends of every
edge. This is the zero-free case of \cite[Definition~2.8]{AvalMelgar}.
Writing \(\alpha(c)=\langle\alpha,c\rangle\), we have
\[
 (e_u-e_v)(c)=c_u-c_v.
\]
Thus, by the edge criterion in Section~\ref{sec:graphs}, properness is
equivalent to requiring \(\alpha(c)\ne0\) for every \(\alpha\in I\).
Restriction to \([n]\) gives a bijection between reflected proper
colorings of \(\Gamma(I)\) and zero-free proper colorings of \(\Sigma_I\)
\cite[Definition~2.2]{AvalMelgar}, with the same set of available colors.

Define the ascent statistic by
\[
 a_I(c)=\#\{\alpha\in I:\alpha(c)<0\}.
\]
Since \(c_{\bar v}-c_{\bar u}=c_u-c_v\), the edges in each orbit have
the same ascent condition. Thus each ascending edge orbit contributes
exactly one to \(a_I(c)\).

Let \(\eps_i=\operatorname{sgn}(c_i)\). To count the marked vertices
of \(G_\eps\) whose colors belong to the first palette, set
\[
 \begin{aligned}
 m_U(c)
 &=\#\{i\in M_\eps:|c_i|\in U\}\\
 &=\#\{i\in[n]:|c_i|\in U,\, (c_i<0\text{ or }2e_i\in I)\}.
 \end{aligned}
\]
Define the weighted generating function
\begin{equation}\label{eq:root-coloring}
 K_I(U,V;q)=
 \sum_{c\ {\rm reflected\ proper}}
       q^{a_I(c)+m_U(c)}\prod_{i=1}^n z_{|c_i|}.
\end{equation}
Each monomial has total degree \(n\) in \(U\) and \(V\), since each
reflected pair \(\{i,\bar i\}\) contributes a single factor \(z_{|c_i|}\).

We always compute \(e_{G_\eps}(A,B)\) in the section order.

\begin{proposition}[Palette decomposition]\label{prop:palette-decomposition}
For every lower ideal \(I\),
\begin{equation}\label{eq:palette-decomposition}
\begin{aligned}
K_I(U,V;q)
 =\sum_{\eps\in\{\pm1\}^n}\ \sum_{A\sqcup B=[n]}
 q^{\delta_I(\eps)+e_{G_\eps}(A,B)+|A\cap M_\eps|}
 \chi_{G_\eps[A]}[U;q]\chi_{G_\eps[B]}[V;q].
\end{aligned}
\end{equation}
In particular, \(K_I\) is symmetric in \(U,V\) separately. Extending
either palette and setting the new variables to zero leaves the function
unchanged.
\end{proposition}

\begin{proof}
Fix a coordinate signing \(\eps\) and consider the reflected proper
colorings \(c\) with \(\operatorname{sgn}(c_i)=\eps_i\). The positively
colored vertices form the section \(S_\eps\). Under the coordinate
labels, their colors give the map \(f(i)=|c_i|\) on \(G_\eps\).

Write \(\alpha=e_u-e_v\in I\) with \(u<v\) and set
\(\eps_{\bar i}=-\eps_i\). If \(\alpha(\eps)\ne0\), then \(c_u\) and
\(c_v\) have opposite signs, so \(\alpha(c)\) has the same sign as
\(\alpha(\eps)\). Such roots contribute \(\delta_I(\eps)\) to \(a_I(c)\).
If \(\alpha(\eps)=0\), the colors have the same sign. Exactly one of
the edges \(\{u,v\}\) and \(\{\bar v,\bar u\}\) then lies in the section.
On this edge, properness and the ascent condition are precisely those
for \(f\) in the section order. Thus \(c\mapsto f\) is a bijection onto
the proper colorings of \(G_\eps\) by the available magnitudes, with
inverse \(c_i=\eps_i f(i)\), and
\[
 a_I(c)=\delta_I(\eps)+\asc_{G_\eps}(f).
\]

Let \(A\) and \(B\) be the sets of vertices colored from \(U\) and \(V\),
respectively. Since every magnitude in \(U\) precedes every magnitude
in \(V\), the edges between \(A\) and \(B\) contribute
\(e_{G_\eps}(A,B)\) ascents. Moreover, \(m_U(c)=|A\cap M_\eps|\).
For fixed \(A,B\), the palettes are disjoint, so we may choose the
proper colorings of the two induced subgraphs independently. Summing
over these choices, then over the decompositions and coordinate
signings, gives \eqref{eq:palette-decomposition}.

Both induced subgraphs are NUIGs, so their chromatic quasisymmetric
functions are symmetric. Stability follows from
\eqref{eq:palette-decomposition}, since adjoining a zero variable to
either alphabet leaves each chromatic function unchanged.
\end{proof}

By stability we may now use infinite alphabets \(U,V\).
We extend the contribution of a single section to any NUIG \(G\)
on \([n]\) with a marked suffix \(M\). Define the \emph{marked
coloring function} \(\cC_{G,M}\) by
\begin{equation}\label{eq:def}
 \cC_{G,M}[qU+V,U+V;q]=
 \sum_{A\sqcup B=[n]}q^{e_G(A,B)+|M\cap A|}
 \chi_{G[A]}[U;q]\chi_{G[B]}[V;q].
\end{equation}
On the right, each proper coloring carries its usual ascent weight and
an additional factor of \(q\) for each marked vertex colored from \(U\).
We interpret the substitution
\begin{equation}\label{eq:alphabet}
 X=qU+V,\qquad Y=U+V
\end{equation}
plethystically. On the pair of \(j\)-th power sums the substitution
has matrix \(\left(\begin{smallmatrix}q^j&1\\1&1\end{smallmatrix}\right)\).
Its determinant \(q^j-1\) is invertible in \(\Q(q)\) for every \(j\ge1\).
Since the power sums freely generate the ring of symmetric functions
over \(\Q(q)\), \eqref{eq:def} determines \(\cC_{G,M}\) uniquely.

\begin{definition}\label{def:type-c-chromsym}
For a lower ideal \(I\), the \emph{two-alphabet reflected
chromatic function} \(\mathbb X^C_{\Gamma(I)}[X,Y;q]\) is the unique element of
\(\Q(q)\otimes\Sym[X]\otimes\Sym[Y]\) satisfying
\begin{equation}\label{eq:color-transform}
 \mathbb X^C_{\Gamma(I)}[qU+V,U+V;q]=K_I(U,V;q).
\end{equation}
\end{definition}

At \(q=1\), \eqref{eq:alphabet} identifies \(X\) and \(Y\).
To keep them independent, we use the path sum~\eqref{eq:section}
and the comparison~\eqref{eq:localbridge}. The corner weights
in~\eqref{eq:corner} are regular at \(q=1\).

Proposition~\ref{prop:palette-decomposition} and the invertibility
of \eqref{eq:alphabet} give the section sum in \eqref{eq:intro-marked},
\[
 \mathbb X^C_{\Gamma(I)}[X,Y;q]=
 \sum_\eps q^{\delta_I(\eps)}\cC_{G_\eps,M_\eps}[X,Y;q].
\]
We next state two results for a single marked graph. The first gives
elementary positivity, and the second assigns the terms of the
expansion to individual permutations.

\begin{theorem}[Marked elementary positivity]\label{thm:graph}
For every natural unit interval graph \(G\) on \([n]\) and every suffix \(M\),
\[
 \cC_{G,M}[X,Y;q]=
 \sum_{|\lambda|+|\mu|=n}c^{G,M}_{\lambda,\mu}(q)e_\lambda[X]e_\mu[Y],
 \qquad c^{G,M}_{\lambda,\mu}(q)\in\N[q].
\]
Each nonzero coefficient has degree at most \(|E(G)|\).
\end{theorem}

For \(M=\varnothing\) and \(M=[n]\), \eqref{eq:def} gives
\(\chi_G[Y;q]\) and \(\chi_G[X;q]\), respectively. For an intermediate
suffix, inverting \eqref{eq:alphabet} introduces subtraction even in
degree one, where \(p_1[U]=(p_1[X]-p_1[Y])/(q-1)\).

For a permutation \(w=w_1\cdots w_n\) of \([n]\), define
\[
 P_G(w)=\{j:w_j<w_{j+1},\ \{w_j,w_{j+1}\}\notin E(G)\},
 \qquad \cA_G=\{w:P_G(w)=\varnothing\}.
\]
Following \cite[\S6]{OAI}, we call \(P_G(w)\) the \emph{mask} of
\(w\). It records the positions of ascents across nonedges.
A word is \emph{\(G\)-admissible} if its mask is empty.
Let \(\inv_G(w)\) count the edges \(ij\) with \(i<j\) for which \(j\)
precedes \(i\) in \(w\). Write \(\lambda\sqcup\mu\) for the partition
obtained by combining the parts of \(\lambda\) and \(\mu\) and sorting
them in weakly decreasing order.

\begin{theorem}[A simultaneous refinement of the unmarked rule]\label{graph}
For a NUIG \(G\) on \([n]\) and a suffix \(M\), a deterministic algorithm
assigns a bipartition \((\lambda_M(w),\mu_M(w))\) to each \(w\in\cA_G\)
in finitely many steps, giving
\begin{equation}\label{main}
 \cC_{G,M}[X,Y;q]=\sum_{w\in\cA_G}q^{\inv_G(w)}
             e_{\lambda_M(w)}[X]e_{\mu_M(w)}[Y].
\end{equation}
The rules for all suffixes of \(G\) may be chosen simultaneously so that
\begin{equation}\label{union}
 \lambda_M(w)\sqcup\mu_M(w)=\Lambda_G(w)\qquad(w\in\cA_G),
\end{equation}
where \(\Lambda_G\) is the unmarked partition map constructed in
\cite[Theorem~6.7]{OAI}.
\end{theorem}

We use the words of \cite[\S6.5]{OAI} before the reversal in Section~7
of that paper. We fix the unmarked rule once for each \(G\).
Section~\ref{sec:finish} proves positivity and Section~\ref{sec:words}
constructs the refinement.

The suffix hypothesis is essential for positivity. Consider the last
edge of the section in Example~\ref{ex:path}, with its endpoints
relabeled \(1<2\). Marking the suffix \(\{2\}\) gives
\begin{equation}\label{eq:edge}
 \cC_{K_2,\{2\}}=e_2[X]+qe_2[Y].
\end{equation}
Indeed, the two assignments of distinct palettes to the endpoints
contribute \(2q e_1[U]e_1[V]\) in \eqref{eq:def}. Applying the same
definition with \(M=\{1\}\) changes \(2q\) to \(1+q^2\) and leaves
the contributions from a single palette unchanged. Thus
\[
 \cC_{K_2,\{1\}}-\cC_{K_2,\{2\}}
 =(e_1[X]-e_1[Y])(qe_1[Y]-e_1[X]).
\]
The coefficient of \(e_1[X]^2\) in \(\cC_{K_2,\{1\}}\) is therefore \(-1\).

\subsection{Marked path covers}\label{sec:covers}

Let \(G\) be a NUIG with marked suffix \(M\). A \emph{decreasing path
cover} \(F\) is a partition of \(V(G)\) into paths of the form
\[
 P=(v_1>v_2>\cdots>v_d),\qquad v_jv_{j+1}\in E(G).
\]
The size \(|P|=d\) counts vertices. We call the position of a vertex
in its path its \emph{column}, so \(c_F(v_j)=j\). The cover is
\emph{admissible} if
\begin{equation}\label{eq:admissibility}
 uv\in E(G)\ \Longrightarrow\ c_F(u)\ne c_F(v).
\end{equation}
The paths are unordered. Singletons are allowed, and
\eqref{eq:admissibility} makes each column an independent set.

To construct a cover, assign columns \(c(v)\) in decreasing vertex
order. When we reach \(v\), its later neighbors
\(N_G^+(v)=\{u>v:uv\in E(G)\}\) occupy the columns
\[
 E_v=\{c(u):u>v,\ uv\in E(G)\}.
\]
For a finite set \(E\) of positive integers, color the positions in
\(E\) and all nonpositive positions red, and the other positions white.
The \emph{corners} are the starts of the white runs and the starts of
the red runs following them. These two sets are
\begin{equation}\label{eq:corners}
 \begin{aligned}
 \cW(E)&=\{c\geq1:c\notin E,\quad c=1\text{ or }c-1\in E\},\\
 \cR(E)&=\{b\geq2:b\in E,\quad b-1\notin E\}.
 \end{aligned}
\end{equation}
Encoding red by \(1\) and white by \(0\) gives a binary sequence
(the Maya diagram \(\eta\)). Its corners are Hikita's \(W(\eta)\)
and \(R(\eta)\) \cite[Definitions~1.1 and~1.2]{Hikita}. For example,
\(E=\{2,3\}\) gives \(\cW(E)=\{1,4\}\) and \(\cR(E)=\{2\}\).

A column \(c\) is available at \(v\) if \(c\notin E_v\) and either
\(c=1\) or \(c-1\in E_v\). Thus the available columns form
\(\cW(E_v)\). Column \(1\) starts a path at its largest vertex, the
\emph{root}. For \(c>1\), attach \(v\) to its \emph{parent}, the later
neighbor in column \(c-1\). This neighbor is unique because the later
neighbors form a clique. Two children of the same parent would occupy
the same column and would be adjacent, since the earlier neighbors
also form a clique. Hence the construction gives disjoint paths.
Conversely, every admissible cover prescribes these choices through
its column assignment.

For \(c\in\cW(E)\), define the corner and cover weights by
\begin{equation}\label{eq:corner}
 \phi_c(E)=
 \frac{\prod_{b\in\cR(E)}[c-b]_q}
      {\prod_{a\in\cW(E),\,a\ne c}[c-a]_q},
 \qquad
 \theta_G(F)=\prod_{v\in V(G)}\phi_{c_F(v)}(E_v).
\end{equation}
All indices in the denominator are nonzero, so both weights are regular
at \(q=1\). The elements of \(\cW(E)\) and \(\cR(E)\) alternate,
beginning and ending with a white corner. Hence the numerator and
denominator have the same number of negative factors for real \(q>0\),
and \(\phi_c(E)>0\).

In the section of Example~\ref{ex:path}, relabeled \(1<2<3\),
vertices \(3\) and \(2\) must occupy columns \(1\) and \(2\), respectively.
At vertex \(1\) we have \(E_1=\{2\}\), so we may start a new path or
extend the existing path. The corresponding corner weights are
\[
 \phi_1(\varnothing)=1,\quad
 \phi_2(\{1\})=1,\quad
 \phi_1(\{2\})=\frac{q}{[2]_q},\quad
 \phi_3(\{2\})=\frac{1}{[2]_q}.
\]

\begin{figure}[htbp]
\centering
\begin{tikzpicture}[x=1cm,y=1cm,font=\small,>=Stealth]
\node at (1,1.6){After two insertions};
\node at (5.3,1.6){Final tableau};
\node at (8,1.6){Cover};
\node at (10.5,1.6){\((c_1,c_2,c_3)\)};
\node at (12.6,1.6){\(\theta_G(F)\)};
\foreach \x/\y in {.46/0,4.49/.97,4.49/-.95}{
  \draw (\x,\y-.27) rectangle ++(1.08,.54);
  \draw (\x+.54,\y-.27)--++(0,.54);
  \node at (\x+.27,\y){\(1\)};\node at (\x+.81,\y){\(2\)};}
\draw[very thick,tabred](1,-.27)--(1.54,-.27);
\foreach \x/\y in {4.49/.43,5.57/-.95}{
  \draw[fill=black!14] (\x,\y-.27) rectangle ++(.54,.54);
  \node at (\x+.27,\y){\(3\)};}
\draw[->] (1.83,0)--node[above,sloped]{\(c_1=1\)}(4.17,.7);
\draw[->] (1.83,0)--node[below,sloped]{\(c_1=3\)}(4.17,-.95);
\node at (8,.70){\((3,2),(1)\)};
\node at (10.5,.70){\((1,2,1)\)};
\node at (12.6,.70){\(q/[2]_q\)};
\node at (8,-.95){\((3,2,1)\)};
\node at (10.5,-.95){\((3,2,1)\)};
\node at (12.6,-.95){\(1/[2]_q\)};
\end{tikzpicture}
\caption{The two admissible covers of \(1\!-\!2\!-\!3\). Vertices \(3,2,1\)
receive insertion labels \(1,2,3\), respectively. The shaded box records vertex \(1\).
The last column gives the cover weight before the marked factors
in \eqref{eq:seed} are applied.}
\label{fig:corners}
\end{figure}
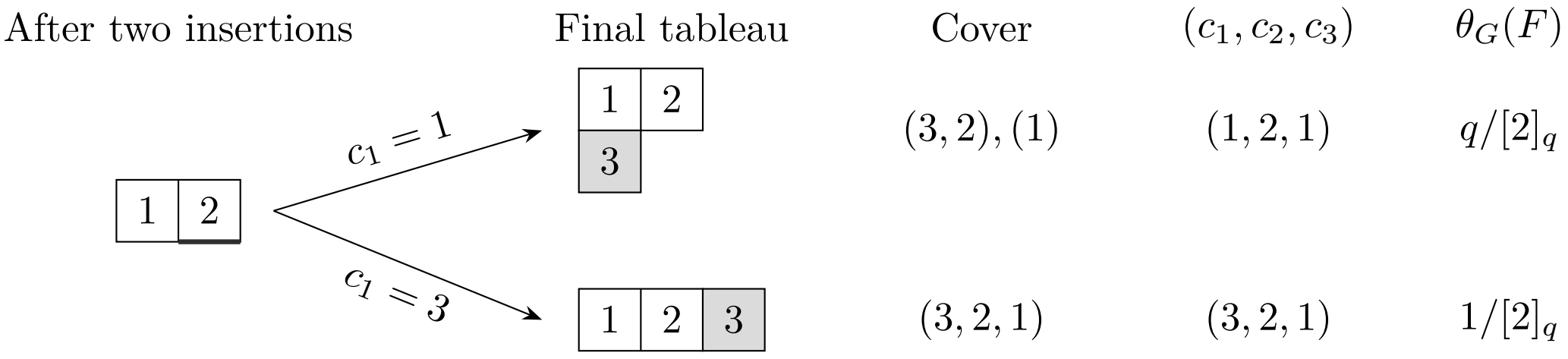

For each path \(P\), let \(d_P=|P|\) and \(k_P=|P\cap M|\). Its marked
vertices are precisely the first \(k_P\) vertices of \(P\) because
\(M\) is a suffix. We assign to \(P\) the factor \([k_P]_q\,[d_P-1]_q!\).
Writing \(\lambda(F)\) for the partition of path sizes, we define
\begin{equation}\label{eq:seed}
 P_{G,M}[T]=
 \sum_{F\text{ admissible}}\theta_G(F)
 \left(\prod_{P\in F}[k_P]_q\,[d_P-1]_q!\right)h_{\lambda(F)}[T].
\end{equation}
A path without a mark contributes zero, and a path with all vertices
marked contributes \([d_P]_q!\). In the preceding example with \(M=\{3\}\),
starting a new path at vertex \(1\) would leave an unmarked singleton.
Only the cover \((3,2,1)\) contributes, with weight \([1]_q\,[2]_q!/[2]_q=1\).
Thus \(P_{P_3,\{3\}}[T]=h_3[T]\). Figure~\ref{fig:corners} shows both
possible insertions.

Write \(m_v=\ind_{\{v\in M\}}\) for the indicator of a mark.
The scalar weight of \(F\) in \eqref{eq:seed} factors over its vertices as
\[
 \prod_{v\in V(G)}\bigl([c_F(v)-1+m_v]_q\phi_{c_F(v)}(E_v)\bigr),
\]
since for a path of size \(d\) with \(k\) marks we have
\(\prod_{j=1}^k[j]_q\prod_{j=k+1}^d[j-1]_q=[k]_q\,[d-1]_q!\).

When \(M=V(G)\), Hikita's tableau formula \cite[Theorem~1.6]{Hikita}
identifies the path sum with the characteristic defined in
Section~\ref{sec:star}. In our notation this reads
\begin{equation}\label{eq:ordinary}
 P_{G,V(G)}[T]=H_G[T;q]=\omega \chi_G[T;q].
\end{equation}
For the correspondence, process the vertices in decreasing order and
place the label \(k\) of the \(k\)-th vertex at the bottom of its chosen
column. After each insertion, column \(j\) has one entry for each
current path of size at least \(j\). Thus the columns form a Young
diagram at every step, and the labels give a standard tableau of final
shape \(\lambda(F)\). The later neighbors of a vertex form an initial
segment of the vertices larger than it, by the interval property.
Their insertion labels therefore form a final segment of the preceding
labels. They occupy distinct columns, precisely Hikita's red columns.
Reading the column of each label recovers the cover.

Reversing the vertex order and reversing a finite palette each
interchange ascents and descents. Reversing both preserves the weight
up to a permutation of the variables. Symmetry of \(\chi_G\) therefore
allows the decreasing vertex order in \eqref{eq:ordinary}.

For a general suffix \(M\), split \(V(G)=A\sqcup B\).
Choose a cover of \(G[A]\) with marks \(M\cap A\) and an ordinary
cover of \(G[B]\). Using \eqref{eq:ordinary} for the latter, define
the \emph{marked path sum} by
\begin{equation}\label{eq:section}
 S_{G,M}[X,Y]=
 \sum_{A\sqcup B=V(G)}q^{e_G(A,B)}
 P_{G[A],M\cap A}[X-Y]H_{G[B]}[Y].
\end{equation}
We call the two factors in \eqref{eq:section} the \emph{difference
source} \(D\) and the \emph{ordinary source} \(O\), according to their
alphabets \(X-Y\) and \(Y\). Only the first depends on the marks.
A path may start at a marked vertex and pass through unmarked vertices,
so \(A\) need not be contained in \(M\). The section sum in \eqref{eq:intro-sections} is
\begin{equation}\label{eq:global}
 \cS_I[X,Y;q]=
 \sum_{\eps\in\{\pm1\}^n}q^{\delta_I(\eps)}
 S_{G_\eps,M_\eps}[X,Y].
\end{equation}
To expand in \(X\) and \(Y\), use
\[
 \sum_{d\ge0} h_d[X-Y]z^d=
 \frac{\sum_{d\ge0}h_d[X]z^d}{\sum_{d\ge0}h_d[Y]z^d}.
\]
Expanding the reciprocal of the denominator as a geometric series gives
\begin{equation}\label{eq:cut}
 h_d[X-Y]=
 \sum_{\substack{a\geq0,\ \beta\text{ a composition}\\a+|\beta|=d}}
 (-1)^{\ell(\beta)}h_a[X]h_\beta[Y].
\end{equation}
We allow the empty composition. Apply \eqref{eq:cut} to each path in
\(A\) and retain the path sizes in \(B\) as \(Y\)-parts. Each \(Y\)-part
arising from \(A\) contributes one minus sign.

\subsection{Marked convolution and the coloring identity}\label{sec:convolution}\label{sec:reduction}

We now relate the path decomposition~\eqref{eq:section} to the
palette decomposition~\eqref{eq:def}. In the family notation of
Section~\ref{sec:star}, for \(A\subseteq V(G)\) set
\[
 P_M[T](A)=P_{G[A],M\cap A}[T],\qquad
 S[X,Y](A)=S_{G[A],M\cap A}[X,Y].
\]
Then \eqref{eq:section} reads \(S[X,Y]=P_M[X-Y]\star H[Y]\).
To express the first factor in terms of type \(A\) characteristics,
put \(Z=T/(q-1)\) and define
\begin{equation}\label{eq:reference}
 B_M[T]=(D_MH[Z])\star H[-Z].
\end{equation}
Write \(B_{G,M}[T]\) for the value of this family on \(V(G)\).

\begin{theorem}[Marked path convolution]\label{thm:local}
For every NUIG \(G\) and every suffix \(M\),
\[
 P_{G,M}[T]=B_{G,M}[T].
\]
Equivalently, with the change of alphabets
\begin{equation}\label{eq:UV}
 U=\frac{Y-X}{1-q},\quad V_0=\frac{X-qY}{1-q},
 \qquad\text{so that}\qquad X=qU+V_0,\quad Y=U+V_0,
\end{equation}
we have
\begin{equation}\label{eq:local-reference}
 S_{G,M}[X,Y]
 =\sum_{A\sqcup B=V(G)}
 q^{e_G(A,B)+|M\cap A|}
 H_{G[A]}[U]H_{G[B]}[V_0].
\end{equation}
\end{theorem}
\begin{proof}

Theorem~\ref{local:rigidity} in Appendix~\ref{local:section} gives
\[
 (D_{\mathrm{all}}P_M[T])\star H[T]=(D_MH[T])\star P_M[T]
\]
on every induced subgraph. Its proof compares two limits of a rational
sum over path covers, canceling the poles separately for each partition
of path sizes. We show that this identity, together with the value on the
empty set, determines \(P_M\). Write \(T=(q-1)Z\).

By homogeneity, \(D_{\mathrm{all}}H[Z]=H[qZ]\).
The operators \(D_{\mathrm{all}}\) and \(D_M\) are commuting
automorphisms of the convolution algebra. Using
\eqref{eq:ordinary-coproduct} and keeping the factors in order, we obtain
\begin{align*}
 (D_{\mathrm{all}}B_M[T])\star H[T]
  &=(D_MH[qZ])\star H[-qZ]\star H[(q-1)Z]\\
  &=(D_MH[qZ])\star H[-Z],\\
 (D_MH[T])\star B_M[T]
  &=D_M\bigl(H[(q-1)Z]\star H[Z]\bigr)\star H[-Z]\\
  &=(D_MH[qZ])\star H[-Z].
\end{align*}
Thus \(B_M\) and \(P_M\) satisfy the same identity
\eqref{local:cocycle} and both take the value \(1\) on the empty set.
We argue by induction on \(|V(G)|\). Subtract the identities and
apply the induction hypothesis on each proper subset. Only the terms
in which \(B_M\) or \(P_M\) is evaluated on the full vertex set remain,
so
\[
 (q^{|V(G)|}-1)\bigl(P_{G,M}[T]-B_{G,M}[T]\bigr)=0.
\]
For \(|V(G)|>0\) the first factor is invertible in \(\Q(q)\), which
proves the first assertion.

Now take \(T=X-Y\), so that \(Z=U\) and \(Y-U=V_0\).
By associativity and \eqref{eq:ordinary-coproduct},
\[
 S[X,Y]=(D_MH[U])\star H[-U]\star H[Y]
        =(D_MH[U])\star H[V_0].
\]
Evaluating on \(V(G)\) gives \eqref{eq:local-reference}. Conversely,
at \(Y=0\) we have \(V_0=-U\) and \(H[0]\) is the convolution unit,
so \eqref{eq:local-reference} gives \(P_{G,M}[X]=B_{G,M}[X]\).
\end{proof}

For a lower ideal \(I\), sum the right-hand side of
\eqref{eq:local-reference} over the sections with weights
\(q^{\delta_I(\eps)}\). Denote the resulting expression by
\begin{equation}\label{red:definition}
 \begin{aligned}
 \cR_I[X,Y;q]
 &=\sum_{\eps\in\{\pm1\}^n}\ \sum_{A\sqcup B=[n]}
 q^{\delta_I(\eps)+e_{G_\eps}(A,B)+|M_\eps\cap A|}\\
 &\hspace{24mm}\cdot
 H_{G_\eps[A]}\!\left[\frac{Y-X}{1-q}\right]
 H_{G_\eps[B]}\!\left[\frac{X-qY}{1-q}\right].
 \end{aligned}
\end{equation}
Each induced graph is a NUIG, so each \(H\)-factor can be evaluated
using either the type \(A\) coloring formula or Hikita's tableau
formula \cite[Theorem~1.6]{Hikita}.

\begin{proposition}[Local and global comparison]\label{prop:forest-chromsym}
The first identity holds for every NUIG with a marked suffix and the
second for every lower ideal.
\begin{equation}\label{eq:localbridge}
 S_{G,M}=\Omega\cC_{G,M},\qquad
 \cS_I=\cR_I=\Omega\mathbb X^C_{\Gamma(I)}.
\end{equation}
\end{proposition}
\begin{proof}
The involution \(\Omega\) acts on both \(j\)-th power sums by
\((-1)^{j-1}\), so it commutes with \eqref{eq:alphabet}. Applying
\(\omega_U\omega_V\) to the right side of~\eqref{eq:def} replaces
each \(\chi\)-factor by \(H\). Theorem~\ref{thm:local} identifies
this sum with \(S_{G,M}\) by~\eqref{eq:local-reference} with \(V_0=V\).
Summing over sections with weights \(q^{\delta_I(\eps)}\) gives the
second by \eqref{eq:global} and Proposition~\ref{prop:palette-decomposition}.
\end{proof}

\begin{remark}[Signed graph colorings]\label{sec:color-comparison}
To compare our construction with \cite{Skandera,KT,AvalMelgar}, let \(A_I\)
denote the signed chromatic quasisymmetric function of \(\Sigma_I\) as in
\cite[Definition~2.14]{AvalMelgar}. For a root of type \(e_i-e_j\),
\(e_i+e_j\) or \(2e_i\), give the two ends of the corresponding signed
edge the incidence signs \((-,+)\), \((-,-)\) or \((-,-)\), respectively.
The sum of the endpoint colors weighted by these signs is \(-\alpha(c)\).
Let \(\rho_Z\) be the specialization given by \(x_0=0\) and
\(x_j=x_{-j}=z_j\) for \(j>0\), and let \(A_I^{\rm all}\) denote the
corresponding function after adding a negative loop at each vertex that
lacks one. Then
\[
 \mathbb X^C_{\Gamma(I)}[Z,Z;q]=\rho_Z A_I,\qquad
 \mathbb X^C_{\Gamma(I)}[qZ,Z;q]=q^{|L(I)|}\rho_Z A_I^{\rm all}.
\]
Indeed, in \eqref{eq:color-transform} we take \(U=0\) for the first
identity and \(V=0\) for the second. In the second specialization, each
original loop contributes one mark, and each new loop contributes an
ascent precisely when its vertex has negative color.
\end{remark}

\section{Modular laws for sections and characters}
\label{rank:section}\label{sec:relations}
We prove two relations for both the path sums \(\cS_I\) and the graded
Frobenius characteristics \(F_I^C\). The \emph{basic relation} involves
a simple reflection. The \emph{4T relation} involves the sum roots
and long roots on three consecutive coordinates. Section~\ref{rank:forest-appendix} uses these
relations to reduce the comparison of the two families to their values on ideals that
omit a simple root and their differences under addition of a long root.

Throughout this section, \(\Bbbk=\Q\) at \(q=1\) and \(\Bbbk=\Q(q)\)
for indeterminate \(q\).

\subsection{The two relations}\label{sec:two-relations}

Write \(\Phi^+=\Phi^+(C_n)\) and let \(\mathfrak I_n\) be the set of
lower ideals in \(\Phi^+\). Let \(\mathcal V_n(\Bbbk)\) be the vector
space over \(\Bbbk\) with basis \([I]\) for \(I\in\mathfrak I_n\).
A relation among these symbols holds for a family if it holds after
replacing each \([I]\) by the corresponding member of the family.

Fix a simple root \(\alpha\), with coroot
\(\alpha^\vee=2\alpha/\langle\alpha,\alpha\rangle\), and a positive
root \(\beta\) such that \(\langle\beta,\alpha^\vee\rangle=-1\).
Suppose that three lower ideals satisfy
\[
 I_0\subsetneq I_1=I_0\cup\{\beta\}
 \subsetneq I_2=I_1\cup\{s_\alpha\beta\},
 \qquad s_\alpha(\Phi^+\setminus I_0)=\Phi^+\setminus I_0.
\]
The complements of these lower ideals are upper ideals, that is,
subsets closed upward in the root order. They form a modular triple
in the sense of Precup and Sommers \cite[Section~6.1]{PS}. Indeed, set
\(\mathfrak u_j=\bigoplus_{\gamma\in\Phi^+\setminus I_j}\mathfrak g_\gamma\).
Removing the root spaces \(\mathfrak g_\beta\) and
\(\mathfrak g_{s_\alpha\beta}\) successively from \(\mathfrak u_0\)
gives \(\mathfrak u_2\subset\mathfrak u_1\subset\mathfrak u_0\).
We call the triple of lower ideals with these roots a \emph{basic packet}.
The basic relation is
\begin{equation}
 q[I_0]-(1+q)[I_1]+[I_2]=0.
 \label{rank:basic}
\end{equation}

The \(s_\alpha\)-stability of \(\Phi^+\setminus I_0\) forces
\(\alpha\in I_0\), since \(s_\alpha\alpha=-\alpha\).

For the second relation, fix three consecutive coordinates $x=p$, $y=p+1$,
$z=p+2\leq n$. Starting with $K_0=\varnothing$, adjoin the pairs
\[
 \{2e_x,e_x+e_y\},\qquad \{2e_y,e_x+e_z\},\qquad
 \{2e_z,e_y+e_z\}
\]
in this order to obtain \(K_1,K_2,K_3\). Choose
\(A\subseteq\Phi^+\setminus K_3\) so that each \(J_i=A\cup K_i\)
is an upper ideal. We require \emph{exterior uniformity} of the difference
roots. For each \(h<p\), the three roots
\(e_h-e_x,\,e_h-e_y,\,e_h-e_z\) must either all belong to \(A\)
or all lie outside \(A\). Under these hypotheses, the four lower ideals
\(I_i=\Phi^+\setminus J_i\) form a \emph{4T packet}.
The 4T relation is
\begin{equation}
 -[I_0]+[3]_q[I_1]-q[3]_q[I_2]+q^3[I_3]=0,
 \qquad [3]_q=1+q+q^2.
 \label{rank:sc3}
\end{equation}
The ideals \(I_i\) decrease with \(i\). For type~\(C\) ideals we
impose \eqref{rank:basic} and \eqref{rank:sc3} only on the basic
and 4T packets just defined, respectively. The relation matrix
\(\mathsf R_n(q)\) has columns indexed by \(\mathfrak I_n\)
and one row of coefficients for each such packet. Set
\[
 \mathcal Q_n({\Bbbk})=\mathcal V_n({\Bbbk})/\operatorname{rowspan}_{\Bbbk}
                   \mathsf R_n(q).
\]
A lower ideal is \emph{split} if it omits a simple root. Equivalently,
it lies in a proper standard Levi subsystem, a root subsystem generated by
a proper subset of the simple roots. Indeed, omitting \(\alpha_k\) excludes
every positive root with a nonzero \(\alpha_k\)-coefficient. The
\emph{proper Levi quotient} \(\mathcal G_n(\Bbbk)\) is the quotient of
\(\mathcal Q_n(\Bbbk)\) by the span of the classes of split ideals.
We set \(\mathcal Q_0(\Bbbk)=\mathcal G_0(\Bbbk)=\Bbbk\).

\subsection{The relations on marked sections}

Let \(G\) be a NUIG with an arbitrary marked set \(M\), and
write \(e(A,B)=e_G(A,B)\). For independent alphabets \(U,V\), define
\begin{equation}\label{rel:K}
 K_{G,M}[U,V]=\sum_{A\sqcup B=V(G)}
 q^{e(A,B)+|M\cap A|}H_{G[A]}[U]H_{G[B]}[V].
\end{equation}
This is the image under \(\omega_U\omega_V\) of the two-palette
coloring sum on \(G\). When \(M\) is a suffix,
\eqref{eq:local-reference} gives \(S_{G,M}[X,Y]=K_{G,M}[U,V_0]\)
over \(\Q(q)\), with \(U,V_0\) as in \eqref{eq:UV}. We prove the
relations over this field and then specialize the path sums at \(q=1\),
where the corner weights are regular.

Write $N_G[v]$ for the closed neighborhood of $v$ in $G$.
Distinct vertices $i,j$ are \emph{true twins} if $N_G[i]=N_G[j]$,
or equivalently if they are adjacent and have identical neighbors
outside the pair.

Consider three natural unit interval graphs $G_0\subset G_1\subset G_2$ on the same
ordered vertex set with the same marked set $M$. In $G_0$, let $i<j$ be
consecutive true twins that are either both marked or both unmarked, and choose
$z\notin N_{G_0}[i]$. We call \((G_0,G_1,G_2)\) a \emph{basic triple
of graphs} if \(G_1\) is obtained by joining \(z\) to \(i\) when \(z<i\)
and to \(j\) when \(z>j\), and \(G_2\) by adding the other edge.

\begin{lemma}[Basic relation for ordered graphs]\label{rel:graph-basic}
For every basic triple of graphs,
\[
 qK_{G_0,M}-[2]_qK_{G_1,M}+K_{G_2,M}=0.
\]
\end{lemma}

\begin{proof}
Applying \(\omega_U\omega_V\) to \eqref{rel:K} and restricting to
finite palettes gives a sum over proper colorings \(\kappa\) with
all \(U\)-colors preceding all \(V\)-colors. Write \(x_a\) for the
variable attached to color \(a\). The weight of \(\kappa\) is
\[
 q^{\operatorname{asc}(\kappa)}
 q^{\#\{v\in M:\kappa(v)\text{ is a }U\text{-color}\}}
 \prod_v x_{\kappa(v)}.
\]
The factor \(q^{e(A,B)}\) accounts for ascents between the two palettes.
Fix the colors outside the twins and an unordered pair of distinct
colors \(a<b\) for the twins. The two assignments have the same monomial
and marking weight. Since the twins are consecutive and have the same
neighbors outside \(\{i,j,z\}\), interchanging their colors preserves
the total number of ascents on all edges except \(ij,iz,jz\).
For \(z>j\) and \(c=\kappa(z)\), Table~\ref{tab:basic} sums the two
local weights, assigning weight zero to an improper coloring.

\begin{table}[htbp]
\centering\normalfont\small
\caption{Local weights for a basic triple of graphs with \(z>j\),
summed over the two assignments of \(a<b\) to the twins.}
\label{tab:basic}
\setlength{\tabcolsep}{12pt}
\begin{tabular}{@{}>{$}c<{$}>{$}c<{$}>{$}c<{$}>{$}c<{$}@{}}
\toprule
\text{Color of }z&G_0&G_1&G_2\\
\midrule
c<a &[2]_q &[2]_q &[2]_q\\
 c\in\{a,b\} &[2]_q&q&0\\
 a<c<b &[2]_q&2q&q[2]_q\\
 c>b &[2]_q&q[2]_q&q^2[2]_q\\
\bottomrule
\end{tabular}
\end{table}

For \(z<i\), interchange the first and last rows. Each row satisfies
the claimed relation. Summing over the color choices proves the relation
for the coloring sums on all finite palettes. Applying
\(\omega_U\omega_V\) in the ring of symmetric functions gives the result.
\end{proof}

Next fix the graph and vary only the marks on consecutive true twins $i<j$. Write
$K_{11},K_{01},K_{00}$ for the functions corresponding to the indicated patterns on
$(i,j)$, where $1$ denotes a marked vertex.

\begin{lemma}[Twin mark relation]\label{rel:twins}
For consecutive true twins $i<j$,
\begin{equation}\label{rel:T}
 K_{11}-[2]_qK_{01}+qK_{00}=0.
\end{equation}
\end{lemma}

\begin{proof}
For \(A\) containing neither twin, the common coefficient in
\eqref{rel:T} is \(1-[2]_q+q=0\). For \(A\) containing both, it is
\(q^2-[2]_qq+q=0\). Pair the remaining sets by interchanging \(i\)
and \(j\). The two induced subgraphs are unchanged up to order-preserving
isomorphism in each part. The marking factors in the relation combine to
\(q-1\) when \(i\) alone lies in \(A\) and to \(-q(q-1)\) when \(j\)
alone lies in \(A\), after removing the common factor from the other marks.
The edge \(ij\) contributes an extra \(q\) to the first term, so the two
terms cancel.
\end{proof}

We now apply the two lemmas to the section graphs, using
\eqref{eq:UV} to recover the path sums. In a basic packet, write
\(\gamma=s_\alpha\beta=\beta+\alpha\) for the second root added.

\begin{proposition}\label{rel:root-basic}
For every basic packet,
\begin{equation}\label{rel:basic}
 q\cS_{I_0}-[2]_q\cS_{I_1}+\cS_{I_2}=0.
\end{equation}
\end{proposition}

\begin{proof}
Group the signings into orbits under \(s_\alpha\).
The stability of \(\Phi^+\setminus I_0\) implies that
\(\alpha\in I_0\) and \(s_\alpha\) permutes \(I_0\setminus\{\alpha\}\).
In a two-element orbit, the pairings with \(\alpha\) are \(2\) and
\(-2\). The second signing has degree shift \(\delta_{I_0}\) one larger
than the first, with the difference coming entirely from \(\alpha\).
The two initial ordered marked graphs agree up to relabeling. A short
simple reflection interchanges opposite signs on consecutive coordinates.
For \(\alpha=2e_n\), changing the sign of coordinate \(n\) leaves its
representative between the positive and negative blocks, and it remains
marked since \(2e_n\in I_0\).

For the signing with positive $\alpha$-pairing, the two added roots have
pairings $t-1,t+1$ for some $t=\pm1$. Reflection interchanges these pairings.
For $\alpha=e_p-e_{p+1}$, the possible roots $\beta$ are
\[
 e_i-e_p,\quad e_i+e_{p+1}\quad (i<p),
 \qquad
 e_{p+1}-e_j,\quad e_{p+1}+e_j\quad (j>p+1).
\]
For $\alpha=2e_n$, only $\beta=e_i-e_n$ with $i<n$ is possible.
Exactly one of the two roots has zero pairing and hence adds a section
edge. Write \(L\) and \(H\) for the values of \(S_{G,M}\) before and
after adding this edge. After removing the common initial power of \(q\),
the orbit contributions for \(t=1\) and \(t=-1\), respectively, are
\[
 ([2]_qL,\ H+qL,\ [2]_qH)
 \quad\text{and}\quad
 ([2]_qL,\ q(L+H),\ q[2]_qH).
\]
Both triples satisfy \eqref{rel:basic} for all $L,H$.

A signing can be fixed only for a short simple root, and the two corresponding signs
must agree. The added roots then have the same pairing, which belongs to
$\{2,0,-2\}$. If it is nonzero, the graph is unchanged and the scalar factors are
$(1,1,1)$ or $(1,q,q^2)$, both of which satisfy the basic relation. If the pairing
is zero, stability implies that either both corresponding long roots
belong to \(I_0\) or neither does, so the marks agree. The representatives
are consecutive in the section order, and \(\alpha\) makes them adjacent.
Stability also gives them the same neighbors outside the pair. They are
therefore true twins in the initial graph. The section graphs form a
basic triple of graphs, so Lemma~\ref{rel:graph-basic} applies.
Summing over the orbits completes the proof.
\end{proof}

Let \(x<y<z\) be the three consecutive coordinates of a 4T packet.
Passing from \(I_{j-1}\) to \(I_j\) removes the \(j\)-th pair of roots
listed in Section~\ref{sec:two-relations}.

\begin{proposition}\label{rel:root-sc3}
For every 4T packet,
\begin{equation}\label{rel:sc3}
 -\cS_{I_0}+[3]_q\cS_{I_1}
       -q[3]_q\cS_{I_2}+q^3\cS_{I_3}=0.
\end{equation}
\end{proposition}

\begin{proof}
Fix the signs outside \(\{x,y,z\}\) and the number \(k\) of positive
signs in the triple. Since \(2e_x\in I_0\), lower closure gives the full
type \(C\) subsystem on \(x,\ldots,n\) in \(I_0\). For \(u<x\) and
\(v\in\{x,y,z\}\), the sum root \(e_u+e_v\) lies above \(2e_v\).
It is absent from \(I_3\) and hence from all four ideals, since none of
the removed pairs contains it. By exterior uniformity, each earlier
coordinate is joined to all three by difference roots or to none of
them. In the section order the positive representatives form a
consecutive block $P$, and the negative representatives form a consecutive block
$N$ in reverse index order. The vertices in each block have identical neighbors
outside the triple. Representatives with index greater than $z$ lie between $P$
and $N$ and are adjacent to all three vertices.

Set \(r=n-z\) and \(\ell=\#\{u<x:\eps_u=-1,\ e_u-e_x\in I_0\}\).
Let \(\delta_{\mathrm{ext}}\) count negative pairings for roots in the
ideal supported entirely outside \(\{x,y,z\}\). All roots meeting the
exterior together contribute the common factor
\[
 q^{\delta_{\mathrm{ext}}+r(3-k)+\ell k}.
\]
Indeed, each negatively signed coordinate of the triple gives one negative pairing
for every index greater than $z$, and each positively signed coordinate gives one
for every index counted by $\ell$. For each $k$ we suppress this common factor but
keep all exterior vertices and edges.

When \(k=0\), the four marked graphs coincide. Roots supported on the
triple contribute \(6,4,2,0\) to the successive degree shifts.
Hence the relation reduces to
\[
 -q^6+[3]_qq^4-q[3]_qq^2+q^3=0.
\]
When $k=1$, let $P$ be the positive vertex and $N_1<N_2$ the negative vertices.
Write \(A,B,C\) for the section functions \(S_{G,M}\) when \(P\)
is adjacent to both negative vertices, to \(N_1\) alone, or to neither,
respectively. A subscript \(1\) or \(0\) indicates whether \(P\) is
marked. Summing over the three signings at each stage gives
\[
 q^3[3]_qA_1,\qquad
 q^3(A_1+B_1+B_0),\qquad
 q^2(B_1+B_0+C_0),\qquad
 [3]_qC_0.
\]
These contributions cancel term by term in \eqref{rel:sc3}.

When $k=2$, let $P_1<P_2$ be the positive vertices and $N$ the negative vertex.
Now let \(A,B,C\) denote the section functions when the neighbors of
\(N\) among the positive vertices are \(\{P_1,P_2\}\), \(\{P_2\}\), or
\(\varnothing\), respectively. The subscripts record the marks of
\(P_1,P_2\) in that order. Table~\ref{tab:sc3} gives the contribution for
each choice of the coordinate represented by \(N\).

\begin{table}[htbp]
\centering\normalfont\small
\caption{Contributions to 4T when \(k=2\), indexed by the negatively signed
coordinate. We omit the common exterior factor.}
\label{tab:sc3}
\setlength{\tabcolsep}{10pt}
\begin{tabular}{@{}>{$}c<{$}>{$}c<{$}>{$}c<{$}>{$}c<{$}>{$}c<{$}@{}}
\toprule
\text{Negatively signed coordinate}&I_0&I_1&I_2&I_3\\
\midrule
x&q^3A_{11}&q^2B_{11}&q^2C_{01}&q^2C_{00}\\
 y&q^2A_{11}&q^2B_{01}&qB_{01}&qC_{00}\\
 z&qA_{11}&qA_{01}&qB_{00}&C_{00}\\
\bottomrule
\end{tabular}
\end{table}

We sum the rows, form the four-term combination, and divide by $q[3]_q$ to obtain
\[
 E=-A_{11}+A_{01}+q(B_{11}-B_{00})
                    -q^2(C_{01}-C_{00}).
\]
In the graphs for \(A\) and \(C\), the positive vertices are consecutive
true twins. When their marks agree, the graphs for \(C,B,A\), in that
order, form a basic triple. Lemmas~\ref{rel:twins}
and~\ref{rel:graph-basic} give
\begin{align*}
 [2]_qA_{01}&=A_{11}+qA_{00},&
 [2]_qC_{01}&=C_{11}+qC_{00},\\
 [2]_qB_{11}&=qC_{11}+A_{11},&
 [2]_qB_{00}&=qC_{00}+A_{00}.
\end{align*}
Substitution gives $[2]_qE=0$, hence $E=0$ in $\Q(q)$.

Finally, when $k=3$, the graph remains fixed. The three active vertices are
consecutive true twins whose marks run through $111,011,001,000$. Let
$G_0,G_1,G_2,G_3$ denote the corresponding functions. The twin mark relation gives
\[
 T_0=G_0-[2]_qG_1+qG_2=0,\qquad
 T_1=G_1-[2]_qG_2+qG_3=0.
\]
The required expression is $-T_0+q^2T_1$. Thus each case contributes zero. Restoring
the common factors and summing over the exterior signs proves \eqref{rel:sc3}.
\end{proof}

\begin{remark}
For two-element orbits in the basic relation and for \(k=0,1\) in 4T, the cancellation
works for any function of the ordered marked graph. The remaining cases
use only Lemmas~\ref{rel:graph-basic} and~\ref{rel:twins}, which apply to
the path sums by Theorem~\ref{thm:local}.
\end{remark}

\subsection{The symmetric-square incidence calculation}\label{rank:actual-appendix}
We next prove the same modular laws for the dot action. For the basic relation,
the spaces \(\mathfrak u_2\subset\mathfrak u_1\subset\mathfrak u_0\)
have orthogonal complements \(\mathfrak H_{I_2}\supset\mathfrak H_{I_1}
\supset\mathfrak H_{I_0}\) under the trace pairing.
Applying \cite[Section~5.4, Eq.~(6.4) and Proposition~6.5]{PS} to the graded
multiplicities gives
\[
 (1+q)F_{I_1}^C=F_{I_2}^C+qF_{I_0}^C.
\]
For the 4T relation we compute the cohomology of four families of flags associated
with symmetric forms on a three-dimensional space. The decomposition
theorem lifts the resulting character identity to an isomorphism of
complexes. The Fourier--Sato transform then passes from the root spaces
to their orthogonal complements, the Hessenberg spaces. We use the
identification of monodromy with the dot action
\cite[Corollary~1.14]{BalCrooks}, \cite[Remark~2.6]{BHL}.
For the rest of this subsection \(G=\mathrm{Sp}_{2n}(\mathbb C)\).

For a 4T packet, set $J_i=\Phi^+\setminus I_i$ and
$E_i=\bigoplus_{\beta\in J_i}\mathfrak g_\beta$. Let \(P\supset B\)
be the standard parabolic subgroup whose Levi subgroup has simple roots
\(\alpha_x,\alpha_y\). Its factor on the coordinates \(x,y,z\) is
\(L=\operatorname{GL}(V)\), where \(V=\mathbb C^3\) has ordered basis
\(v_1,v_2,v_3\). Let \(P\) act on \(M=\operatorname{Sym}^2V\) through
its projection to \(L\), and set
\[
 U_0=0,\quad U_1=\langle v_1^2,v_1v_2\rangle,\quad
 U_2=U_1+\langle v_2^2,v_1v_3\rangle,\quad U_3=M.
\]

\begin{lemma}
\label{rank:symmetric-quotient}
The spaces \(E_0,E_3\) are \(P\)-stable. There is a \(P\)-equivariant
surjection \(\pi:E_3\to M\) with \(E_i=\pi^{-1}(U_i)\) for every \(i\).
\end{lemma}

\begin{proof}
The upper ideals \(J_0,J_3\) give \(B\)-stable spaces. To check
\(P\)-stability, it remains to consider the operators for
\(-\alpha_x,-\alpha_y\), which move between adjacent weights on root
strings. The six sum and long roots on \(x,y,z\) all lie in \(J_3\)
and none lies in \(J_0\). The three difference roots on these
coordinates lie below \(2e_x\), so they are absent from \(J_0\).
They are also absent from \(J_3\), since \(J_3\setminus J_0=K_3\)
contains only sum and long roots.
For \(h<x\), the strings joining \(h\) to the triple lie entirely
inside or entirely outside each ideal. This follows from exterior uniformity for
difference roots and from \(2e_v\in J_3\) for sum roots \(e_h+e_v\)
with \(v\in\{x,y,z\}\), since these sum roots persist at every stage.
The strings joining the triple to coordinates greater than \(z\)
lie in neither upper ideal, since their roots lie below \(2e_x\)
and outside \(K_3\). Neither \(J_0\) nor \(J_3\) contains
\(\alpha_x\) or \(\alpha_y\), so the negative simple root operators
cannot produce a zero weight. This proves stability.

In the matrix realization of \(G\), the six root spaces for sum
and long roots on the triple form a symmetric block on which \(g\in L\)
acts by \(S\mapsto gSg^{\mathsf T}\).
The diagonal and symmetric off-diagonal matrix units correspond to
\(v_i^2\) and \(2v_iv_j\), respectively. Projection to this block identifies
\(E_3/E_0\) with \(M\) and \(E_i/E_0\) with \(U_i\).
The six weights have the same coefficients outside \(\alpha_x,\alpha_y\)
in the simple root basis. Adding a root of the unipotent radical of
\(P\) changes at least one such coefficient. If the sum is a root,
it belongs to \(J_3\) by upper closure and hence to \(J_0\).
Thus the unipotent radical acts trivially on the quotient, as do the
remaining torus factors of the Levi subgroup.
\end{proof}

Let \(B_3\) be the upper triangular Borel subgroup of \(L\). For
\(0\le i\le3\), consider the maps
\[
 \nu_i:L\times_{B_3}U_i\longrightarrow M,\qquad [g,u]\longmapsto gu.
\]
Here \([g,u]=[gb,b^{-1}u]\) for \(b\in B_3\). Each source is a
smooth vector bundle over \(L/B_3\). Its image under
\([g,u]\mapsto(gu,gB_3)\) is the closed incidence variety of pairs
\((Q,gB_3)\) with \(Q\in gU_i\), so \(\nu_i\) is projective.
Regard \(Q\in M\) as a symmetric bilinear form on \(V^*\).
Using the dual flag, write a point of \(L/B_3\) as a line
\(\ell\) in a plane \(H\subset V^*\). In order of increasing \(i\), the conditions
on the flags in \(\nu_i^{-1}(Q)\) are
\[
 Q=0;\qquad Q(\ell,V^*)=0, Q(H,H)=0;\qquad
 Q(\ell,H)=0;\qquad\text{no condition}.
\]
Let \(A_Q=\operatorname{Stab}_L(Q)/\operatorname{Stab}_L(Q)^\circ\)
be the group of connected components of the stabilizer of \(Q\).
The action of the stabilizer on the cohomology of each fiber factors
through \(A_Q\).

\begin{lemma}
\label{rank:incidence-fibers}
The fibers have no odd cohomology. Write \(h=1+q\), \(s=1+q+q^2\),
and \(f=hs\). Table~\ref{tab:fibers} gives the graded \(A_Q\)-characters
\(P_i(Q;q)\) of \(H^{2\bullet}(\nu_i^{-1}(Q);\mathbb C)\), with
\(q^d\) recording degree \(2d\). For a form of rank two, \(\epsilon\)
denotes the nontrivial character of \(A_Q\).

\begin{table}[htbp]
\centering\normalfont\small
\caption{Graded \(A_Q\)-characters of the even cohomology of the fibers
\(\nu_i^{-1}(Q)\), grouped by the rank of \(Q\).}
\label{tab:fibers}
\setlength{\tabcolsep}{13pt}
\begin{tabular}{@{}>{$}c<{$}>{$}c<{$}>{$}c<{$}>{$}c<{$}>{$}c<{$}@{}}
\toprule
\operatorname{rank} Q&P_0&P_1&P_2&P_3\\
\midrule
0&f&f&f&f\\
 1&0&h&h^2&f\\
 2&0&1+\epsilon&1+(2+\epsilon)q&f\\
 3&0&0&h&f\\
\bottomrule
\end{tabular}
\end{table}

\end{lemma}

\begin{proof}
Write \(F_i=(\nu_i^{-1}(Q))_{\mathrm{red}}\). Reduction preserves the
underlying topological space and the stabilizer action on cohomology.
For \(Q=0\), each \(F_i\) is the full flag variety, a projective-line
bundle over \(\mathbb P^2\). For
\(Q\ne0\), the fiber \(F_0\) is empty and \(F_3\) is the full flag
variety. Set \(K=\operatorname{rad}Q\). In rank one, the condition for
\(F_1\) forces \(H=K\), so \(F_1\simeq\mathbb P(K)\). In \(F_2\),
we have \(\ell\subset K\) and may choose any plane containing \(\ell\).
Thus \(F_2\) is a projective-line bundle over \(\mathbb P(K)\).
In rank three, \(F_1\) is empty and \(F_2\) is the smooth conic of
isotropic lines, since \(H=\ell^\perp\).

In rank two \(K\) is a line. The two isotropic lines in \(V^*/K\)
lift to planes \(H_+,H_-\), and \(F_1\) consists of the two flags
\((K,H_\pm)\). In \(F_2\), flags with \(\ell=K\) form a projective
line. If \(\ell\ne K\), the plane \(H=\ell^\perp\) must be \(H_+\)
or \(H_-\). For either plane the flags with that plane form a projective
line meeting the first at \((K,H_\pm)\). The incidence graph of the three
lines is a tree, so \(F_2\) has one class in degree zero and three in
degree two.

For \(r=\operatorname{rank} Q\), the stabilizer has connected unipotent
radical and reductive quotient \(\operatorname{O}_r\times\operatorname{GL}_{3-r}\).
In rank two, the nonidentity component
interchanges the planes $H_+,H_-$ and the corresponding two outer lines while
preserving the central line. This accounts for both occurrences of $\epsilon$. In
odd rank the scalar $-1$ represents the nonidentity component and fixes every flag.
The action on the cohomology of the full flag variety is trivial since $L$ is
connected.
\end{proof}

\begin{proposition}
\label{rank:actual-sc3}
Every 4T packet satisfies
$-F_{I_0}^C+[3]_qF_{I_1}^C-q[3]_qF_{I_2}^C+q^3F_{I_3}^C=0$.
\end{proposition}

\begin{proof}
Let \(C_i=R\nu_{i*}\mathbb C\) be the derived direct image of the
constant sheaf in degree zero. By proper base change, its stalk
cohomology at \(Q\) is the cohomology of \(\nu_i^{-1}(Q)\). A shift
by \([-2r]\) multiplies the corresponding graded character by \(q^r\).
On each orbit, Table~\ref{tab:fibers} gives
\(-q^3P_0+qsP_1-sP_2+P_3=0\) in the representation ring of \(A_Q\).
We claim that in the \(L\)-equivariant derived category of \(M\)
this identity lifts to
\begin{equation}
 C_3\oplus\bigoplus_{r=1}^3C_1[-2r]
 \simeq C_0[-6]\oplus\bigoplus_{r=0}^2C_2[-2r].
 \label{rank:incidence-derived}
\end{equation}
Indeed, the maps are proper and their sources are smooth. The shifted constant
complexes on the sources are semisimple of geometric origin, so the decomposition
theorem expresses their direct images as sums of shifted simple equivariant
intersection complexes \cite[Theorem~6.2.5]{BBD}, \cite[Chapter~I, \S5, p.~42]{BL},
\cite[Theorem~1.4 of the preprint]{Woolf}. The four rank strata are
precisely the \(L\)-orbits. Choose a support maximal under inclusion
among summands on either side. On its open orbit, only summands with
this support contribute. Their restrictions are shifts of irreducible
equivariant local systems, classified by irreducible representations of
\(A_Q\) \cite[Lemma~6(a)]{Sauter}. Equality of the graded stalk
characters gives equal multiplicities for each local system in each
shift. Remove the common summands on both sides and repeat on the
remaining supports. This proves \eqref{rank:incidence-derived}.

By Lemma~\ref{rank:symmetric-quotient}, the incidence varieties over
\(E_3\) are the fiber products
\[
 P\times_B E_i\simeq
 E_3\times_M(L\times_{B_3}U_i).
\]
Pull back \eqref{rank:incidence-derived} along \(\pi:E_3\to M\)
and form the associated bundles over \(G/P\). Since
\(G\times_P(P\times_B E_i)\simeq G\times_B E_i\), proper base
change followed by direct image to \(\mathfrak g\) gives the same
isomorphism with \(C_i\) replaced by \(D_i=R\mu_{E_i*}\mathbb C\).
Here \(\mu_E:G\times_B E\to\mathfrak g\) sends \([g,u]\) to
\(\operatorname{Ad}(g)u\).

Under the trace pairing, \(E_i^\perp=H_i:=\mathfrak H_{I_i}\).
Write \(K_i=R\mu_{H_i*}\mathbb C\) in this proof, and set
\(D=\dim\mathfrak g\) and \(d_i=\dim E_i=d_0+2i\).
With the perverse normalization, the Fourier--Sato transform satisfies
\[
 \operatorname{Four}_{\mathfrak g}(D_i)
       \simeq K_i[D-2d_i].
\]
This follows from the orthogonal-subbundle identity and the compatibility of the
transform with proper direct image, as in
\cite[Section~2.2, equations~(2.3)--(2.4)]{BalCrooks} and \cite[equation~(5.5)]{PS}.
The source bundle and its orthogonal bundle have dimensions \(\dim(G/B)+d_i\) and
\(\dim(G/B)+D-d_i\), respectively. Undoing the perverse normalizations therefore
gives the shift \(D-2d_i\). Applying the transform to the derived isomorphism above
and removing the common shift $D-2d_0-6$ yields
\[
 \bigoplus_{r=0}^2K_1[-2r]\oplus K_3[-6]
   \simeq K_0\oplus\bigoplus_{r=1}^3K_2[-2r].
\]
Over the regular semisimple locus, proper base change identifies the
cohomology sheaves of \(K_i\) with the local systems of Hessenberg
cohomology. Taking even degrees and identifying monodromy with the dot
action gives \([3]_qF_{I_1}^C+q^3F_{I_3}^C=F_{I_0}^C+q[3]_qF_{I_2}^C\)
over \(\mathbb C\). The same identity holds over \(\Q\), since extension
of scalars is injective on the rational representation ring.
\end{proof}

\begin{proposition}[Modular laws for Hessenberg characters]
\label{rank:actual-laws}
The graded Frobenius characteristics \(F_I^C\) satisfy the basic
and 4T relations of Section~\ref{sec:two-relations}.
\end{proposition}

\begin{proof}
The application of \cite[Proposition~6.5]{PS} at the start of this subsection gives
\eqref{rank:basic}, and Proposition~\ref{rank:actual-sc3} gives \eqref{rank:sc3}.
\end{proof}

\section{Endpoint forests and modular uniqueness}
\label{rank:forest-appendix}

At \(q=1\) we use forests to bound the dimension of the space of
solutions to the basic and 4T relations. We first bound the dimension of \(\mathcal G_n(\Q)\),
where split ideals vanish, by the partition number \(p(n)\). We then
restore the split ideals to obtain the bound \(p_2(n)\) for
\(\mathcal Q_n(\Q)\). For the comparison with cohomology we also need
generators of \(\mathcal G_n(\Q)\) given by differences of ideals.
We work over \(\Q\) at \(q=1\) until Section~\ref{rank:deform}.

\subsection{Profiles and labeled endpoints}

Suppose that \(I\) contains \(c>0\) long roots, and set \(m=n-c\).
Since \(L(I)=\{m+1,\ldots,n\}\), the ideal contains all positive roots
supported on the last \(c\) coordinates. Call these coordinates
\emph{terminals} and the first \(m\) coordinates \emph{front vertices}.
No sum root joins two front vertices, since \(e_i+e_j\geq 2e_j\)
for \(i<j\). For each front vertex \(i\), arrange the possible roots
\(e_i\pm e_j\), \(j>i\), in a row with slots in the order
\[
 i+1,\ldots,m,+1,\ldots,+c,-c,\ldots,-1.
\]
For \(i<j\le m\), slot \(j\) represents \(e_i-e_j\).
A terminal \(m+r\) gives two slots, denoted by \(+r\) and \(-r\)
to distinguish them from front vertices. They represent \(e_i-e_{m+r}\)
and \(e_i+e_{m+r}\) at positions \(m+r\) and \(m+2c+1-r\), respectively.
The roots of \(I\) in row \(i\) form an initial segment ending at
position \(h_i\), where \(h_i=i\) for an empty row. We call
\(h=(h_1,\ldots,h_m)\) the \emph{front profile} of \(I\). The possible
profiles are precisely those satisfying
\begin{equation}
 i\leq h_i\leq m+2c,\qquad h_1\leq\cdots\leq h_m.
 \label{rank:profiles}
\end{equation}
The row order and the monotonicity of the endpoints follow from the expansions
\[
\begin{aligned}
 e_i-e_j &= \sum_{t=i}^{j-1}\alpha_t,\\
 e_i+e_j &= \sum_{t=i}^{j-1}\alpha_t+2\sum_{t=j}^{n-1}\alpha_t+\alpha_n,\\
 2e_i    &= 2\sum_{t=i}^{n-1}\alpha_t+\alpha_n.
\end{aligned}
\]
Conversely, \eqref{rank:profiles} ensures that every interval below a difference
root is present. For a sum root \(e_i+e_j\), the row conditions ensure
that all preceding difference slots and all required sum roots in later
rows are present. The long roots below \(e_i+e_j\) are precisely the
\(2e_k\) with \(k\ge j\), all of which already belong to the terminal
subsystem. This proves lower closure.

\begin{figure}[htbp]
\centering
\begin{tikzpicture}[x=1.84cm,y=.67cm,font=\small]
\node at (0,1){Position};
\node at (0,0){Slot};
\foreach \x/\p/\j in {1/2/2,2/3/+1,3/4/-1}{
  \node at (\x,1){\(\p\)};
  \node at (\x,0){\(\j\)};}
\draw[black!55](.5,.5)--(3.5,.5);
\foreach \i/\h in {1/2,2/4}{
  \node at (0,-\i){\(i=\i\)};
  \fill[linkblue!10] (\i-.5,-\i+.5) rectangle (\h-.5,-\i-.5);
  \node at (4.32,-\i){\(h_{\i}=\h\)};
  \foreach \j in {\i,...,3}{\draw[black!42] (\j-.5,-\i-.5) rectangle ++(1,1);}
  \draw[linkblue,very thick] (\h-.5,-\i+.5)--++(0,-1);}
\draw[black!65,dashed](1.5,1.45)--(1.5,-2.5);
\foreach \x/\i/\r in {1/1/e_1-e_2,2/2/e_2-e_3,3/2/e_2+e_3}
  \node at (\x,-\i){\(\r\)};
\end{tikzpicture}
\caption{Front rows of \(I_\circ\). Shaded cells represent roots in the ideal, and
heavy lines mark the row endpoints. The dashed line separates the front vertices
from the terminal slots. The long root \(2e_3\) belongs to the full terminal
subsystem.}
\label{fig:profile}
\end{figure}
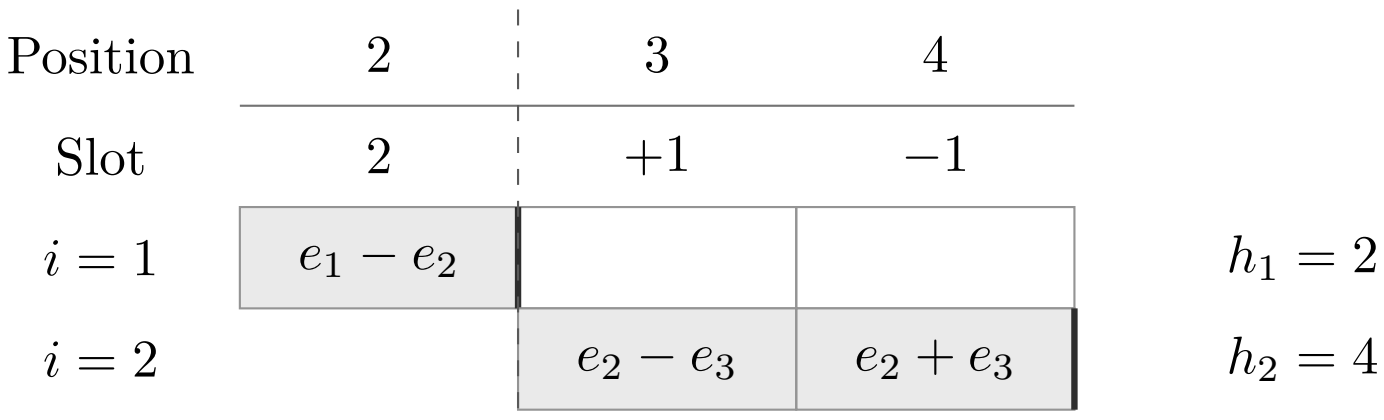

For \(I_\circ\) in Example~\ref{ex:path}, we have \(c=1\) and \(m=2\), so \(3\) is
the only terminal. The first row ends at \(e_1-e_2\), and the second contains
\(e_2-e_3,\,e_2+e_3\). Thus the front profile is \((h_1,h_2)=(2,4)\). The last two slots
in Figure~\ref{fig:profile} correspond to the two possible representatives of the
terminal. The signing \((+,+,-)\) selects the edge in slot \(-1\) of the second row.

For \(c>0\), the ideal is split if and only if some row is empty.
When \(c=0\) and \(n>0\), the ideal is always split since it omits
\(2e_n\).

We now allow any number \(b\ge1\) of slots after the front vertices.
Label the slots \(1,\ldots,b\), in positions \(m+1,\ldots,m+b\).
A profile \(h\) is a nondecreasing list satisfying \(i\le h_i\le m+b\).
Call it \emph{nonsplit} if \(h_i>i\) for all \(i\), and \emph{strict}
if \(h_1<\cdots<h_m\). An \emph{endpoint forest} for \(h\) assigns to
each front vertex \(i\) a parent in position \(f(i)\) with
\(i<f(i)\le h_i\). Orient edges toward the parent. Positions increase
strictly along these edges, so each path ends at a slot. Write \(k_r(f)\)
for the number of front vertices whose paths end at slot \(r\), and
define the \emph{forest polynomial}
\[
 P(h)=\sum_f\prod_{r=1}^b x_r^{k_r(f)}.
\]
A profile with an empty row has no forests, so its polynomial is zero.
The empty profile has polynomial \(1\).

In the undirected graph of allowed parent edges, consecutive front
vertices \(u,u+1\) are true twins precisely when they are adjacent,
have the same possible parents beyond \(u+1\), and occur together or
not at all in every earlier row. We use two moves on such twins.
A \emph{row move} adds the first common missing parent to row \(u+1\)
and then to row \(u\). A \emph{column move} extends an earlier row
ending at \(u-1\) by adding \(u\) and then \(u+1\).
In either move the three successive profiles \(H,M,Y\) must be
nondecreasing. In the vector space over \(\Q\) on the symbols \([h]\),
impose \([H]-2[M]+[Y]=0\) for each move. We call the quotient by these
relations and the symbols of profiles with an empty row the
\emph{endpoint space} for \(m,b\).

For \(b=2c\), use the signed slot order above. Both moves then give
basic packets for \(\alpha_u\). The twin conditions make the
initial complement stable under \(s_{\alpha_u}\). The two added roots
are either both difference roots or both sum roots. The reflection
interchanges them, and the first pairs to \(-1\) with \(\alpha_u^\vee\).

\begin{lemma}[Labeled endpoint coordinates]
\label{rank:endpoints}
The map \([h]\mapsto P(h)\) identifies the endpoint space for \(m,b\)
with the space \(\Q[x_1,\ldots,x_b]_m\) of homogeneous polynomials
of degree \(m\). The classes of strict nonsplit profiles form a basis.
\end{lemma}

\begin{proof}
For either move, temporarily identify \(H,M,Y\) with the corresponding
sets of forests. We construct a bijection from \(M\setminus H\) to
\(Y\setminus M\) preserving all the counts \(k_r\).

For a column move extending row \(j\), every forest in \(M\setminus H\)
contains \(j\to u\). If it also contains \(u\to u+1\), redirect \(j\)
to \(u+1\). Otherwise, interchange the twins throughout the forest.
The presence or absence of the edge \(u\to u+1\) distinguishes the two
cases in the image, so the construction is reversible.

For a row move adding parent \(v\), each forest in \(M\setminus H\)
contains \(u+1\to v\). If \(u\to u+1\) is present, replace it by
\(u\to v\). Otherwise, interchange the twins. In \(Y\setminus M\),
the parent of \(u\) is \(v\). To invert the map, check
whether $u+1$ also has parent $v$. The twin conditions ensure that all redirected
edges are allowed. Both bijections preserve the arrival counts, so
$P(H)-2P(M)+P(Y)=0$.

To prove spanning, consider a nonsplit profile and choose its first repeated
endpoint $h_i=h_{i+1}=v$. Then $v\geq i+2$, and the preceding endpoints are
distinct. If no earlier endpoint equals $i$, decrease both repeated endpoints by
one to obtain $H$ and decrease only the first to obtain $M$. A row move gives
$[h]=2[M]-[H]$.

Otherwise, there is a unique $j<i$ with $h_j=i$. Replace this endpoint by $i-1$ or
$i+1$ to obtain $B,Y$, respectively. A column move gives $2[h]=[B]+[Y]$. Now no
endpoint equal to $i$ precedes row $i$ in $Y$. Decrease the $i$-th endpoint
alone or both repeated endpoints by one to obtain $K_1,K_0$, respectively. A row
move gives $[Y]=2[K_1]-[K_0]$. All these profiles are nondecreasing, since in the
case \(j=i-1\) we have \(i+1\leq v-1\). Substituting for \([Y]\) gives
\(2[h]=[B]+2[K_1]-[K_0]\).

In either case, each profile in the resulting expression for \([h]\)
has a lexicographically smaller pair
\[
 \left(\sum_kh_k,\ \sum_k k h_k\right)
\]
than \(h\). Only \(K_1\) can leave the first sum
unchanged, in which case one unit moves from index \(i\) to \(j<i\).
The procedure therefore terminates and expresses every nonsplit profile
in terms of strict nonsplit profiles.

For linear independence, consider a strict nonsplit profile with \(m>0\).
Suppose the last \(s\) rows are exactly those that can reach a slot
directly, with endpoints \(m+d_1<\cdots<m+d_s\).
At most \(s\) slots can be occupied. To occupy \(s\) slots, these rows
must attach directly to distinct slots. Write the occupied slots in
increasing order as \(j_1<\cdots<j_s\). The first \(k\) of these \(s\)
rows use \(k\) distinct slots in \(\{1,\ldots,d_k\}\), so \(j_k\le d_k\).
The largest such support is
\(D=\{d_1,\ldots,d_s\}\), and on this support each row must use its
last available slot. Let \(h'\) consist of the first \(m-s\) rows,
regarding the last \(s\) front vertices as slots. The contribution from
support \(D\) is
\[
 x_{d_1}\cdots x_{d_s}
       P(h')(x_{d_1},\ldots,x_{d_s}).
\]
Order monomials first by the size of their support, then lexicographically by the
increasing list of its elements, and finally by applying the same rule recursively
after decreasing each positive exponent by one. The displayed formula shows by
induction on \(m\) that the leading coefficient is one, starting
with \(P(\varnothing)=1\). Conversely, the support of a monomial
determines the final \(s\) endpoints of the profile for which it is
the leading monomial. The residual monomial, regarded as a monomial
in the \(s\) occupied variables, determines \(h'\) by induction.
Its endpoints are at most \(m\), so appending the final endpoints
gives a strict nonsplit profile. The coefficient matrix is therefore
unitriangular.
\end{proof}

\subsection{Terminal reflections and the 4T relation}

For \(b=2c\), identify the slot variables with
\(x_{+1},\ldots,x_{+c},x_{-c},\ldots,x_{-1}\), in that order.
The Weyl group \(W(C_c)\) on the terminals permutes the \(c\) pairs
of variables and interchanges the signs within each pair. For a
\(W(C_c)\)-module \(D\), its space of \emph{coinvariants}
\(D_{W(C_c)}\) is the quotient of \(D\) by the linear span of
\(sv-v\) for \(s\in W(C_c)\) and \(v\in D\).

\begin{lemma}[Terminal coinvariants]
\label{rank:terminals}
Imposing the basic relations whose acting simple roots lie in the terminal subsystem
identifies the endpoint space with
\[
 \bigl(\Q[x_{+1},\ldots,x_{+c},x_{-c},\ldots,x_{-1}]_m\bigr)_{W(C_c)}.
\]
\end{lemma}

\begin{proof}
A simple reflection \(s\) in the terminal subsystem exchanges two
adjacent positive slots and the corresponding adjacent negative slots,
except for the last reflection, which exchanges only the two central
slots. Call the boundary between two exchanged slots a \emph{cut}.
When there are two cuts, they are at least two positions apart.
In a strict profile at most one row ends at each cut. If none does,
then \(sP(h)=P(h)\). If just one row ends at a cut, shorten or lengthen
it by one slot to obtain \(h^-,h^+\), respectively. All other sets of
allowed parents are stable under \(s\), so
\[
 (s-1)P(h)=P(h^-)-2P(h)+P(h^+).
\]
This is a basic relation. The cut in row $i$ determines the
ordered pair of added roots as follows.
\[
\begin{array}{@{}ll@{}}
 (e_i-e_{m+r},\,e_i-e_{m+r+1}) & \text{between } {+r} \text{ and } {+(r+1)},\\
 (e_i+e_{m+r+1},\,e_i+e_{m+r}) & \text{between } {-(r+1)} \text{ and } {-r},\\
 (e_i-e_n,\,e_i+e_n)           & \text{between } {+c} \text{ and } {-c}.
\end{array}
\]

If rows end at both cuts, let \(P_{ij}\) be the forest polynomial
obtained by modifying these rows independently, where \(0,1,2\)
mean shortening by one, retaining, and lengthening by one, respectively.
Strictness and the separation of the cuts ensure that all nine profiles
remain nondecreasing. Each side of the resulting square is a basic packet. Since a forest chooses one parent per row, its generating
polynomial is linear in the indicator vector of the allowed parents
in each row separately. Reflection sends the middle vector to the sum
of the two extreme vectors minus the middle vector. Thus
\[
 (s-1)P_{11}=P_{00}+P_{02}+P_{20}+P_{22}
             -P_{01}-P_{10}-P_{12}-P_{21},
\]
which is half the sum of the four basic relations along the sides. Since strict
profiles span by Lemma~\ref{rank:endpoints}, the basic relations generate all
reflection differences. Conversely, in a terminal basic packet, the reflection
preserves the initial parent sets and exchanges the two added slots. It therefore
pairs the new forests at the two steps, so the basic relation vanishes in the
coinvariants. The terminal simple reflections generate $W(C_c)$, proving the claim.
\end{proof}

If \(a,b\) front vertices reach the two slots of a terminal,
respectively, represent the terminal by a variable
\(\theta_{a,b}=\theta_{b,a}\). Set
\[
 \mathcal P=\Q[\theta_{a,b}:a\geq b\geq0],\qquad
 \operatorname{wt}(\theta_{a,b})=1+a+b.
\]
Monomials in the slot variables form a permutation basis. A basis of
the coinvariants is therefore indexed by orbits of monomials, or
equivalently by multisets of the unordered pairs \(\{a,b\}\), which
we call \emph{terminal records}. The \(1\) in the weight counts
the terminal itself, so \(\theta_{0,0}\) represents an unused terminal.
Write \(\mathcal P_n\) for the component of weight \(n\). A product
of \(c\) records has weight \(m+c\) if the arrival counts sum to \(m\).
Thus Lemmas~\ref{rank:endpoints} and~\ref{rank:terminals} identify the
direct sum of the coinvariant spaces over all \(m,c\), including the
rank-zero summand, with the graded vector space underlying \(\mathcal P\).
Imposing the remaining relations gives a graded linear surjection
\begin{equation}
 \pi:\mathcal P\longrightarrow\bigoplus_{n\geq0}\mathcal G_n(\Q).
 \label{rank:terminal-map}
\end{equation}
We defined \(\pi\) only as a linear map. After multiplying a relation
by additional terminal factors, we must again realize the resulting
expression using basic or 4T packets.

For a 4T packet, call the consecutive coordinates \(p,p+1,p+2\)
\emph{active} and abbreviate them to \(1,2,3\). There are \(m=p-1\)
front vertices to their left and \(r=n-p-2\) other terminals, called
\emph{inactive}, to their right. Let \(U=(u_1,u_2,u_3)\) denote the
variables of the positive active slots and \(Z=(Z_1,\ldots,Z_{2r})\)
those of the signed inactive slots. We also use \(Z\) for the set of
these slots. Set \(\eta=m+3+2r\). At stage \(j\), corresponding to
\(I_j\), the first \(j\) active coordinates have become front vertices.
Table~\ref{tab:stages} lists their new row endpoints and allowed parents.
Bold indices denote active front vertices, and \(\pm i\) denote the
signed slots of a surviving active terminal.

\begin{table}[htbp]
\centering\normalfont\small
\caption{Parent choices at the four stages of 4T. For \(i\le j\), column \(i\)
lists the possible parents of active front vertex \(i\). For \(i>j\), it gives the
surviving positive terminal slot.}
\label{tab:stages}
\setlength{\tabcolsep}{7pt}
\begin{tabular}{@{}>{$}c<{$}>{$}c<{$}>{$}c<{$}>{$}c<{$}>{$}c<{$}@{}}
\toprule
j&\text{New endpoints}&1&2&3\\
\midrule
0&\varnothing&+1&+2&+3\\
 1&\eta+1&Z\cup\{+2,+3,-3\}&+2&+3\\
 2&\eta,\eta+1&Z\cup\{\mathbf2,+3\}
                         &Z\cup\{+3,-3\}&+3\\
 3&\eta,\eta,\eta&Z\cup\{\mathbf2,\mathbf3\}
                         &Z\cup\{\mathbf3\}&Z\\
\bottomrule
\end{tabular}
\end{table}

The first \(m\) rows retain their original endpoints, all at most
\(\eta\). By exterior uniformity each initially contains either all
three positive active slots or
none of them, and none contains a negative active slot. Thus the forest
polynomial \(P(U,Z)\) of these rows at stage zero is symmetric in \(U\).
For each choice of parents of the new front vertices, let \(\zeta_i\)
be the variable of the slot reached from active coordinate \(i\), with
\(\zeta_i=u_i\) for \(i>j\). The forest polynomial at stage \(j\) is
\begin{equation}
 \sum_{\text{new parent choices}}
       \left(\prod_{i=1}^j\zeta_i\right)
       P(\zeta_1,\zeta_2,\zeta_3,Z).
 \label{rank:stage-polynomial}
\end{equation}
The extra factors account for the new front vertices. When $r=0$, the last row is
empty at stage three, so this stage contributes zero in the proper Levi quotient.

\begin{lemma}[Spanning by profiles compatible with 4T]
\label{rank:spectators}
For fixed \(m,r\), the stage-zero polynomials \(P(U,Z)\) of front
profiles extending to all four stages span
\(\Q[U,Z]_m^{\mathfrak S_3}\), where \(\mathfrak S_3\) permutes \(U\).
\end{lemma}

\begin{proof}
Over $\Q$, the power sums in $U$ generate the ring of symmetric polynomials in
these variables. It therefore suffices to realize each expression of the form
\[
 P_* = \prod_{i=1}^h p_{d_i}(U)
             \prod_{\nu\in E}Z_\nu^{b_\nu},
 \qquad \sum_i d_i+\sum_{\nu\in E}b_\nu=m,
\]
where \(E\subseteq[2r]\) and all displayed exponents are positive.
If \(h+|E|=0\), take the empty profile. Otherwise, use the last
\(h+|E|\) front vertices as auxiliary vertices, one for each factor.
Temporarily regard them as labeled slots for the preceding vertices.
By Lemma~\ref{rank:endpoints}, a linear combination of forest polynomials
realizes the monomial with the corresponding exponents \(d_i-1\) and
\(b_\nu-1\). All endpoints in this combination are at most \(m\).
The auxiliary vertices themselves supply the remaining unit of weight
for each factor.

Give the first \(h\) auxiliary vertices endpoint \(m+3\). Index the rest
by \(\nu\in E\) in increasing order and give them endpoints
\(m+3+\nu-\epsilon_\nu\), with \(\epsilon_\nu\in\{0,1\}\). These
choices give nondecreasing profiles and allow all difference roots among
the auxiliary vertices. Appending the endpoints of Table~\ref{tab:stages}
gives a valid profile at each stage. At stage zero each auxiliary row
contains all three positive active slots and no negative active slot,
while all earlier rows end before the triple. This proves exterior uniformity.

For each \(\nu\in E\), subtract the polynomial with \(\epsilon_\nu=1\)
from that with \(\epsilon_\nu=0\). Only forests in which the corresponding
vertex has direct parent \(Z_\nu\) survive. The terms in which the first
\(h\) auxiliary vertices all attach directly to the active triple
contribute \(P_*\).

In each remaining term some auxiliary vertex points to a later one.
Fix all edges among them and all attachments to inactive terminals.
For each direct attachment to the triple, summing over the active slots
gives a power sum of degree equal to the total weight of the attached
subtree. The resulting product has fewer than \(h\) power-sum factors
and the same total degree, so induction on \(h\) eliminates these terms.
When \(h=0\), the finite differences have already forced all attachments.
\end{proof}

We now express the four stages as operators on \(\mathcal P\).
For \(s\ge1\), let \(C_s\) be multiplication by \(\theta_{s-1,0}\)
and define the derivation \(D_s\) and the operator \(T_s\) by
\[
 D_s\theta_{a,b}=\theta_{a+s,b}+\theta_{a,b+s},
 \qquad T_s=C_s-D_s.
\]
Let \(H_{a,b}\) denote multiplication by \(\theta_{a-1,b}\) for
\(a\ge1\) and \(b\ge0\). Operators act from right to left.
In this argument \(\operatorname{Sym}\) averages over all six permutations
of three arguments, counting repetitions.

\begin{lemma}[The cubic relation]
\label{rank:cubic}
For $s,t,u\geq1$, put $N=s+t+u$ and
\[
 R_{s,t,u}=\operatorname{Sym}
   \bigl(T_sT_tT_u-2T_{s+t}T_u-T_uT_{s+t}+2T_N\bigr).
\]
Then $\pi(R_{s,t,u}P)=0$ for every $P\in\mathcal P$.
\end{lemma}

\begin{proof}
By linearity it suffices to consider a monomial \(P\) in the terminal
records. Label all its terminals, including the unused ones, and
represent \(P\) by a monomial \(Z^\gamma\) in their signed slots.
Apply Lemma~\ref{rank:spectators} with \(r\) equal to the number of these
terminals and \(m=|\gamma|+s+t+u-3\) to express
\(Z^\gamma\operatorname{Sym}(u_1^{s-1}u_2^{t-1}u_3^{u-1})\)
as a linear combination of stage-zero polynomials. By
\eqref{rank:stage-polynomial}, the four stages, after passage to terminal
records, give \(\operatorname{Sym}(S_j)P\) for the following operators.
\begin{align*}
 S_0={}&C_sC_tC_u,\\
 S_1={}&C_tC_uD_s+2C_{s+t}C_u+H_{u,s}C_t,\\
 S_2={}&C_uD_sD_t+C_uD_{s+t}
       +(2C_{u+t}+H_{u,t})D_s
       +2C_N+H_{u+s,t}+H_{u,s+t},\\
 S_3={}&D_sD_tD_u+3D_{s+t}D_u+2D_N.
\end{align*}
Summing over the attachments of a front vertex of total weight $s$ to the
signed slots of the inactive terminals gives the action of $D_s$.
Attaching it to the positive slot of an active terminal of weight $t$ gives
$C_{s+t}$, while attaching it to the negative slot gives $H_{t,s}$. At stage one,
two positive active targets and one negative target are available. At stage two, the
two front vertices can reach inactive terminals independently or along a chain,
giving the first two terms of $S_2$. Attaching one vertex to an inactive terminal
and the other to an active terminal gives the third term.
The four remaining choices give the last three terms. At stage three,
there are three choices for a single edge between active vertices and
two increasing trees with two such edges. These counts include all
multiplicities when weights coincide.

Write \([A,B]=AB-BA\). The Leibniz rule gives
\[
 [D_s,D_t]=0,\quad [D_s,C_t]=C_{s+t}+H_{t,s},\quad
 [D_s,H_{a,b}]=H_{a+s,b}+H_{a,b+s}.
\]
Expanding \(T_s=C_s-D_s\) and moving all derivations to the right gives
\(R_{s,t,u}=\operatorname{Sym}(S_0-3S_1+3S_2-S_3)\).
The coefficients are the negatives of the 4T coefficients at \(q=1\).
Every profile in the linear combination extends to a 4T packet, so
\(\pi(R_{s,t,u}P)=0\).
\end{proof}

\subsection{Parity straightening and the rank bound}
We use the cubic relation to obtain a spanning set indexed by
partitions. The two lists in the Frobenius coordinates of a partition
will come from the odd and even positions in a word of operators.

\begin{proposition}
\label{rank:proper-upper}
For every $n\geq0$, $\dim_{\Q}\mathcal G_n(\Q)\leq p(n)$.
\end{proposition}

\begin{proof}
Set $Y_{s,t}=H_{s,t}-H_{t,s}$ for $s,t\geq1$. The commutator identities are
\[
 [T_s,T_t]=Y_{s,t},\qquad
 [T_k,Y_{s,t}]=-Y_{s+k,t}-Y_{s,t+k},\qquad
 [Y_{a,b},Y_{s,t}]=0.
\]
Thus the operators \(T_s\) for \(s\ge1\) and \(Y_{s,t}\) for
\(1\le s<t\) span a Lie algebra \(\mathfrak a\). They raise weight by \(s\) and \(s+t\),
respectively. To prove independence, fix a weight \(N\) and evaluate
the operators of this weight at \(1\in\mathcal P\). This gives
\[
 T_N(1)=\theta_{N-1,0},\qquad
 Y_{s,N-s}(1)=\theta_{N-s,s-1}-\theta_{N-1-s,s}
 \quad(1\leq s<N-s).
\]
These vectors are the first term and the successive differences of the list
$\theta_{N-1-j,j}$, $0\leq j\leq\lfloor(N-1)/2\rfloor$, so they are linearly
independent.

Fix a total order on this Lie algebra basis and write \(U(\mathfrak a)\)
for its universal enveloping algebra. For a weakly increasing product
of \(k\) basis operators evaluated at \(1\), the component with
\(k\) terminal factors is the
product of the individual evaluations. Indeed, $C_s$ increases the number of
terminals by one, $D_s$ preserves it, and $Y_{s,t}$ acts by multiplication by a
linear combination of single terminal records. These leading products form a
monomial basis in the new coordinates. By the Poincaré--Birkhoff--Witt (PBW) theorem
and triangularity with respect to the number of terminals, we obtain a
weight-preserving isomorphism of vector spaces
\[
 \operatorname{ev}:U(\mathfrak a)\longrightarrow\mathcal P,
 \qquad A\longmapsto A(1).
\]
By Lemma~\ref{rank:cubic}, the composite
\(\pi\circ\operatorname{ev}\) kills every \(R_{s,t,u}A\), so it
induces a surjection
\[
 \mathcal M:=U(\mathfrak a)\big/
      \sum_{s,t,u\geq1}R_{s,t,u}U(\mathfrak a)
       \longrightarrow\bigoplus_n\mathcal G_n(\Q).
\]
The denominator is a right ideal. This step uses only the linearity
of \(\pi\).

Assign length one to \(T_s\) and length two to \(Y_{s,t}\). Filtering
the enveloping algebra by the total length of PBW monomials gives the
associated graded algebra
\[
 H=U\bigl(V\oplus\textstyle\bigwedge^2 V\bigr),
 \qquad V=\bigoplus_{s\ge1}\Q v_s,\qquad \operatorname{wt}(v_s)=s,
\]
where \([a,b]=a\wedge b\) for \(a,b\in V\) and \(\bigwedge^2V\) is
central. Indeed, \([T_s,T_t]=Y_{s,t}\) preserves length, whereas
\([T_k,Y_{s,t}]\) lowers it. This gives a surjection from \(H\) onto
the associated graded algebra by sending \(v_s\) to the class of
\(T_s\). Comparing the ordered PBW bases proves injectivity. The highest
length terms of \(R_{s,t,u}\) are the symmetrized cubics in the \(v_s\).
Writing \(S\) for their span, we obtain a surjection
\(H/SH\to\operatorname{gr}\mathcal M\).

We claim that the right ideal $SH$ is two-sided. By polarization, $S$ is spanned
by the cubes $x^3$ with $x\in V$. For $x,y\in V$, set $Z=[x,y]$, which is central.
Since $\operatorname{Sym}(xxy)=x^2y-Zx$, we have
\[
 x^3y-\operatorname{Sym}(xxy)x=2Zx^2\in SH,
 \qquad yx^3=x^3y-3Zx^2\in SH.
\]
Thus left multiplication by elements of $V$ preserves the ideal. Since these
elements generate $H$, the claim follows for $SH$.

For \(a,b,c\in V\), centrality of the commutators gives
\(2\operatorname{Sym}(abc)=abc+cba\). Conversely,
\([[a,b],c]=(abc+cba)-(bac+cab)\), so the relations \(abc+cba=0\)
force these commutators to be central. Writing \(T(V)\) for the tensor
algebra on \(V\), we thus have
\[
 H/SH\simeq T(V)/(abc+cba:a,b,c\in V).
\]
Exchanging letters two positions apart changes the sign of a word.
Separate the letters in odd positions from those in even positions,
retaining their order in each list. The exchanges are precisely the
adjacent transpositions within each list. Thus the length-\(k\)
component, as a vector space graded by weight, is
\[
 \bigwedge^{\lceil k/2\rceil}V
     \otimes\bigwedge^{\lfloor k/2\rfloor}V.
\]
Using the basis \(v_s\) of \(V\), index the exterior monomials by
strictly decreasing lists of positive integers \(A_1>\cdots>A_h\)
and \(L_1>\cdots>L_l\), where \(h=l\) or \(h=l+1\).
Use \(A_i-1\) as the arm lengths and \(L_i\) as the leg lengths of
the diagonal boxes of a partition, appending a final zero leg if
\(h=l+1\). These lists give the Frobenius coordinates of the partition.
The inverse adds one to each arm length and deletes the
final zero leg if present. The size of the partition is $\sum_i A_i+\sum_jL_j$, the
weight of the word. Thus $H/SH$ has dimension $p(n)$ in weight $n$.

Since length is bounded by weight, passage to the associated graded space preserves
the dimension of every weight component. The two surjections now give the claimed
bound.
\end{proof}

To restore the split ideals, first consider type \(A\). Let
\(\mathcal A_k\) be the space over \(\Q\) on lower ideals of type
\(A_{k-1}\) on \(k\ge1\) ordered coordinates, modulo their basic
relations, and set \(\mathcal A_0=\Q\). Concatenating two ideals places
their coordinates in successive blocks and adds no roots across the
cut. This operation respects the relations and makes
\(\mathcal A=\bigoplus_{k\ge0}\mathcal A_k\) an associative graded
algebra. Write \(K_k\) for the complete block consisting of all
\(e_i-e_j\) with \(1\le i<j\le k\), or for its class in \(\mathcal A_k\).

\begin{lemma}
\label{rank:type-a-blocks}
The products $K_{\lambda_1}\cdots K_{\lambda_\ell}$ indexed by $\lambda\vdash k$
span $\mathcal A_k$.
\end{lemma}

\begin{proof}
The case \(k=0\) is immediate. For \(k\ge1\), take the further
quotient by the span of the split ideals. Regard the last coordinate
as the only slot. The path \(\operatorname{Path}_k\), with
\(h_i=i+1\), is the unique strict nonsplit profile. By
Lemma~\ref{rank:endpoints} its class spans the quotient, since the
twin moves on the front vertices are basic relations in type \(A\).
The forest polynomial of any profile is
\(x^{k-1}\prod_{i<k}(h_i-i)\), since every path ends at the same slot.
In particular,
$[K_k]=(k-1)![\operatorname{Path}_k]$ in the quotient. An empty row $h_i=i$ splits
the ideal at $i$. Induction thus expresses every ideal as a linear combination of
products of complete blocks, with the factors initially in arbitrary order.

To show that the blocks commute, form \(E_{a,b}\) by deleting
from \(K_N\) all roots \(e_i-e_j\) with \(i\le a\) and \(j>N-b\),
where \(a,b\ge0\) and \(a+b\le N\). For \(a,b>0\), let \(U\) be
the result of restoring the first missing entry in row \(a\).
Restoring the row from left to right gives \(b\) equal increments
by the column moves. Restoring the first missing column from bottom
to top gives \(a\) equal increments by the row moves. Each move gives a basic relation
because the root joining the two active vertices is present, their other outgoing
endpoints agree, and each earlier row contains both vertices or neither. Both
procedures begin by passing to $U$, so
\[
 \frac{[E_{a-1,b}]-[E_{a,b}]}{b}
 = [U]-[E_{a,b}]
 =\frac{[E_{a,b-1}]-[E_{a,b}]}{a}.
\]
It follows that $(b-a)[E_{a,b}]=b[E_{a,b-1}]-a[E_{a-1,b}]$. Induction on $a+b$ gives
$[E_{a,b}]=[E_{b,a}]$. The equality holds on both axes and on the diagonal.
Elsewhere, compare the two recurrences and divide by $b-a$. Taking $a+b=N$ now gives
$K_aK_b=K_bK_a$. We can therefore arrange the factors in the order specified by a
partition.
\end{proof}

\begin{proposition}
\label{rank:upper-bound}
For every $n\geq0$,
\[
 \dim\mathcal Q_n(\Q)
 \leq\sum_{j=0}^n p(n-j)\dim\mathcal G_j(\Q)
 \leq p_2(n).
\]
\end{proposition}

\begin{proof}
Write \(\mathcal Q=\bigoplus_{j\ge0}\mathcal Q_j(\Q)\).
Concatenating a type \(A\) ideal on \(k\) coordinates with a type \(C\)
ideal on \(j\) coordinates gives a map
\(\mathcal A_k\otimes\mathcal Q_j(\Q)\to\mathcal Q_{k+j}(\Q)\).
A simple reflection internal to one block fixes the other block and
permutes the positive roots outside the two subsystems. Thus basic packets
extend across the cut. For a 4T packet in the suffix, all
roots crossing the cut
belong to the upper ideal at every stage, so exterior uniformity is preserved. The
action is thus well defined and associative.

If $\alpha_k$ is absent, every root with positive $\alpha_k$-coefficient is also
absent, since it lies above $\alpha_k$. The ideal therefore splits into a prefix of
type \(A\) and a suffix of type \(C\). For $k=n$, the suffix is empty. Conversely,
any nonempty type \(A\) prefix forces the simple root at the cut to
be absent. Thus the split classes span \(\mathcal A_{>0}\mathcal Q\),
where \(\mathcal A_{>0}=\bigoplus_{k>0}\mathcal A_k\).
Choose lifts in \(\mathcal Q_j(\Q)\) of a basis of
\(\mathcal G_j(\Q)\), and let \(V_j\) be their span.
Induction gives \(\mathcal Q_n(\Q)=\sum_{j=0}^n\mathcal A_{n-j}V_j\).
The bounds follow from Lemma~\ref{rank:type-a-blocks} and
Proposition~\ref{rank:proper-upper}.
\end{proof}

\subsection{Long-root differences at \texorpdfstring{\(q=1\)}{q = 1}}
\label{rank:lt-appendix}

In the poset of lower ideals ordered by inclusion, we call a cover
\(J\lessdot I\) a \emph{long-root cover} if \(I=J\sqcup\{2e_i\}\) for some \(i\).
We first prove a spanning result at \(q=1\) using the endpoint
map \eqref{rank:terminal-map}. We then deform the relations to obtain
Corollary~\ref{rank:relative-comparison}.

If \(I=J\sqcup\{2e_i\}\) is a long-root cover, then \(i\) is the
least element of \(L(I)\). Indeed, any \(2e_u\) with \(u<i\) would
force \(2e_i\in J\). The coordinates \(i,\ldots,n\) support a full
subsystem of type \(C\). Likewise, no root \(e_u+e_i\) with \(u<i\)
can belong to \(I\). Conversely, put \(i=m+1\) and \(c=n-m\ge1\).
Write \(i^+\) and \(i^-\) for the slots \(+1\) and \(-1\) of the
first terminal. Every nondecreasing profile satisfying
\[
 j\leq h_j\leq m+2c-1\qquad(1\leq j\leq m)
\]
determines an ideal $I_h$ with this full tail. Setting $J_h=I_h\setminus\{2e_i\}$
gives a long-root cover $J_h\lessdot I_h$. Indeed, the upper bound excludes the last slot $i^-$ and
hence every earlier root $e_u+e_i$. All roots strictly below $2e_i$ remain in the
full tail. Every root strictly above \(2e_i\) is either \(2e_u\) with \(u<i\) or
\(e_u+e_v\) with \(u<v\le i\). Roots of the first kind are absent, and those of the
second kind would force the excluded root \(e_u+e_i\).

In $J_h$, coordinate $i$ becomes the last front vertex and can take any of the
$2(c-1)$ remaining signed slots as its parent. The earlier rows retain their parent
choices, since $i^+$ now denotes this front vertex and $i^-$ was inaccessible from
the start. When $c=1$, the new front vertex has an empty row, so $J_h$ is split.

Write \(P_I\) in this subsection for the forest polynomial of the
profile of \(I\), with value zero for a positive-rank ideal having
no terminals. Let \(u\) be the variable for \(i^+\) and \(x\) the
list of variables for the other \(2(c-1)\) slots. Moving \(i\) from
the terminals to the front vertices gives
\begin{equation}
 P_{J_h}(x)=\sum_{z\in x}zP_{I_h}(u=z,x).
 \label{rank:demotion}
\end{equation}
Indeed, first choose the original parents, then the new parent of \(i\)
with variable \(z\). Each vertex that previously reached \(i\) now
reaches the new parent, as does \(i\) itself. For \(c=1\) the sum
is empty.

\begin{lemma}
\label{rank:T-realization}
For every $s\geq1$ and every homogeneous $P\in\mathcal P$, the element $\pi(T_sP)$
is a linear combination of the differences $[I]-[J]$ associated with long-root
covers $J\lessdot I$.
\end{lemma}

\begin{proof}
It suffices to consider a monomial \(P=\prod_{j=1}^{c-1}\theta_{a_j,b_j}\).
Label the terminals distinctly even when their records coincide and
write \(x_{j,+},x_{j,-}\) for the variables of terminal \(j\).
Set \(m=s-1+\sum_j(a_j+b_j)\).
Apply Lemma~\ref{rank:endpoints} with \(b=2c-1\), retaining \(u\)
and excluding only \(i^-\). By surjectivity, we can express
\[
 u^{s-1}\prod_j x_{j,+}^{a_j}x_{j,-}^{b_j}
\]
as a finite rational linear combination of the forest polynomials $P_{I_h}$. Use the
same coefficients for the long-root covers $J_h\lessdot I_h$. Passing to terminal records for the
larger ideals gives $\theta_{s-1,0}P=C_sP$. For the smaller ideals,
formula~\eqref{rank:demotion} gives
\[
 \sum_{z\in x} z^s\prod_j x_{j,+}^{a_j}x_{j,-}^{b_j},
\]
whose terminal record is $D_sP$. Counting each signed choice separately gives the
correct multiplicities for equal exponents and repeated terminal records.
Subtracting the two expressions gives $T_sP$. Applying the linear map $\pi$ proves
the claim.
\end{proof}

\begin{lemma}
\label{rank:T-span}
For every $n\geq1$,
\[
 \mathcal P_n=\sum_{s=1}^n T_s(\mathcal P_{n-s}).
\]
\end{lemma}

\begin{proof}
By the weight-preserving PBW isomorphism \(A\mapsto A(1)\) in the proof of
Proposition~\ref{rank:proper-upper}, products of the operators \(T_s\) and
\(Y_{s,t}\) applied to \(1\) span \(\mathcal P\). Replace each \(Y_{s,t}\) by
\([T_s,T_t]\). Every resulting word of weight \(n>0\) is nonempty
and hence begins with some \(T_s\), \(1\le s\le n\).
This proves one inclusion. The reverse follows since \(T_s\)
raises weight by \(s\).
\end{proof}

\begin{proposition}
\label{rank:lt-at-one}
For every $n\geq1$, the classes of the differences $[I]-[J]$ associated with
long-root covers $J\lessdot I$ span $\mathcal G_n(\Q)$ at $q=1$.
\end{proposition}

\begin{proof}
The endpoint map $\pi$ in \eqref{rank:terminal-map} is surjective. By
Lemma~\ref{rank:T-span}, its domain in positive weight is a sum of images of the
operators $T_s$. Lemma~\ref{rank:T-realization} realizes the image of each such
summand by differences along long-root covers, proving the assertion.
\end{proof}

\subsection{Deformation to the graded setting}\label{rank:deform}
We now transfer the spanning result from \(q=1\) over \(\Q\) to
indeterminate \(q\) over \(\Q(q)\). Write \(\Bbbk\) for the
corresponding field.

\begin{corollary}[The relative comparison criterion]
\label{rank:relative-comparison}
Let \(n\ge1\) and let \(E\) be a \(\Bbbk\)-vector space.
Suppose \(g:\mathfrak I_n\to E\), \(I\mapsto g_I\), satisfies the basic
and 4T relations. If \(g_I=0\) for every split ideal and \(g_I=qg_J\)
for every long-root cover \(J\lessdot I\), then \(g=0\).
\end{corollary}

\begin{proof}
Let \(N_n=|\mathfrak I_n|\). At \(q=1\), augment \(\mathsf R_n(1)\)
by the unit rows \([I]\) for split ideals and the rows \([I]-[J]\)
for long-root covers \(J\lessdot I\). By
Proposition~\ref{rank:lt-at-one}, these rows span \(\Q^{N_n}\).
Choose $N_n$ linearly independent rows. Replace the selected basic and 4T rows by
their polynomial versions in $q$, leave the split rows unchanged, and replace each
selected difference by $[I]-q[J]$. The determinant of the resulting square matrix is
nonzero at $1$, so the matrix is also invertible over $\Q(q)$. Since the linear extension
of $g$ annihilates these rows, $g=0$ over either field.
\end{proof}

Section~\ref{cmp:section} applies Corollary~\ref{rank:relative-comparison}
to prove Main Theorem~\ref{main:signed}. Appendix~\ref{app:canon} shows
that the bound in Proposition~\ref{rank:upper-bound} is sharp.

\section{Restriction and the identification with cohomology}
\label{cmp:section}\label{geom:section}\label{sec:actual-geometry}

\subsection{Restriction data for the comparison}\label{sec:comparison-inputs}

We compare \(\cS_I\) and \(F_I^C\) by induction on \(n\).
For each family, adding a long root multiplies its value at \((qZ,Z)\)
by \(q\). To obtain the corresponding relation for the difference of
the two families at independent alphabets, we study the effect of
replacing \((X,Y)\) by \((X+Z,Y+Z)\).

For \(B\subseteq[n]\), let \(I|B\) consist of the roots of \(I\)
supported on \(B\), with these coordinates relabeled in increasing
order. The corresponding reflected graph is the induced subgraph on
the pairs \(\{i,\bar i\}\) with \(i\in B\). It is a reflection-invariant
NUIG, so \(I|B\) is again a type \(C\) lower ideal by
Section~\ref{sec:graphs}. For a \emph{partial signing}
\(\eta\in\{0,\pm1\}^n\), define
\[
 \operatorname{supp}\eta=\{i:\eta_i\ne0\},\qquad
 \delta_I(\eta)=\#\{\alpha\in I:\langle\alpha,\eta\rangle<0\}.
\]
Let \(G_\eta\) be the ordered induced subgraph of \(\Gamma(I)\)
on the vertices \(i\) with \(\eta_i=1\) and \(\bar i\) with
\(\eta_i=-1\). It is an induced subgraph of the section graph of any
full signing extending \(\eta\), hence a NUIG. For \(A\subseteq[n]\), set
\begin{equation}\label{native:Gamma}
 \Gamma_{I,A}[Z]
 =\sum_{\operatorname{supp}\eta=A}
 q^{\delta_I(\eta)}H_{G_\eta}[Z].
\end{equation}
The exponent \(\delta_I(\eta)\) also counts negative pairings with
roots having only one coordinate in \(A\). We will show that
both families \(\mathcal H=\cS\) and \(\mathcal H=F^C\) satisfy
\[
 \mathcal H_I[X+Z,Y+Z]
  =\sum_{A\sqcup B=[n]}\Gamma_{I,A}[Z]\mathcal H_{I|B}[X,Y].
\]
The term for \(A=\varnothing\) is \(\mathcal H_I[X,Y]\), and every
other term involves a smaller rank. The coefficient \(\Gamma_{I,A}\)
counts weighted sections on \(A\) for the path sum and records the graded
contributions of parabolic cosets for the dot action. We prove this
translation identity, the specialized long-root relation, and the
factorization for split ideals for both families.

\subsection{Long roots and parabolic restriction}

At \((X,Y)=(qZ,Z)\) the auxiliary alphabets in \eqref{eq:UV} reduce to \(U=Z\) and
\(V_0=0\). By homogeneity, only the term with empty second block survives in
\eqref{eq:local-reference}, giving
\begin{equation}\label{native:local-diagonal}
 S_{G,M}[qZ,Z]=q^{|M|}H_G[Z].
\end{equation}
Here the power of \(q\) on the right is a scalar, and \(qZ\) on the left is the
plethystic substitution in \eqref{eq:plethysm}.

\begin{proposition}[Long-root relation for the path sum]\label{native:long-root}
For every long-root cover \(I=J\sqcup\{2e_i\}\),
\[
 \cS_I[qZ,Z]=q\cS_J[qZ,Z].
\]
\end{proposition}
\begin{proof}
Fix a signing \(\eps\). The section graph is unchanged, since the
section contains only one endpoint of the new edge. If \(\eps_i=-1\),
the vertex is already marked and
\(\delta_I(\eps)=\delta_J(\eps)+1\). If \(\eps_i=1\), the vertex
acquires a mark and \(\delta_I(\eps)=\delta_J(\eps)\).
In either case the sum of the degree shift and the number of marks
increases by one. By \eqref{native:local-diagonal}, the contribution
of this signing is therefore multiplied by \(q\).
\end{proof}

\begin{proposition}[Common-alphabet identity for the path sum]
\label{native:common-shift}
For independent alphabets \(X,Y,Z\),
\begin{equation}\label{native:common-shift-eq}
 \cS_I[X+Z,Y+Z]
 =\sum_{A\sqcup B=[n]}\Gamma_{I,A}[Z]\cS_{I|B}[X,Y].
\end{equation}
\end{proposition}
\begin{proof}
Adding \(Z\) to both alphabets fixes \(U\) and sends \(V_0\) to
\(V_0+Z\) in \eqref{eq:UV}. Applying the ordinary coproduct
\eqref{eq:ordinary-coproduct} to the second factor of
\eqref{eq:local-reference} and using associativity gives
\[
\begin{aligned}
 S_{G,M}[X+Z,Y+Z]
 &=\bigl(S[X,Y]\star H[Z]\bigr)(V(G))\\
 &=\sum_{B\sqcup A=V(G)}q^{e_G(B,A)}
 S_{G[B],M\cap B}[X,Y]H_{G[A]}[Z].
\end{aligned}
\]
When \(G=G_\eps\), we label each vertex by its coordinate index and keep the order
of the chosen representatives. Let \(\eta_A\) be the restriction of \(\eps\) to
\(A\), extended by zero. We verify the identity
\begin{equation}\label{native:cost-splitting}
 \delta_I(\eps)+e_{G_\eps}(B,A)
 =\delta_I(\eta_A)+\delta_{I|B}(\eps|B)
\end{equation}
one root at a time. A root supported on one side of the cut contributes
equally to both sides. For a root with one coordinate in each part,
the full pairing is the sum of two numbers in \(\{\pm1\}\).
If the pairing is nonzero, it has the sign of the summand on \(A\),
and the root gives no section edge. If it is zero, write the root as
\(e_u-e_v\) with \(u<v\) the corresponding representatives in the
section. Its pairing with \(\eta_A\) is \(-1\) precisely when \(u\)
belongs to the \(B\)-part and \(v\) to the \(A\)-part, exactly the
condition counted by \(e_{G_\eps}(B,A)\).
This proves \eqref{native:cost-splitting}.

The graph and marks on \(B\) coincide with those for the restricted ideal. Multiply
the convolution formula by \(q^{\delta_I(\eps)}\) and use
\eqref{native:cost-splitting} to separate the signs on the two sides of the cut.
Summing first over signs on \(A\) and then on \(B\) gives
\eqref{native:common-shift-eq}.
\end{proof}

Suppose \(I\) lies in a standard Levi subsystem with type \(A\)
blocks on successive intervals \(B_1,\ldots,B_r\) and a final type \(C\)
block on \(B_0\), possibly empty. Let \(G_j\) be the ordered graph on
\(B_j\) with edges \(a<b\) for which \(e_a-e_b\in I\).

\begin{proposition}[Levi factorization of the path sum]\label{native:levi}
Under these hypotheses,
\begin{equation}\label{native:levi-eq}
 \cS_I[X,Y]
 =\left(\prod_{j=1}^r H_{G_j}[X+Y]\right)
   \cS_{I|B_0}[X,Y].
\end{equation}
The restriction to each type~\(A\) block may be any lower ideal of the
corresponding subsystem.
\end{proposition}
\begin{proof}
Since no root of the ideal meets two blocks, we can choose the signed
representatives and path covers independently on each block, and their weights
multiply. Consider a type~\(A\) block with graph \(G\). A signing divides its
indices into the positive and negative sets \(P\) and \(N\), respectively. The
section graph is the disjoint union of \(G[P]\) and the graph obtained by reversing
the order on \(G[N]\). Exactly the vertices of the second graph are
marked. Theorem~\ref{thm:local} gives
\[
 S_{G,V(G)}[X,Y]=H_G[X],\qquad
 S_{G,\varnothing}[X,Y]=H_G[Y].
\]
Within this block the only negative pairings occur for differences
\(e_i-e_j\) with \(i\in N\) and \(j\in P\). Thus the contribution of
the signing is \(q^{e_G(N,P)}H_{G[N]}[X]H_{G[P]}[Y]\), using the
invariance of \(H\) under order reversal explained after
\eqref{eq:ordinary}. Summing over \(N\sqcup P\) and applying
\eqref{eq:ordinary-coproduct} gives \(H_G[X+Y]\). Taking the product
over the blocks proves the formula.
\end{proof}

For \(F_I^C\), we first use the action of the coordinate sign group
on splines to prove the long-root relation. A filtration by parabolic
cosets then recovers the coefficients \(\Gamma_{I,A}\) in the translation
identity. For split ideals the GKM congruences separate the cosets
directly.

\subsection{Parity and the long-root relation}
\label{geom:gkm}

Recall the spline module \(\mathcal M_I\) of \eqref{geom:splines}
with the dot action \eqref{geom:dot}. Choose a degree-preserving
\(\Q\)-linear section of the projection \(\mathcal M_I\to V_I\)
in \eqref{geom:ordinary}. Average the section over \(W\) to make
it \(W\)-equivariant, then extend it \(P\)-linearly. This gives a
graded isomorphism compatible with the semilinear \(W\)-action
\begin{equation}
 \mathcal M_I\simeq P\otimes_{\Q} V_I.
 \label{geom:splitting}
\end{equation}
Indeed, the resulting map is surjective by the graded Nakayama lemma, and the two
free \(P\)-modules have the same Hilbert series.

For \(C\subseteq[n]\), let \(\chi_C:K\to\{\pm1\}\) be the character
\(\chi_C(\eps)=\prod_{i\in C}\eps_i\) and set \(x_C=\prod_{i\in C}x_i\).
Thus \(\chi=\chi_{[n]}\) is the product of all coordinate signs.
For a \(K\)-module \(N\), write \(N^{\chi_C}\) for the subspace on
which \(K\) acts by \(\chi_C\). Write \((P_0)_+=(x_1^2,\ldots,x_n^2)\)
for the ideal of positive-degree elements of \(P_0=P^K\), and
\(\ch_{H,q}\) for the graded Frobenius characteristic of an
\(H\)-module, with \(q\) recording the polynomial grading.

\begin{lemma}[Parity quotients]
\label{geom:parity}
The graded Frobenius characteristics of the two \(\mathfrak S_n\)-modules
below satisfy
\begin{align}
 \ch_{\mathfrak S_n,q}
   \bigl(\mathcal M_I^K/(P_0)_+\mathcal M_I^K\bigr)
     &=F_I^C[Z,qZ;q], \label{geom:invariant-parity}\\
 \ch_{\mathfrak S_n,q}
   \bigl(\mathcal M_I^\chi/(P_0)_+\mathcal M_I^\chi\bigr)
     &=F_I^C[qZ,Z;q]. \label{geom:sign-parity}
\end{align}
\end{lemma}

\begin{proof}
Decompose \(P=\bigoplus_C x_CP_0\) according to the set of variables
with odd exponents. The action of \(K\) on \(x_CP_0\) is by
\(\chi_C\). In \eqref{geom:splitting}, a summand
\(x_DP_0\otimes V_I^{\chi_C}\) has character \(\chi_D\chi_C\) under
\(K\). This is the trivial character for \(D=C\) and \(\chi\) for
\(D=C^c=[n]\setminus C\). Reducing modulo \((P_0)_+\) thus gives
\(\bigoplus_C x_C\otimes V_I^{\chi_C}\) and
\(\bigoplus_C x_{C^c}\otimes V_I^{\chi_C}\), respectively.

In the irreducible \(W\)-module indexed by \((\lambda,\mu)\), the
subsets \(C\) that occur have size \(|\mu|\). By the construction of
irreducible signed permutation representations, the stabilizer
\(\mathfrak S_{C^c}\times\mathfrak S_C\) acts on the corresponding
subspace by \(S^\lambda\boxtimes S^\mu\), where \(S^\nu\) denotes
the Specht module of shape \(\nu\) and \(\boxtimes\) the external tensor
product. Inducing to \(\mathfrak S_n\) gives Frobenius characteristic
\(s_\lambda[Z]s_\mu[Z]\), since permutations of the squarefree
monomials introduce no sign. Their degrees are \(|\mu|\) and
\(|\lambda|\), respectively. Thus this irreducible contributes
\(q^{|\mu|}s_\lambda[Z]s_\mu[Z]\) and
\(q^{|\lambda|}s_\lambda[Z]s_\mu[Z]\)
to the two graded characteristics. Summing with the graded multiplicities in
\(V_I\) proves both identities. The decomposition also shows that the isotypic
modules are free over \(P_0\).
\end{proof}

\begin{proposition}[Coordinate signs and long roots]\label{geom:long-root}
If \(t=|L(I)|\), then
\begin{equation}\label{eq:tc-paired-shift}
 F_I^C[qZ,Z;q]=q^t F_I^C[Z,qZ;q].
\end{equation}
Moreover, for every long-root cover \(I=J\sqcup\{2e_i\}\),
\begin{equation}\label{geom:long-root-equation}
 F_I^C[qZ,Z;q]=qF_J^C[qZ,Z;q].
\end{equation}
\end{proposition}

\begin{proof}
Extend \(\chi\) to \(W\) by making it trivial on \(\mathfrak S_n\).
For \(w\in W\), set
\[
 t_i(w)=w(x_i),\qquad
 \mathfrak d_I(w)=\chi(w)\prod_{i\in L(I)}t_i(w).
\]
Each \(t_i\) is a dot-invariant spline since
\(g(t_i(g^{-1}w))=t_i(w)\) and \(x_i-s_\alpha x_i\) is a multiple of
\(\alpha\). Short reflections preserve \(\chi(w)\). On a long edge
indexed by \(2e_i\), both endpoint values of \(\mathfrak d_I\) are
divisible by \(w(x_i)\). Thus \(\mathfrak d_I\) is a spline, and
\(g\cdot\mathfrak d_I=\chi(g)\mathfrak d_I\). Multiplication by it
defines
a graded \(P_0\)-linear, \(\mathfrak S_n\)-equivariant map
\[
 \mathcal M_I^K\langle t\rangle
 \xrightarrow{\ \mathfrak d_I\ }\mathcal M_I^\chi ,
\]
where \(\langle t\rangle\) raises degrees by \(t\).

We show that the inverse is pointwise division by \(\mathfrak d_I\).
Fix \(u\in\mathcal M_I^\chi\), \(w\in W\), and \(i\in L(I)\).
Write \(w(x_i)=\pm x_j\). The sign change \(r_j\) in coordinate
\(j\) satisfies \(r_jw=ws_{2e_i}\), so the long-edge congruence gives
\[
 u(w)\equiv u(r_jw)=-r_j u(w)\equiv-u(w)\pmod{x_j}.
\]
It follows that \(x_j\mid u(w)\). The indices \(j\) are distinct as \(i\) varies.
Hence \(f=u/\mathfrak d_I\) takes polynomial values and is invariant under the dot
action of \(K\). On a short edge, the value of \(\mathfrak d_I\)
is a signed monomial, coprime to the edge label
\(\pm x_a\pm x_b\) with \(a\ne b\). We may therefore cancel it in
the congruence for \(u\). On each long edge, invariance gives
\(f(r_jw)=r_jf(w)\equiv f(w)\pmod{x_j}\). Hence \(f\) is a spline.
Reduction modulo \((P_0)_+\) and Lemma~\ref{geom:parity} now give
\eqref{eq:tc-paired-shift}.

The same argument shows that every \(K\)-invariant spline on \(J\) satisfies the
new long-edge congruences. Thus \(\mathcal M_I^K=\mathcal M_J^K\). Applying
\eqref{geom:invariant-parity} and \eqref{eq:tc-paired-shift} to the two ideals
yields \eqref{geom:long-root-equation}.
\end{proof}

\subsection{Parabolic restriction and Levi factorization}
\label{geom:flowups}\label{geom:levi-subsection}

We filter the spline module by parabolic cosets. To identify each
successive quotient, we divide by the labels of edges to earlier
cosets and compare Hilbert series.

For \(0\le k\le n\), put \(\xi_0=(1^k,0^{n-k})\). Its stabilizer is
\(W_L=\mathfrak S_k\times W(C_{n-k})\). The sets
\[
 \mathcal C_\eta=\{w\in W:w^{-1}\xi_0=\eta\}
\]
are the right cosets \(W_Lv\), indexed by partial signings \(\eta\)
with support of size \(k\). They are stable under left multiplication
by \(W_L\). For \(w\in\mathcal C_\eta\), we have
\((ws_\alpha)^{-1}\xi_0=s_\alpha\eta\). Thus an edge indexed by
\(\alpha\in I\) is \emph{internal} to the coset precisely when
\(\langle\eta,\alpha\rangle=0\). We call such roots internal and write
\(\mathcal M_\eta\) for the spline module over \(P\) defined by these
internal edges on \(\mathcal C_\eta\).

Let \(A=\operatorname{supp}(\eta)\) and \(B=[n]\setminus A\). List the signed
representatives of \(A\) selected by \(\eta\) as \(a_1<\cdots<a_k\) in \(V_n\)
and the elements of \(B\) as \(b_1<\cdots<b_{n-k}\). Define \(v_\eta\in W\) by
\(v_\eta(e_{a_i})=e_i\) and \(v_\eta(e_{b_j})=e_{k+j}\).
Then \(v_\eta^{-1}\xi_0=\eta\), so \(v_\eta\) represents
\(\mathcal C_\eta\). No internal root meets both \(A\) and \(B\).
On \(A\), the internal roots of \(I\) are precisely the differences
\(e_{a_i}-e_{a_j}\) corresponding to edges \(a_i<a_j\) of \(G_\eta\).
Every root supported on \(B\) is internal. Thus \(v_\eta\) maps the
internal roots of \(I\) onto a lower ideal \(J_\eta\) in the Levi
subsystem with factors given by \(G_\eta\) and \(I|B\).

Under the identification \(W_L\to\mathcal C_\eta\), \(u\mapsto uv_\eta\),
the edge labels become \(u(v_\eta\alpha)\), and left multiplication
induces the usual dot action. Thus \(\mathcal M_\eta\) is the spline
module for the product of the two Levi factors, free over \(P\).
When \(k>0\), the \(k-1\) simple differences in the first block and the
last \(n-k\) coordinates form a basis of the linear forms once we adjoin
\(x_1+\cdots+x_k\). This central variable occurs in no internal edge label and
contributes a factor of \((1-q)^{-1}\) to the Hilbert series. When \(k=0\), the
last block already accounts for all \(n\) variables.

The Frobenius characteristic of the ordinary quotient is therefore
\begin{equation}
 \ch_{W_L,q}(\mathcal M_\eta/P_+\mathcal M_\eta)
     =H_{G_\eta}[Z;q]F_{I|B}^C[X,Y;q].
 \label{geom:local-sector-character}
\end{equation}
Here \(\ch_{W_L,q}\) uses the alphabet \(Z\) for the symmetric group
and \(X,Y\) for the signed permutation group. The first factor is the
type \(A\) characteristic of Brosnan and Chow~\cite{BC}.

\begin{lemma}[Filtration by parabolic cosets]
\label{geom:sector}
There is a graded \(W_L\)-stable filtration of \(\mathcal M_I\) with successive
quotients \(\mathcal M_\eta\langle \delta_I(\eta)\rangle\). The short exact
sequences of the filtration remain exact after reduction modulo \(P_+\).
\end{lemma}

\begin{proof}
Choose \(\rho\in\mathbb R^n\) with
\(\rho_1>\cdots>\rho_n>0\). Order the cosets by increasing
\(-\langle\rho,\eta\rangle\), breaking ties arbitrarily. Along an
edge from \(\mathcal C_\eta\) to another coset this quantity changes by
\[
 -\langle\rho,s_\alpha\eta\rangle+\langle\rho,\eta\rangle
 =\langle\rho,\alpha^\vee\rangle\langle\alpha,\eta\rangle.
\]
Since \(\langle\rho,\alpha^\vee\rangle>0\), the other coset comes
earlier precisely when \(\langle\alpha,\eta\rangle<0\). No edge joins
distinct cosets tied in the ordering.

Let \(\mathcal A_\eta\) consist of the splines vanishing on every
earlier coset, and let \(\mathcal A_{>\eta}\) consist of those that
also vanish on \(\mathcal C_\eta\). Set
\[
 c_\eta(w)=
  \prod_{\substack{\alpha\in I\\
                    \langle\eta,\alpha\rangle<0}}w\alpha
   \qquad(w\in\mathcal C_\eta).
\]
For \(f\in\mathcal A_\eta\), each edge from \(w\) to an earlier
coset has label dividing \(f(w)\), since \(f\) vanishes at the other
endpoint. These labels are pairwise coprime linear forms, so their
product \(c_\eta(w)\) divides \(f(w)\). On an internal \(\beta\)-edge,
\(c_\eta(w)\equiv c_\eta(ws_\beta)\pmod{w\beta}\), since
\(s_\beta\alpha-\alpha\) is a multiple of \(\beta\) for every \(\alpha\).
This product is coprime to the internal edge label, so it cancels in
the congruence for \(f\). Thus \(f/c_\eta\) is an internal spline.
Restriction to \(\mathcal C_\eta\) followed by division gives an
injective graded map
\begin{equation}
 \mathcal A_\eta/\mathcal A_{>\eta}
    \longrightarrow\mathcal M_\eta\langle \delta_I(\eta)\rangle.
 \label{geom:sector-map}
\end{equation}
Indeed, the kernel before passing to the quotient is
\(\mathcal A_{>\eta}\) and \(\deg c_\eta(w)=\delta_I(\eta)\).
The map is \(P\)-linear and \(W_L\)-equivariant since
\(c_\eta(gw)=g(c_\eta(w))\) for \(g\in W_L\).

To prove surjectivity, write \(w=uv_\eta\) with \(u\in W_L\).
For a root \(\alpha\) whose edge leaves the coset, dominance of
\(\xi_0\) determines the sign of \(w\alpha\) from the nonzero pairing
\(\langle w\alpha,\xi_0\rangle=\langle\alpha,\eta\rangle\).
Internal roots contribute exactly the inversions of \(u\) on \(J_\eta\).
Thus \(d_I(w)=\delta_I(\eta)+d_{J_\eta}(u)\), where
\(d_{J_\eta}(u)\) counts roots of \(J_\eta\) sent to negative roots
by \(u\). Applying \cite[Theorem~3.4]{AHMMS} to \(I\) and to the
semisimple Levi factors and using freeness over the same polynomial
ring, we obtain
\begin{align*}
 (1-q)^n\operatorname{Hilb}_q(\mathcal M_I)
 &=\sum_{w\in W}q^{d_I(w)}
 =\sum_\eta q^{\delta_I(\eta)}\sum_{u\in W_L}q^{d_{J_\eta}(u)}\\
 &=(1-q)^n\sum_\eta q^{\delta_I(\eta)}
                    \operatorname{Hilb}_q(\mathcal M_\eta).
\end{align*}
An empty factor contributes \(1\) to the inversion sum. The domains of the maps in
\eqref{geom:sector-map} are the successive quotients of a finite exhaustive
filtration, so their Hilbert series sum to that of \(\mathcal M_I\). The displayed
equality shows that in each degree the dimensions of the cokernels sum to zero.
Each cokernel therefore vanishes.

The targets are free over \(P\), so each short exact sequence splits \(P\)-linearly
and remains exact after reduction modulo \(P_+\). The maps in these sequences are
\(W_L\)-equivariant. Additivity of characters thus holds independently of the
chosen splittings.
\end{proof}

\begin{proposition}[Common-alphabet identity for Hessenberg characters]
\label{geom:common-shift}
For every lower ideal \(I\),
\begin{equation}
 F_I^C[X+Z,Y+Z;q]
   =\sum_{A\sqcup B=[n]}
        \Gamma_{I,A}[Z;q]F_{I|B}^C[X,Y;q].
 \label{geom:common-shift-equation}
\end{equation}
\end{proposition}

\begin{proof}
By Lemma~\ref{geom:sector} and \eqref{geom:local-sector-character}, the restriction
of \(V_I\) to \(\mathfrak S_k\times W(C_{n-k})\) has Frobenius characteristic
\[
 \sum_{\substack{A\sqcup B=[n]\\|A|=k}}
       \Gamma_{I,A}[Z;q]F_{I|B}^C[X,Y;q].
\]
Restriction to \(W(C_k)\times W(C_{n-k})\) replaces \(X,Y\)
by \(X+X',Y+Y'\) and takes degree \(k\) in the pair \(X',Y'\).
Restricting the first factor further to \(\mathfrak S_k\) sets
\(X'=Y'=Z\). Thus the displayed sum is the degree-\(k\) component
in \(Z\) of \(F_I^C[X+Z,Y+Z;q]\). Summing over \(k\) proves the
identity.
\end{proof}

\begin{remark}[Restriction and coset conventions]
\label{geom:restriction-scope}
For restriction to \(W_L=\mathfrak S_k\times W(C_{n-k})\), we use
the right cosets \(W_Lv\), stable under left multiplication by \(W_L\).
For induction from \(W_L\) below we use the left cosets \(wW_L\).

Iterating the restriction on the remaining type~\(C\) factor gives the restriction
to \(\mathfrak S_{k_1}\times\cdots\times\mathfrak S_{k_r}\times W(C_m)\). Each step
counts the inversions of the roots with nonzero pairing. Only the internal roots
pass to the next step, so the degree shifts add.

Liao, Precup, and Shareshian~\cite[Theorem~1.4]{LPS} prove the analogous
restriction formula when every irreducible factor of the target parabolic root
system has type~$A$. Their Conjecture~1.3 treats arbitrary parabolic subgroups. The
filtration above proves the mixed type~$A$ and type~$C$ case considered here
independently of that conjecture.
\end{remark}

\begin{proposition}[Levi factorization of Hessenberg characters]
\label{geom:levi}
Suppose that \(I\) omits a simple root \(\alpha_k\) for some \(1\le k\le n\). Let
\(G\) be the ordered type~\(A\) graph of the restriction to the first \(k\)
coordinates, and let \(J\) be the type~\(C\) restriction to the remaining
coordinates. When \(k=n\), the latter restriction is empty. Then
\begin{equation}
 F_I^C[X,Y;q]=H_G[X+Y;q]F_J^C[X,Y;q].
 \label{geom:levi-equation}
\end{equation}
\end{proposition}

\begin{proof}
Let \(L\) be the standard Levi obtained by omitting \(\alpha_k\), so
\(W_L=\mathfrak S_k\times W(C_{n-k})\). Since \(I\) is a lower ideal,
it lies in the root system of \(L\). Let \(L_0\subseteq L\) be the
standard Levi with simple roots \(I\cap\{\alpha_1,\ldots,\alpha_n\}\).

By Precup and Sommers~\cite[(A.9) and Corollary~A.3]{PS}, the dot
representations of \(W\) and \(W_L\) are induced degree by degree from
the same \(W_{L_0}\)-representation, that of
\(\mathfrak H_I\cap\operatorname{Lie}(L_0)\). For \(L\) we apply the
result to each simple factor of its derived group, since the center
acts trivially on flags. Transitivity of induction and the K\"unneth
formula give
\[
 H^{2\bullet}(\Hess_I;\Q)
 \cong
 \operatorname{Ind}_{\mathfrak S_k\times W(C_{n-k})}^{W(C_n)}
 \bigl(H^{2\bullet}(\Hess_G^A;\Q)
       \boxtimes H^{2\bullet}(\Hess_J;\Q)\bigr).
\]
Here \(\Hess_G^A\) denotes the regular semisimple Hessenberg variety
of type \(A\) associated with \(G\). The isomorphism holds over \(\Q\)
since \eqref{geom:dot} gives rational models with equal characters.

By the type~$A$ theorem of Brosnan and Chow~\cite{BC}, the first factor has
characteristic $H_G$. Induction from $\mathfrak S_k$ to $W(C_k)$ replaces its
alphabet by $X+Y$, and induction across the signed blocks multiplies Frobenius
characteristics. This gives \eqref{geom:levi-equation}. When $k=n$, the type~$C$
factor has rank zero and characteristic~$1$.
\end{proof}

\subsection{Comparison in the difference alphabet}

We now combine the modular laws of Section~\ref{sec:relations}
with the comparison criterion of Corollary~\ref{rank:relative-comparison}.
The key step is to use the two translation identities to show that the
difference depends only on \(X-Y\).

\begin{lemma}[Reduction to the difference alphabet]
\label{cmp:difference}
Suppose that \(\cS_J=F_J^C\) for all lower ideals of rank less than \(n\). For each
rank-\(n\) ideal \(I\) there is a unique homogeneous symmetric function
\(g_I[T;q]\) of degree \(n\) over \(\Q(q)\) such that
\begin{equation}
 \Delta_I[X,Y;q]:=\cS_I[X,Y;q]-F_I^C[X,Y;q]
                =g_I[X-Y;q].
 \label{cmp:difference-equation}
\end{equation}
\end{lemma}

\begin{proof}
The identities in Propositions~\ref{native:common-shift}
and~\ref{geom:common-shift} have the same coefficients \(\Gamma_{I,A}\).
Subtracting them gives
\[
 \Delta_I[X+Z,Y+Z;q]
   =\sum_{A\sqcup B=[n]}
       \Gamma_{I,A}[Z;q]\Delta_{I|B}[X,Y;q].
\]
Every term with \(A\ne\varnothing\) vanishes by hypothesis because \(I|B\) has
smaller rank. The sole remaining term is \(\Delta_I[X,Y;q]\). Since the alphabets
are independent, we may substitute the virtual alphabet \(Z=-Y\) to obtain
\[
 \Delta_I[X,Y;q]=\Delta_I[X-Y,0;q].
\]
The choice \(g_I[T;q]=\Delta_I[T,0;q]\) is homogeneous and has the
required property. Setting \(Y=0\) in \eqref{cmp:difference-equation}
also proves uniqueness.
\end{proof}

\begin{proof}[Proof of Main Theorem~\ref{main:signed}]
We proceed by induction on \(n\). Both characteristics equal \(1\) in rank zero.
Suppose the theorem holds in all smaller ranks and let \(g_I\) be the symmetric
function of Lemma~\ref{cmp:difference}.

For every long-root cover \(I=J\sqcup\{2e_i\}\),
Propositions~\ref{native:long-root} and~\ref{geom:long-root} give
\[
 \Delta_I[qZ,Z;q]=q\Delta_J[qZ,Z;q].
\]
The reduction to the difference alphabet now yields
\[
 (g_I-qg_J)[qZ-Z;q]=0.
\]
The plethystic substitution
\[
 \Psi_q:\ p_d[T]\longmapsto(q^d-1)p_d[Z]
\]
is an isomorphism of algebras of symmetric functions over \(\Q(q)\). Its inverse
divides the \(d\)-th power sum by \(q^d-1\). We conclude that
\begin{equation}
 g_I=qg_J
       \qquad\text{for every long-root cover}.
 \label{cmp:normalized-pair}
\end{equation}

Next consider a split ideal, and choose a simple root \(\alpha_k\) that it omits.
Propositions~\ref{native:levi} and~\ref{geom:levi} give
\[
 \Delta_I[X,Y;q]=H_G[X+Y;q]\Delta_J[X,Y;q],
\]
where \(G\) is the unsigned graph of the type~\(A\) prefix and \(J\) is the
type \(C\) suffix of rank \(n-k<n\). By induction the right-hand
side vanishes, including when \(k=n\) and \(J\) has rank zero.
Thus \(g_I=0\) on split ideals.

By Propositions~\ref{rel:root-basic}, \ref{rel:root-sc3},
and~\ref{rank:actual-laws}, both families satisfy the basic
and 4T relations. Their difference evaluated at
\((X,Y)=(T,0)\) therefore satisfies these relations as well.
Apply Corollary~\ref{rank:relative-comparison} to \(I\mapsto g_I\)
with \(E\) the space of homogeneous symmetric functions of degree
\(n\) in \(T\) over \(\Q(q)\). We obtain \(g_I=0\) for every
rank-\(n\) ideal. Equation~\eqref{cmp:difference-equation} now gives
\(\cS_I=F_I^C\), completing the induction.

This proves \eqref{eq:intro-sections}. The characteristic \(F_I^C\)
is polynomial in \(q\), and the denominators in the path sum are
products of factors \([c-a]_q\) with \(c\ne a\). Each factor specializes
to the nonzero integer \(c-a\) at \(q=1\), so we may specialize the path
sum term by term. Applying \(\Omega\) and using
Proposition~\ref{prop:forest-chromsym} gives \eqref{eq:intro-marked}
over \(\Q(q)\) and at \(q=1\).
\end{proof}

In particular, \eqref{eq:localbridge} gives \(F_I^C=\cR_I\). The sum in
\eqref{red:definition} is therefore regular at \(q=1\) for independent alphabets,
even though individual summands may have poles. We can also read off the
multiplicity of \(V^{\lambda,\mu}\) in degree \(2d\) as the coefficient of
\(q^d s_{\lambda'}[X]s_{\mu'}[Y]\) in the reflected chromatic function.

To obtain the expansion in products of complete symmetric functions, we return to a
single marked graph. The next three sections prove Theorems~\ref{thm:graph}
and~\ref{graph} independently of the comparison with cohomology.

\section{The marker in the graph quantum torus}\label{sec:torus}
Fix a natural unit interval graph \(G\) on \([n]\) and a suffix \(M\).
Setting \(U=0\) and \(V=Z\) in \eqref{eq:def} gives
\(\cC_{G,M}[Z,Z;q]=\chi_G[Z;q]\). Thus the coefficient of \(e_\rho[Z]\)
in \(\chi_G[Z;q]\) is the sum of the marked coefficients indexed by
\((\lambda,\mu)\) with \(\lambda\sqcup\mu=\rho\). To recover the two
partitions separately, we encode the operator \(D_M\) by conjugation
with a single monomial, the \emph{marker}.

We use the graph algebra and the wall-crossing construction of
\cite[Sections~2, 4 and 5]{OAI}. Lemma~\ref{lem:dictionary} realizes
convolution as multiplication in a quotient of the graph algebra, with
the factors reversed. Proposition~\ref{prop:color} expresses the marked
coloring function as a coefficient of a product with the marker between
the two palettes. Proposition~\ref{prop:mutation} lets us follow this
marker through the changes of chart in Section~\ref{sec:rotate}.

\subsection{Embedding the marked graph}
For \(D\ge2\), the triangular graph \(\cH\) of \cite[\S5.1]{OAI} has two
kinds of vertices, ordered by their assigned times. The \emph{anchors}
\(d_1,\ldots,d_D\) have times \(1,\ldots,D\). The \emph{bridge}
\(b_{j,i}\), with \(1\le j\le i<D\), has time \(i+\theta_{j,i}\).
We call \(j\) its row, \(i\) its level, and \(\theta_{j,i}\) its phase.
The phases lie in \((0,1)\) and increase in the order
\begin{equation}\label{eq:order}
 (D-1,D-1),\ (D-2,D-2),\ (D-2,D-1),\ \ldots,\ (1,1),\ldots,(1,D-1).
\end{equation}
Thus we read the rows in decreasing order and the levels within each row in
increasing order. Two distinct vertices are adjacent if their times differ by less
than one. In particular, the anchors form an independent set, and every independent
set has size at most \(D\).

\begin{lemma}\label{lem:embed}
If \(n>0\), one can choose \(D\), the phases, and an integer \(1\le r<D\) so that
\(G\) is the ordered subgraph induced by a set of bridges and \(M\) consists
precisely of those selected bridges whose times exceed \(r\).
\end{lemma}
\begin{proof}
The construction in \cite[Lemma~5.1]{OAI} gives increasing rational times
\(z_1,\ldots,z_n\) with distinct fractional parts that realize the prescribed
adjacencies. In the open gap immediately preceding \(M\), choose a rational number
\(c\) outside \(\bigcup_i(z_i+\Z)\). If the suffix is empty, use the interval after
the last time. If it is full, use the interval before the first. Replace each
\(z_i\) by \(z_i-c+r\), choosing \(r\ge1\) large enough that all the new integer
parts are at least \(n\). Choose \(D\) larger than \(r\) and all the new times.

In order of increasing fractional part, assign the translated times to
rows \(n,n-1,\ldots,1\). A time with integer part \(i\) assigned to row
\(j\) determines the phase of \(b_{j,i}\). This bridge exists because
\(j\le n\le i<D\). Each row has at most one prescribed phase, and these
phases occur in the order \eqref{eq:order}. We can therefore choose all
remaining phases rationally in this order. The embedding may depend on \(M\).
\end{proof}

\subsection{The marker}
For \(n>0\), fix an embedding as in Lemma~\ref{lem:embed}. Let \(\widehat M\)
consist of the vertices of \(\cH\) with time greater than \(r\). The
selected bridges in \(\widehat M\) are precisely the vertices of \(M\).
Take the free abelian group with basis \(V(\cH)\cup\{t\}\), where \(t\)
is a new basis vector. We identify vertices with their basis vectors
and define an integral alternating form \(\varpi\) by
\[
 \varpi(b,a)=\one_{\{a,b\}\in E(\cH)}\quad(a<b),\qquad
 \varpi(t,a)=\one_{a\in\widehat M}.
\]
Set \(q=v^2\) and let \(\mathbb K=\Q((v^{-1}))\), the field of Laurent
series in which the powers of \(v\) are bounded above. The quantum
torus over \(\mathbb K\) has basis elements \(x_a\), called
\emph{centered monomials}, indexed by lattice vectors \(a\), with product
\begin{equation}\label{eq:torus}
 x_a x_b=v^{\varpi(a,b)}x_{a+b}.
\end{equation}
Thus \(x_0=1\), \(x_a^{-1}=x_{-a}\), and the marker \(x_t\) satisfies
\(x_t x_a x_{-t}=q^{\one_{a\in\widehat M}}x_a\) for each vertex \(a\).
We write \(\coef a F\) for the coefficient of \(x_a\) in \(F\) and
embed \(\Q(q)\) in \(\mathbb K\) by Laurent expansion at infinity.
For a commuting variable \(z\) and a finite alphabet \(W\), define
\[
 E_k=\sum_{\substack{J\subseteq V(\cH)\ \mathrm{independent}\\|J|=k}}x_{\sum_{a\in J}a},
 \qquad E(z)=\sum_{k=0}^D z^k E_k,\qquad
 \cE(W)=\prod_{z\in W}E(z).
\]

A term of \(E(z)\) specifies the independent set assigned color \(z\).
By \cite[Proposition~2.2]{OAI}, the \(E_k\) commute. We write the factors
of \(\cE(W)\) in decreasing color order. In total degree \(N\), we may
work with finite alphabets of at least \(N\) letters each, since
specialization to that many letters is injective on symmetric functions
of degree at most \(N\).

\begin{lemma}[Convolution and the marker]\label{lem:dictionary}
Identify \(G\) with the subgraph induced by the selected bridges.
Consider the subalgebra spanned by monomials with nonnegative vertex
coordinates and arbitrary integral \(t\)-coordinate. In this subalgebra
take the quotient by the two-sided ideal generated by the \(x_a^2\)
for \(a\in V(\cH)\). For \(A=\{a_1<\cdots<a_k\}\subseteq V(G)\), put
\(u_A=x_{a_1}\cdots x_{a_k}\), with \(u_\varnothing=1\). For a family
\(f\) on subsets of \(V(G)\) with commuting scalar coefficients, put
\(\Phi(f)=\sum_{A\subseteq V(G)} f(A)u_A\). Then
\begin{equation}\label{eq:dictionary}
 \Phi(f\star g)=\Phi(g)\Phi(f),\qquad
 \Phi(D_Mf)=x_t\Phi(f)x_{-t}.
\end{equation}
In particular, with \(\mathscr H_Z=\Phi(H[Z])\) we have
\begin{equation}\label{eq:path-conjugation}
 \Phi(P_M[(q-1)Z])x_t=\mathscr H_Z^{-1}x_t\mathscr H_Z.
\end{equation}
\end{lemma}
\begin{proof}
By \eqref{eq:torus}, \(u_A=v^{-|E(G[A])|}x_{\sum_{a\in A}a}\). The product
\(u_Bu_A\) vanishes if \(A\cap B\ne\varnothing\). Otherwise, sorting the
concatenated list into increasing order interchanges exactly \(e_G(A,B)\) inverted
pairs that are joined by edges. Each such interchange contributes \(q\), since
\(x_bx_a=qx_ax_b\) for an edge \(a<b\). All other interchanges have weight one. This
proves the first identity and accounts for the reversal of the factors. Moving
\(x_t\) past \(u_A\) contributes \(q^{|M\cap A|}\), which proves the second
identity. By Theorem~\ref{thm:local},
\(P_M[(q-1)Z]=(D_MH[Z])\star H[-Z]\). Apply \eqref{eq:dictionary}
and use \(\Phi(H[-Z])=\mathscr H_Z^{-1}\) from
\eqref{eq:ordinary-coproduct} to obtain \eqref{eq:path-conjugation}.
\end{proof}

The quotient discards only monomials with a vertex coordinate greater
than one. For products with nonnegative vertex coordinates, we can
therefore extract squarefree coefficients directly in the full torus.
We again use \(X=qU+V\), \(Y=U+V\) as in \eqref{eq:alphabet}.

\begin{proposition}\label{prop:color}
Let \(u=\sum_{a\in V(G)}a\) be the sum of the selected bridge vectors. Then
\begin{equation}\label{eq:normal}
 \cC_{G,M}[X,Y;q]=v^{|E(G)|+|M|}\coef{t+u}\bigl(\cE(V)x_t\cE(U)\bigr).
\end{equation}
\end{proposition}
\begin{proof}
The exponent \(t+u\) forces each selected vertex to occur exactly once
and excludes all other vertices. The independent sets chosen from the
color factors therefore give precisely the proper colorings \(f\) of
\(G\). Since the colors occur in decreasing order, an ascent along an
edge places the larger endpoint first in the product and contributes
\(v\) by \eqref{eq:torus}. A descent contributes \(v^{-1}\).
Write \(A\) for the vertices colored from \(U\). Each marked vertex
in \(A\) occurs to the right of \(x_t\) and contributes a further
factor \(v\). Each marked vertex outside \(A\) occurs to the left and
contributes \(v^{-1}\). Thus the total exponent
of \(v\) is
\[
 2\asc_G(f)-|E(G)|+2|M\cap A|-|M|.
\]
The prefactor in \eqref{eq:normal} cancels the two constant terms, giving the
required weight.
\end{proof}

For the marked path of Example~\ref{ex:path}, take \(U=(u)\),
\(V=(z)\), where \(u\) now denotes a single letter. Number the selected
vertices in order. The two terms contributing to the target coefficient
are \(u^2z\,x_2x_tx_1x_3\) and \(uz^2\,x_1x_3x_tx_2\). The respective
products of centered monomials yield factors \(v\) and \(v^{-1}\).
Multiplying by \(v^3\) gives
\begin{equation}\label{eq:marker-path}
 \cC_{P_3,\{3\}}[qu+z,u+z;q]=q^2u^2z+quz^2.
\end{equation}

\subsection{Transport of the marker}\label{sec:wall}

To compare different orders of the graph vertices, we use the wall
system of \cite[\S4]{OAI}. Crossing a wall in the dual space changes
a series by conjugation. The incoming coefficient at a lattice vector
is read in a chamber determined by that vector and a small perturbation.
For mutation of theta functions in the classical and quantum settings,
see \cite[Theorem~1.24 and Proposition~3.6]{GHKK} and
\cite[Appendix~A]{DM}, respectively.

Let \(\Lambda\) be a lattice with an integral alternating form \(\varpi\). If
necessary, adjoin \(\Lambda^\vee\) as in \cite[\S4.1]{OAI}, using the natural
pairing between the two summands and taking the dual summand to be isotropic. The
resulting form is nondegenerate and preserves \eqref{eq:torus} on the
original lattice. We continue to denote the lattice by \(\Lambda\).
A \emph{chart} \(C\) is a finite subset of a lattice basis. Write
\[
 C^+=\sum_{c\in C}\N c,\qquad a\le_C b\ \Longleftrightarrow\ b-a\in C^+,
 \qquad \left|\sum u_c c\right|_C=\sum u_c\quad(u_c\ge0).
\]
We call \(C^+\) the positive cone of the chart and \(|y|_C\) the
height of \(y\in C^+\). Write \([a,b]_C=\{n:a\le_C n\le_C b\}\).
The completion for \(C\) consists of formal sums of centered monomials
over \(\mathbb K\) supported in finite unions of translates of \(C^+\).
Each interval \([a,b]_C\) is finite, so every coefficient in a product
is a finite sum. Series in \(1+\prod_{0\ne y\in C^+}\mathbb K x_y\)
are invertible in this completion and act by conjugation,
\(\Ad(g)F=gFg^{-1}\).

In the real dual space \(\Lambda_\R^\vee=\operatorname{Hom}(\Lambda,\R)\),
a wall with primitive normal \(r\in C^+\) is supported on a region of
the hyperplane \(r^\perp=\{h:h(r)=0\}\) and carries a series called
its wall element. The simple walls \(c^\perp\) carry the elements
\[
 D_c=\prod_{j\ge0}(1+v^{-1-2j}x_c),\qquad c\in C.
\]
The product is well defined since only finitely many factors contribute
nonconstant terms to any fixed power of \(v\). The series \(D_c\)
is distinct from the marking operator \(D_M\) of Section~\ref{sec:star}.
We use the consistent wall system
determined by these elements in \cite[(4.2)--(4.4)]{OAI}.
For each \(0\ne y\in C^+\), the prescribed incoming coefficient of the
logarithm in that construction is \(\coef y\log D_c\) if \(y\) is a
positive multiple of \(c\in C\), and zero otherwise.

At a generic crossing of a wall in \(r^\perp\), the associated element
\(g\) has constant term \(1\) and all other exponents in \(\Z_{>0}r\).
Crossing from \(h(r)>0\) to \(h(r)<0\) acts by \(\Ad(g)\), and crossing in the
reverse direction acts by \(\Ad(g^{-1})\). This action adds nonnegative
multiples of \(r\) to exponents. We call such changes \emph{increments}.
At each fixed height bound, only finitely many walls act, and the
connected components of their complement are the chambers at that
order. Consistency means that the composite action along a path,
called \emph{transport}, depends only on its endpoints.

A \emph{section} of the wall system assigns to each chamber a series
in the completion, with the values related by transport. Thus one
chamber value determines the section. In Sections~\ref{sec:torus}--\ref{sec:finish},
a section refers to the wall system unless a reflected graph is
specified. For a generic covector \(h\), write \(F(h)\) for the
value in its chamber at each finite order. For a lattice vector \(n\),
define the \emph{incoming coefficient} by
\begin{equation}\label{eq:incoming}
 \cV(n)=\varpi(\,\cdot\,,n),\qquad A_n^C(F)=\coef n F(\cV(n)+\epsilon)
\end{equation}
where we first truncate the wall system at the order needed to compute
the coefficient of \(x_n\) and then choose a sufficiently small generic
perturbation \(\epsilon\). Every wall in this truncation separating two
such choices has a normal \(r\) satisfying \(\varpi(r,n)=0\). All
monomials \(x_{n-jr}\) that could contribute to the coefficient commute with the
wall element. The incoming coefficient is therefore independent of the perturbation.
We use the following two results from \cite[(4.9)--(4.11), Theorem 4.4]{OAI}.
\begin{itemize}
\item For each \(w\in\Lambda\), there is a unique section
\(\Theta_w^C\), the \emph{theta section} with label \(w\), such that
\(A_n^C(\Theta_w^C)=\one_{n=w}\). Its support lies in \(w+C^+\).
\item If all incoming coefficients of a section lie in \(\N((v^{-1}))\), then all
its coefficients in every chamber lie in \(\N((v^{-1}))\).
\end{itemize}
Here \(\N((v^{-1}))\) denotes the set of Laurent series with nonnegative integer
coefficients in which the exponents of \(v\) are bounded above.

\subsection{A change of chart}
A \emph{mutation} at \(p\in C\) replaces \(C\) by a new chart \(C'\).
We call the hyperplane \(p^\perp\) the cut and \(p\) the cut root.
Set \([a]_+=\max(a,0)\), \(\alpha_c=\varpi(p,c)\), and
\begin{equation}\label{eq:change}
 C'=\{-p\}\cup\{c'=c+[-\alpha_c]_+p:c\in C\setminus\{p\}\}.
\end{equation}
For \(h\in\Lambda_\R^\vee\) off the cut, put \(\sigma=\sgn h(p)\).
We transform exponents by \(L_\sigma\), covectors by \(T\), and
incoming labels by \(\mu_p\), where
\begin{align}
 L_+n&=n,& L_-n&=n-\varpi(p,n)p,\notag\\
 T(h)&=h\circ L_\sigma^{-1},&
 \mu_p(n)&=n+[-\varpi(p,n)]_+p.\label{eq:maps}
\end{align}
Each \(L_\sigma\) preserves \(\varpi\). The map \(\mu_p\) is bijective because
\(\varpi(p,\mu_p(n))=\varpi(p,n)\).

By \cite[Theorem 4.7]{OAI}, away from \(p^\perp\) the wall elements correspond under
\(T,L_\sigma\). On the cut, the simple wall elements in the two charts are \(D_p\)
and \(D_{-p}\), respectively. In each chart the \emph{all-negative
chamber} consists of covectors negative on every chart vector.
The same theorem compares sections whose values in the respective
all-negative chambers are finite Laurent polynomials \(F_0,F'_0\)
satisfying the rational identity \(F_0=\Ad(D_p)F'_0\). This applies
to the graph polynomials. The theta sections can be infinite series
in different completions, so we compare their coefficients directly.

\begin{proposition}[Coefficientwise mutation]\label{prop:mutation}
Fix \(w,n\in\Lambda\), let \(\sgn h(p)=\sigma\), and suppose that \(h\) and \(T(h)\)
are both generic. Then
\begin{equation}\label{eq:comparison}
 \coef n\Theta_w^C(h)=\coef{L_\sigma n}\Theta_{\mu_p(w)}^{C'}(T(h)).
\end{equation}
\end{proposition}
\begin{proof}
Write \(F=\Theta_w^C\) and \(G=\Theta_{\mu_p(w)}^{C'}\), with
\(F_n(h)=\coef n F(h)\) and similarly for \(G\).
Modulo \(\Z p\), both cones project onto the free commutative monoid
generated by the images of \(C\setminus\{p\}\).
If the image of \(n-w\) lies outside this monoid, both coefficients vanish.
Otherwise there is a unique expression
\[
 n=w+kp+u,\qquad k\in\Z,\qquad
 u=\sum_{c\ne p}u_cc,\quad u_c\in\N .
\]
We induct on the projected degree \(d=|u|=\sum_{c\ne p}u_c\),
simultaneously for all \(k\in\Z\) and all generic points.

\smallskip\noindent\emph{Transport in an open half-space.}
For fixed \(\sigma\), consider
\[
 \Delta_\sigma(n,h)=F_n(h)-G_{L_\sigma n}(T(h))\in\mathbb K .
\]
At a crossing away from the cut, let \(A\) denote the wall element or its inverse,
according to the direction of the crossing. Write \(A=\sum_{i\ge0}a_ix_{ir}\) and
\(A^{-1}=\sum_{i\ge0}b_ix_{ir}\), where \(r\) is the primitive normal. In the
conjugate of the monomial \(x_{n-jr}\), the coefficient of \(x_n\) is
\begin{equation}\label{eq:local}
 J_j(n)=\sum_{i=0}^j a_i b_{j-i}v^{(2i-j)\varpi(r,n)} .
\end{equation}
Indeed, the two multiplications in \(Ax_{n-jr}A^{-1}\) contribute \(i\varpi(r,n)\)
and \(-(j-i)\varpi(r,n)\) to the exponent. In particular, \(J_0=1\). Since
\(T(h)(L_\sigma r)=h(r)\), the crossing in the other chart has the same direction.
The wall elements correspond and the form is preserved, so \eqref{eq:local} also
gives the coefficient for the transformed input and output.

Write \(\overline r\) for the image of \(r\) modulo \(\Z p\) and
\(|\overline r|\) for the sum of its coordinates in the projected chart.
A wall with normal proportional to \(p\) lies on the cut, so
\(|\overline r|\ge1\) here. For \(j>0\), the input has projected
displacement \(\overline u-j\overline r\). If any coordinate is negative, both input coefficients
vanish. Otherwise the projected degree drops to \(d-j|\overline r|<d\), so the
induction hypothesis applies. Thus \(\Delta_\sigma\) is unchanged across the wall.
This argument includes the base case \(d=0\), in which no nonconstant increment
contributes.

To see that only finitely many crossings enter the comparison, for \(u'\) in the
free monoid on \(C\setminus\{p\}\) set
\[
 M_\sigma(u')=\sum_{c\ne p}[-\sigma\alpha_c]_+u'_c,\qquad
 B=\max\bigl(\{0\}\cup\{|\alpha_c|:c\ne p\}\bigr).
\]
By \cite[Lemma 4.6 and (4.18)]{OAI}, every nonzero exponent \(y=\ell p+u'\) in the
support of a wall element away from the cut satisfies
\begin{equation}\label{eq:bound}
 0\le\ell\le M_\sigma(u'),\qquad
 L_\sigma y=\sum_{c\ne p}u'_cc'+(M_\sigma(u')-\ell)(-p).
\end{equation}
The bounds are additive and hence also apply to increments from inverses, products,
and conjugations. Only increments with \(|u'|\le d\) can contribute,
and their heights in both charts are at most \((B+1)d\). For fixed \(n\)
we truncate at the respective heights of \(n-w\) and
\(L_\sigma n-\mu_p(w)\), using order zero for a difference outside
its cone. The bound on increments leaves
only finitely many possible inputs. If a target lies outside its translate of the
cone, no sum of a supported input and a supported increment can reach it.

Pull back the second arrangement by \(T\) and take the common refinement
of both arrangements truncated at the orders needed for these targets
and inputs. At this precision all omitted walls act trivially. Within
the open half-space we can join any two generic points by a polygonal
path crossing one wall at a time, transversely and away from wall
boundaries. Thus \(\Delta_\sigma\) is constant on the half-space.
The truncation may depend on \(k\).

\smallskip\noindent\emph{The incoming half-space.}
Put \(a=\varpi(p,n)=\varpi(p,w+u)\), which is independent of \(k\). If
\(\sigma a\ge0\), then \(L_\sigma n=\mu_p(n)\). The linear map on covectors takes
\(\cV(n)\) to \(\cV(\mu_p(n))\). A sufficiently small common perturbation on side
\(\sigma\) computes both incoming coefficients. They agree because
\(\one_{n=w}=\one_{\mu_p(n)=\mu_p(w)}\).
By constancy, the identity holds on that entire side for every \(k\). When \(a=0\),
the argument applies on both sides.

\smallskip\noindent\emph{Crossing the cut.}
Suppose \(a\ne0\) and put \(b=|a|\), \(\tau=\sgn a\). We cross from side
\(\tau\) to side \(-\tau\). Near a point with \(h(p)=0\) and
\(h(c)<-2\) for \(c\ne p\), a short path crosses only the wall with
normal \(p\). Indeed, for \(|h(p)|<(B+1)^{-1}\), \eqref{eq:bound}
gives \(h(\ell p+u')<0\) for every supported wall exponent with
\(u'\ne0\). The same estimate applies in the other chart.

The two actions are \(\Ad(D_p)^\tau\) and \(\Ad(D_{-p})^{-\tau}\). In each chart the
input pairing has the sign required for the finite formula in \cite[(4.8)]{OAI}.
Using superscripts \({\rm in}\) and \({\rm out}\) for the values before and after
the crossing, respectively, we obtain
\begin{align*}
 F^{\rm out}_n&=\sum_{j=0}^{b}c_j F^{\rm in}_{n-jp},&
 G^{\rm out}_{L_{-\tau}n}&=\sum_{j=0}^{b}c_jG^{\rm in}_{L_{-\tau}n+jp},\\
 c_j&=e_j(v^{1-b},v^{3-b},\ldots,v^{b-1}).
\end{align*}
The arguments of \(e_j\) have product one and are closed under inversion,
so \(c_j=c_{b-j}\).
Each \(n-jp\) has the same pairing \(a\) as \(n\), and we have already proved the
comparison for all \(k\) on the incoming side. Replacing \(j\) by \(b-j\) in the
second sum identifies the two sums, since
\[
 L_\tau(n-jp)=L_{-\tau}n+(b-j)p .
\]
Constancy on the other half-space completes the induction.
\end{proof}

\begin{remark}\label{rem:products}
Let \(F_1,\ldots,F_a\) and \(F'_1,\ldots,F'_a\) be sections in the two
charts. Suppose corresponding factors agree coefficientwise under
\(L_\sigma\) at \(h,T(h)\) for every generic \(h\) on side \(\sigma\).
Their ordered products also agree at these points. Indeed, the support
bounds allow only finitely many tuples of input exponents
for each target. Applying the same linear map to every exponent gives a bijection of
these tuples and preserves the power of \(v\) in \eqref{eq:torus}.
For any \(m\) with \(\sigma\varpi(p,m)\ge0\), perturbing \(\cV(m)\)
into the open half-space of sign \(\sigma\) gives
\begin{equation}\label{eq:tracking}
 A_m^C(F_1\cdots F_a)=A_{\mu_p(m)}^{C'}(F'_1\cdots F'_a).
\end{equation}
In this formula the piecewise linear map \(\mu_p\) acts only on the total index.
\end{remark}

\section{Rotation and stabilization}\label{sec:rotate}

\subsection{Graph charts}
Our aim is to compute an incoming coefficient of the product in
\eqref{eq:normal} using only the anchors in the two color factors.
We rotate the bridges by successive mutations, following both the
marker label and the exponent of the desired coefficient. Once these
labels stabilize, we compare the supports allowed by two charts.
Their intersection will let us discard all terms involving bridges
in the color factors.

To construct the initial chart, concatenate the lists
\[
 d_i,\ b_{i,i},\ b_{i-1,i},\ldots,\ b_{1,i},\ d_{i+1}\qquad(1\le i<D)
\]
at their common endpoints. For consecutive entries \(a,b\) in this order
we call \(b-a\) a \emph{gap}. The gaps form the chart \(C\) and,
together with \(d_1,t\), form a basis of the original lattice.
A \emph{graph vector} is an integral combination of the vertex vectors.
Give each vertex weight one and \(t\) weight zero, extending the weight
linearly. A graph vector of weight zero lies in \(C^+\) precisely when
every prefix sum of its vertex coordinates is nonpositive. Indeed, in
the gap basis the coefficient of \(b-a\) is the negative of the prefix
sum through \(a\).

We also write \(E_k\) for the section with all-negative chamber value
\(E_k\), and use \(E(z)\) and \(\cE(W)\) for the corresponding
products and sums of sections. Each vertex \(a\) satisfies
\(a-d_1\in C^+\), so \(E_k\) has support in \(kd_1+C^+\) in the
all-negative chamber. Every wall action preserves this support bound.

\begin{lemma}\label{lem:initial}
In the initial all-negative chamber, \(\Theta_t^C=x_t\).
\end{lemma}
\begin{proof}
Let \(F\) have all-negative chamber value \(x_t\). For a gap \(c=b-a\),
the suffix condition gives
\(\varpi(c,t)=\one_{a\in\widehat M}-\one_{b\in\widehat M}\le0\).
Transport adds only elements of \(C^+\), so the coefficient at \(t\)
remains one and the support stays in \(t+C^+\). For \(0\ne y\in C^+\)
compute \(A_{t+y}^C(F)\) along a segment from the all-negative chamber
to a small perturbation of \(\cV(t+y)\). At the required finite order
perturb toward a generic all-negative covector so that each normal \(r\)
with \(\cV(t+y)(r)=0\) evaluates negatively at the perturbed endpoint.
Every wall crossed therefore has \(\cV(t+y)(r)>0\). Since each nonzero
increment is a positive multiple of its wall normal, increments summing
to \(y\) would give
\[
 0<\varpi(y,t+y)=\varpi(y,t)\le0.
\]
Hence \(F\) has the same incoming coefficients as \(\Theta_t^C\).
\end{proof}

A \emph{rotation} moves the bridge \(b\) with the smallest phase to
the end of the phase order. If \(b\) lies on level \(i\), put
\begin{equation}\label{eq:rotation}
 \delta_i=d_{i+1}-d_i,\qquad p=b-d_i,\qquad b'=b+\delta_i.
\end{equation}
The pairings of \(p\) with \(d_i,b,d_{i+1}\) are \(1,1,-1\),
respectively, and \(p\) is orthogonal to every other graph vertex.
Replacing \(b\) by \(b'\) at the end of level \(i\) therefore changes
the chart by \eqref{eq:change}. In particular, the last gap on this
level is \(d_{i+1}-b'=-p\). The new vertex vectors realize the graph
with the rotated phases, as in \cite[(5.4)]{OAI}. By
\cite[Lemma 5.2]{OAI}, the finite polynomials in the two all-negative chambers
satisfy \(E_k^{\rm old}=\Ad(D_p)E_k^{\rm new}\). Since this identity involves only
graph vectors, it remains valid after adjoining \(t\). The polynomial case of
\cite[Theorem 4.7]{OAI} thus compares the sections \(E_k\) in the two charts.

A \emph{period} consists of rotating each bridge once in phase order.
After \(L\) periods the phase order is again the original one, and
each bridge \(b\) on level \(i\) has become \(b+L\delta_i\).

\subsection{Sorting the marker}
Initially \(\varpi(t,a)=\one_{a\in\widehat M}\) for each vertex \(a\).
Starting with \(w=t\), update the marker label by \(\mu_p\) at each
rotation. For a move on level \(i\), write
\[
 (l,x,y)=(\varpi(w,d_i),\varpi(w,b),\varpi(w,d_{i+1})).
\]
Then \(w'=w+[x-l]_+p\). Pairing the new label with \(d_i,b',d_{i+1}\) gives
\begin{equation}\label{eq:sort}
 (l,x,y)\longmapsto
 \big(l+[x-l]_+,\ y-[l-x]_+,\ y-[x-l]_+\big).
\end{equation}
Indeed, \(\varpi(p,b')=-1\) and \(\varpi(w,b')=x+y-l\). All other vertex pairings
remain unchanged.

\begin{lemma}\label{lem:sort}
Put \(s=D-r\). After \(r\) periods, all subsequent moves fix the marker
label. Denote this label by \(t_*\). Its anchor pairings
\(\eta_i=\varpi(t_*,d_i)\) form the word \(1^s0^r\), with \(s\) ones
followed by \(r\) zeros.
\end{lemma}
\begin{proof}
We claim that after \(r-a\) periods, with \(r\ge a\ge0\), the anchor pairings form
the word \(0^a1^s0^{r-a}\) and the pairing at the bridge in row \(j\) on level \(i\)
is
\begin{equation}\label{eq:row}
 \begin{cases}
 \one_{a+1\le i\le a+s},&j>a,\\
 \one_{a\le i<a+s},&j\le a .
 \end{cases}
\end{equation}
For \(a=r\), the formula follows from the marking threshold at \(d_r\).

Suppose \(a\ge1\). The rows are processed in decreasing order. In rows
\(j>a\), each bridge has the same pairing as its current left anchor.
Rule \eqref{eq:sort} then fixes the anchor pairings and assigns the
right anchor's pairing to the bridge. In row \(a\), the moves on
successive levels \(a,\ldots,a+s-1\) take \((0,1,1)\) to \((1,1,0)\).
The remaining triples in this row are zero. Hence the block of ones
shifts one place to the left. In rows \(j<a\) the old bridge pairings
now agree with those of the shifted left anchors. Again the anchor
pairings stay fixed, and each bridge takes its right anchor's pairing.
This gives \eqref{eq:row} with \(a\) replaced by \(a-1\).

When \(a=0\), each bridge pairing equals that of its left anchor.
For any subsequent move with \(x\le l\), the label stays fixed and
the new bridge pairing is \(x+y-l\le x\), since the anchor pairings
are weakly decreasing. Thus \(x\le l\) persists for every bridge,
and no further move changes the label.
\end{proof}

\subsection{The total incoming index}
In each chart \(C\) let \(w\) denote the current marker label.
For \(N\ge0\), define \(\cF_N\) by taking the component of total
degree \(N\) in the palette variables,
\begin{equation}\label{eq:product}
 \cF_N=\big(\cE(V)\Theta_w^C\cE(U)\big)_{\deg(U,V)=N}.
\end{equation}
Choose \(m\) in the initial chart with \(A_m^C(\cF_N)\ne0\). We call
\(m\) the \emph{total incoming index} to distinguish it from the
label \(w\) of the marker alone. At each rotation replace \(m,w\) by
\(\mu_p(m),\mu_p(w)\), respectively. Proposition~\ref{prop:mutation},
the comparison for the graph polynomials, and \eqref{eq:tracking}
show that the incoming coefficient is unchanged. In every chart the
support of a degree-\(k\) color factor lies in \(kd_1+C^+\) and that
of the marker in \(w+C^+\). Hence
\begin{equation}\label{eq:relative}
 m-w-Nd_1\in C^+ .
\end{equation}
This condition follows from support alone.

By Lemma~\ref{lem:sort}, after \(r\) periods we have \(w=t_*\).
The difference \(m-t_*\) is then a graph vector of weight \(N\).
Write its coordinates in the current vertex basis as
\[
 m-t_*=\sum_{i=1}^D\nu_i d_i+\sum_b\kappa_b b,
 \qquad K_i=\sum_{b\text{ on level }i}\kappa_b,\qquad K_0=K_D=0.
\]
We apply the argument of \cite[Lemma 5.3]{OAI} to this difference of labels.

\begin{lemma}\label{lem:stable}
After sufficiently many periods, all subsequent moves fix \(m\), and
the sum \(K_i\) of the bridge coordinates on each level \(i\) is zero.
\end{lemma}
\begin{proof}
A move at \(p=b-d_i\) adds \(zp\) to \(m\), with
\(z=[-\varpi(p,m)]_+\). Expressing \(m+zp-t_*\) in the basis with
\(b'=b+\delta_i\) gives
\begin{equation}\label{eq:coords}
 \kappa'_{b'}=\kappa_b+z,\quad
 \nu'_i=\nu_i+\kappa_b,\quad
 \nu'_{i+1}=\nu_{i+1}-\kappa'_{b'} .
\end{equation}
All other coordinates remain unchanged. For \(1\le i<D\), the prefix
of \(m-t_*-Nd_1\) ending just before \(d_{i+1}\) has nonpositive sum
by \eqref{eq:relative}. Its negative is the deficit
\[
 B_i=N-\sum_{j\le i}(\nu_j+K_j)\ge0.
\]
By \eqref{eq:coords}, only \(B_i\) changes, by \(-\kappa'_{b'}\).
Each bridge coordinate is nondecreasing as we follow its bridge
through successive rotations. If \(K_i\) were positive at any step,
each subsequent period would decrease \(B_i\) by at least this positive
integer, contradicting \(B_i\ge0\). Thus \(K_i\le0\).

Each bridge coordinate on level \(i\) is therefore bounded above by
the negative of the sum of the other bridge coordinates on that level
after \(r\) periods. Since the finitely many bridge coordinates are
integral and nondecreasing, they all stabilize. Hence \(z=0\) at every
subsequent step, so \(m\) is fixed.

Start at a period boundary after stabilization. For a bridge \(b\)
on level \(i\), put \(p=b-d_i\). The cut roots of its successive moves
are \(p+L\delta_i\) for \(L\ge0\). Since \(m\) is fixed,
\(\varpi(p+L\delta_i,m)\ge0\) for every \(L\), so the slope in \(L\)
is nonnegative. Using \(\varpi(m-t_*,d_i)=K_i-K_{i-1}\) gives
\begin{equation}\label{eq:slope}
 0\le\varpi(\delta_i,m)
 =2K_i-K_{i-1}-K_{i+1}+\eta_i-\eta_{i+1}.
\end{equation}
Suppose \(K_a,\ldots,K_b\) is a maximal interval of negative values. Both neighbors
of this interval are zero, with the convention \(K_0=K_D=0\) at the boundaries.
Summing \eqref{eq:slope} over the interval gives
\[
 0\le K_a+K_b+\eta_a-\eta_{b+1}\le-1 .
\]
This contradiction also rules out a singleton interval, for which \(K_a\) occurs
twice. Thus no level sum is negative.
\end{proof}

Vanishing of \(K_i\) allows nonzero bridge coordinates on the same
level to cancel \cite[Example~5.4]{OAI}. To control these coordinates
in a product, we compare two positive cones.

\subsection{Two positive cones}\label{sec:cones}

Choose a period boundary after both \(m\) and \(t_*\) have stabilized.
Let \(C\) be the chart at this boundary, called the \emph{base chart},
and \(C_L\) the chart after \(L\) further periods. Use the bridge
vectors \(b\) and anchors of the base chart to compute the coordinates
\(\nu_i(y),\kappa_b(y)\) and level sums \(K_i(y)\) of any graph vector
\(y\). Define the target displacement \(R\) and the prefix sums \(P_i\) by
\[
 R=m-t_*-Nd_1,\qquad P_i(y)=\sum_{j\le i}\big(\nu_j(y)+K_j(y)\big).
\]
By \eqref{eq:relative} and Lemma~\ref{lem:stable}, \(R\in C^+\) and
\(K_i(R)=0\) for every \(i\). Choose an integer \(L\) and put
\begin{equation}\label{eq:L}
 L>\max_{1\le i<D}(-P_i(R)),\qquad P=C^+\cap C_L^+.
\end{equation}
In fact, \(R\in P\). To see this, apply \eqref{eq:relative} after these additional
periods and use the fact that both labels remain fixed.

\begin{lemma}[Prefix bound]\label{lem:prefix}
If \(y\in P\) and \(y\le_C R\), then \(K_i(y)\le0\) for every \(i\). In any
decomposition of \(R\) into elements of \(P\), all level sums of every summand
vanish.
\end{lemma}
\begin{proof}
Since \(R-y\in C^+\), we have \(P_i(R)\le P_i(y)\). Expressing \(y\) in the basis
with bridges \(b+L\delta_i\) leaves the bridge coordinates unchanged and adds
\(L(K_i(y)-K_{i-1}(y))\) to the \(i\)-th anchor coordinate. The corresponding prefix
sum in the new chart is nonpositive, so
\begin{equation}\label{eq:prefix}
 P_i(R)\le P_i(y)\le-LK_i(y).
\end{equation}
Thus \(LK_i(y)\le-P_i(R)<L\), which proves the first assertion by integrality. In
any such decomposition, each summand is bounded above by \(R\) in the order of the
base cone. The second assertion now follows from additivity and \(K_i(R)=0\).
\end{proof}

\smallskip\noindent\textit{A common path.}\enspace
We need a path from the all-negative chamber for \(C_L\) to a point
where we can read the incoming coefficient at \(m\) in the base chart.
We choose it so that every intervening mutation acts on exponents by
\(L_+=\id\). Following \cite[Lemma~5.5]{OAI}, define a covector \(Q\) by
\[
 Q(d_i)=D-i,\qquad Q(b-d_i)=L-\theta_b
\]
for the base bridges on level \(i\), and extend it to the remaining directions. Here
\(\theta_b\) denotes the phase of the bridge in the base chart. We have
\(Q(b+L\delta_i)=D-i-\theta_b\), so \(Q\) lies in the all-negative chamber for
\(C_L\). Each mutation during the next \(L\) periods has a cut root satisfying
\[
 p=b-d_i+j\delta_i,\quad 0\le j<L,\qquad
 Q(p)=L-\theta_b-j>0,\quad \cV(m)(p)\ge0.
\]
The last inequality says exactly that the move fixes the total index. Choose \(Q'\)
in the open set defined by \(Q'(c)<0\) for \(c\in C_L\) and \(Q'(p)>0\) for every
intervening cut root. This set contains \(Q\) and is therefore nonempty. The ray
\begin{equation}\label{eq:ray}
 h_s=Q'+s\cV(m),\qquad s\ge0
\end{equation}
stays on the positive side of every intervening cut. Thus both \(T\)
and \(L_+\) act as the identity along this ray at every change of chart.
For large \(s\), rescaling \(H=h_s\) by the positive scalar \(s^{-1}\)
gives a small perturbation \(\cV(m)+s^{-1}Q'\) in the same chamber.
For generic \(Q'\), we can therefore read the incoming coefficient at
\(m\) from the value at \(H\) to the required finite order.

To choose \(Q'\) and \(s\) by a finite procedure, consider all nonzero
\(z\in C^+\) of height \(|z|_C\le |R|_C\). Exclude \(Q'(z)=0\) for
each such \(z\).
For each linearly independent pair \(z,z'\) in this list, also exclude
\[
 Q'(z)\cV(m)(z')=Q'(z')\cV(m)(z)
\]
whenever at least one of \(\cV(m)(z),\cV(m)(z')\) is nonzero.
This prevents simultaneous crossings of distinct hyperplanes in the
list. Only finitely many proper hyperplanes in the space of \(Q'\)
are excluded, so there is a rational choice in the prescribed open set.
Take \(s\) to be one plus the maximum of zero and all nonnegative times
at which \(h_s(z)=0\) for a listed \(z\). This determines the
coefficients whose displacements from the lower bound lie in
\([0,R]_C\), since the increments contributing to these coefficients
have nonnegative gap coordinates and total height at most \(|R|_C\).

For the support arguments we also need generic points in every
intermediate chart. Perturb the rational choices within the same open
cells, preserving the strict signs and the order of the retained
crossings. Across the finitely many charts we can avoid the countably
many additional exceptional hyperplanes for \(Q'\), then the countably
many excluded endpoint times. Below, \(Q'\) and \(H\) denote these
generic real choices. On the prescribed interval in the base chart the
rational representatives give the same coefficients.

\begin{lemma}[Common support]\label{lem:support}
The following displacements all lie in \(P\).
\begin{enumerate}
\item For each monomial \(x_\ell\) in \(\Theta_{t_*}^C(H)\), the displacement
\(\ell-t_*\).
\item For each monomial \(x_a\) in the value of \(E_k\) at \(Q'\), the displacement
\(a-kd_1\).
\item For every wall on the segment from \(Q'\) to \(H\), all exponents in the wall
element and its inverse, as well as every increment under conjugation in either
direction.
\end{enumerate}
\end{lemma}
\begin{proof}
For the first assertion, apply Proposition~\ref{prop:mutation} at \(H\)
through the sequence of mutations from \(C\) to \(C_L\). Every move
fixes \(t_*\) and acts as the identity on exponents at \(H\). Hence
the support is contained in both \(t_*+C^+\) and \(t_*+C_L^+\).

For the second assertion, the comparison for polynomials identifies the value in the
base chart at \(Q'\) with the independent-set polynomial in the all-negative chamber
of the new chart. In the new order every vertex is at least \(d_1\). The same bound
holds for the anchors in the order of the base cone, and each moved bridge satisfies
\[
 b+L\delta_i-d_1=(b-d_1)+L(d_{i+1}-d_i)\in C^+.
\]
Summing over the chosen independent set proves the second assertion.

Finally, along this segment the comparison of wall elements in
\cite[Theorem 4.7]{OAI} is the identity. At a crossing, write the common wall
element as \(g=1+u\). The support of \(u\) lies in \(P\setminus\{0\}\). In either
completion the inverse is the sum of \((-u)^j\) over \(j\ge0\). For each exponent in
\(P\), its degree in the base chart bounds the number of terms that can contribute.
Thus the two expansions give the same coefficient, and all exponents of the inverse
again lie in \(P\). Conjugation adds one exponent from \(g\) and one
from \(g^{-1}\). Their sum lies in \(P\), which is closed under
addition.
\end{proof}

\subsection{Extraction at the target}
Restrict the independent sets in each color factor to the anchors.
The resulting polynomials are
\[
 E^{\an}(z)=\prod_{i=1}^D(1+zx_{d_i}),\qquad
 \cE^{\an}(W)=\prod_{z\in W}E^{\an}(z).
\]
Lemma~\ref{lem:prefix} restricts the displacements that can occur in
any contribution to the target exponent \(m\). Put
\[
 S=\{y\in P:y\le_C R,\ K_i(y)=0\text{ for all }i\}.
\]
For a series supported in \(a+P\), let \(\pi_a\) denote the projection onto the
terms with exponents in \(a+S\).

\begin{proposition}[Anchor replacement]\label{prop:anchor}
For \(0\le k\le D\) one has
\begin{equation}\label{factor}
 \pi_{kd_1}E_k(H)=\pi_{kd_1}\big([z^k]E^{\an}(z)\big).
\end{equation}
In particular, the chosen incoming coefficient satisfies
\begin{equation}\label{eq:anchors}
 A_m^C(\cF_N)=
 \coef m\big(\cE^{\an}(V)\Theta_{t_*}^C(H)\cE^{\an}(U)\big)_{\deg(U,V)=N}.
\end{equation}
\end{proposition}
\begin{proof}
The set \(S\) is finite, contains \(0,R\), and is closed under taking summands in
\(P\). Indeed, if \(y+z\in S\) with \(y,z\in P\), then each summand is bounded above
by \(R\). By Lemma~\ref{lem:prefix}, the two level sums at each level are
nonpositive. Since they add to zero, both vanish.

For two series \(F,G\) supported in \(a+P,b+P\), respectively, this closure property
gives
\begin{equation}\label{eq:proj}
 \pi_{a+b}(FG)=\pi_{a+b}\big((\pi_aF)(\pi_bG)\big).
\end{equation}
Projection leaves the retained exponents unchanged, so their pairing factors agree
on both sides. The same identity holds for any finite ordered product.

Fix a color and its degree \(k\), and set \(A=[z^k]E^{\an}(z)\).
At \(Q'\) we have \(\pi_{kd_1}E_k(Q')=\pi_{kd_1}A\). Indeed,
each bridge in the rotated graph contributes \(1\) to its level sum,
so the projection excludes every set containing a bridge. Every subset
of anchors is independent. For every \(y\in S\) we have
\[
 \varpi(y,d_i)=K_i(y)-K_{i-1}(y)=0 .
\]
Thus, at each crossing, all terms of \(\pi_0g\) and \(\pi_0g^{-1}\) commute with
every anchor monomial. Hence
\[
 \pi_{kd_1}\big((\pi_0g)(\pi_{kd_1}A)(\pi_0g^{-1})\big)
 =\pi_{kd_1}\big((\pi_{kd_1}A)\,\pi_0(gg^{-1})\big)
 =\pi_{kd_1}A
\]
by \eqref{eq:proj}. Interchanging \(g\) and \(g^{-1}\) gives the same conclusion for
the reverse crossing. Every crossing therefore preserves the projected anchor
polynomial. Lemma~\ref{lem:support} gives the required support bounds at each step.
This proves \eqref{factor}, since only finitely many walls act at the order under
consideration.

Now prescribe the degrees of the letters so that they sum to \(N\). Apply
\eqref{eq:proj} to their ordered product with the marker, using the lower bounds
\(kd_1\) for each color factor and \(t_*\) for the marker. Since \(R\in S\),
projection preserves the desired coefficient. Replace each projected color factor by
its projected anchor polynomial. Each \(d_i-d_1\) is a sum of forward gaps in either
chart, so the anchor polynomials satisfy the same support bounds.
Applying \eqref{eq:proj} in reverse removes the projections, including
that on the marker. Summing over the letter degrees proves
\eqref{eq:anchors}.
\end{proof}

\section{Incoming coefficients and elementary positivity}\label{sec:finish}

By Proposition~\ref{prop:anchor}, we may now sum over the two palettes
at each anchor independently. Write \(C_0\) for the initial chart,
and fix \(y\) with \(A_y^{C_0}(\cF_N)\ne0\). Follow \(y\) and \(t\)
through the rotations until they stabilize at \(m\) and \(t_*\),
respectively. Choose a base chart \(C\) at a period boundary after
stabilization and an endpoint \(H\) as in Section~\ref{sec:cones}.
These choices depend on \(y\) but are made before the degrees of
the individual letters are specified. Write
\[
 \Theta_{t_*}^C(H)=\sum_\ell f_\ell(v)x_\ell .
\]
The incoming coefficients of the theta section are zero or one, so
\(f_\ell(v)\in\N((v^{-1}))\) by \cite[Theorem~4.4]{OAI}.
Let \(k_i\) count the occurrences of \(x_{d_i}\) in the two anchor
products combined. Write \(\bk=(k_1,\ldots,k_D)\in\N^D\),
\(|\bk|=\sum_i k_i\), and recall that \(\eta_i=\varpi(t_*,d_i)\)
is either zero or one.

\begin{proposition}[Incoming expansion]\label{prop:leaf}
With these choices, we have
\begin{equation}\label{eq:final}
 A_y^{C_0}(\cF_N)=
 \sum_{|\bk|=N} f_{m-\sum_i k_i d_i}(v)\,
 v^{-\sum_i\eta_i k_i}
 \prod_{\eta_i=1} e_{k_i}[X]\prod_{\eta_i=0} e_{k_i}[Y].
\end{equation}

In particular, every incoming coefficient of \(\cF_N\) is a linear
combination of \(e_\lambda[X]e_\mu[Y]\) with coefficients in
\(\N((v^{-1}))\).
\end{proposition}
\begin{proof}
For \(\bk\in\N^D\) with \(|\bk|=N\), set \(\ell=m-\sum_i k_i d_i\). This is the only
marker exponent compatible with the given anchor multiplicities. We have
\(K_i(\ell-t_*)=0\) for all \(i\), since \(K_i(R)=0\) and the displacement differs
from \(R\) by a linear combination of anchors. It follows that
\begin{equation}\label{eq:pair}
 \varpi(\ell,d_i)=\eta_i .
\end{equation}
Write \(k_i=a_i+b_i\), with \(a_i\) occurrences of \(x_{d_i}\) from
the palette \(V\) on the left of the marker and \(b_i\) from \(U\) on
the right. The anchors commute with each other. By \eqref{eq:torus}
and \eqref{eq:pair}, their pairings with the marker contribute the
factor \(v^{\sum_i\eta_i(b_i-a_i)}\). The marker exponent depends only
on \(\bk\), so we can sum over these decompositions independently at
each anchor. Choosing \(j\) distinct letters from a palette \(W\) at a
fixed anchor contributes \(e_j[W]\), and different anchors can use
the same letter. The contribution of anchor \(i\) is therefore
\begin{align}
 \sum_{b=0}^{k_i} v^{\eta_i(2b-k_i)} e_{k_i-b}[V]e_b[U]
 &= v^{-\eta_i k_i} e_{k_i}[V+q^{\eta_i}U].\label{eq:split}
\end{align}

The alphabet in \eqref{eq:split} is \(X\) when \(\eta_i=1\) and \(Y\)
when \(\eta_i=0\), by \eqref{eq:alphabet}. Multiplying over all anchors
and applying Proposition~\ref{prop:anchor} yields the right-hand side of
\eqref{eq:final} for \(A_m^C(\cF_N)\). This equals the initial incoming
coefficient by \eqref{eq:tracking}. Since \eqref{eq:alphabet} is
invertible on power sums over \(\mathbb K\), the identity holds for
independent alphabets. The assertion about nonnegativity also holds
for vanishing incoming coefficients.
\end{proof}

\subsection{From incoming data to a finite formula}
We now specialize to \(N=n>0\). In the initial chart \(C_0\), let
\(H_-\) be the all-negative chamber. Recall that \(u\) is the sum
of the selected bridge vectors. Set
\[
 e=|E(G)|,\quad b=e+|M|,\quad a_0=t+nd_1,\quad a_1=t+u,\quad
 \mathcal B=[a_0,a_1]_{C_0}.
\]
The support of \(\cF_n\) lies in \(a_0+C_0^+\), and \(a_1\) is
the target exponent in \eqref{eq:normal}. Call \(y\in\mathcal B\)
\emph{active} if \(A_y^{C_0}(\cF_n)\ne0\). For each active \(y\)
make the choices in Proposition~\ref{prop:leaf} once and for all.
Write \(C_y,m_y,H_y\) for its base chart, stabilized index, and
endpoint, respectively. Define
\begin{equation}\label{eq:gf}
 g_y(v)=\coef{a_1}\Theta_y^{C_0}(H_-),\qquad
 f_{y,\bk}(v)=\coef{m_y-\sum_i k_i d_i}\Theta_{t_*}^{C_y}(H_y).
\end{equation}
For \(\bk\in\N^D\) with \(|\bk|=n\), let \(\lambda(\bk)\) consist of
the positive entries \(k_i\) with \(\eta_i=1\), arranged in weakly
decreasing order. Define \(\mu(\bk)\) similarly using \(\eta_i=0\).
The vector \(\bk\) retains the anchor positions even when entries
coincide. With \(\eta\cdot\bk=\sum_i\eta_i k_i\), put
\[
 W_{y,\bk}(v)=v^{b-\eta\cdot\bk}g_y(v)f_{y,\bk}(v).
\]

\begin{proof}[Proof of Theorem~\ref{thm:graph}]
For \(n=0\) the function is \(1\). For \(n>0\) use the embedding of
Lemma~\ref{lem:embed}. Expand \(\cF_n\) in theta sections with
coefficients \(A_y^{C_0}(\cF_n)\) by \cite[(4.11)]{OAI}, working one
monomial in the palette variables at a time. Taking the coefficient
of \(x_{a_1}\) in the all-negative chamber gives
\[
 \coef{a_1}\cF_n(H_-)
   =\sum_{y\in\mathcal B\ {\rm active}}g_y A_y^{C_0}(\cF_n).
\]
Indeed, \(\cF_n\) has support in \(a_0+C_0^+\), while
\(\Theta_y^{C_0}\) has support in \(y+C_0^+\). Thus only
\(a_0\le_{C_0}y\le_{C_0}a_1\) can contribute.
Proposition~\ref{prop:color}, Lemma~\ref{lem:initial}, and
Proposition~\ref{prop:leaf} now give
\begin{equation}\label{eq:blocks}
 \cC_{G,M}=\sum_{y\ {\rm active}}\ \sum_{|\bk|=n}
 W_{y,\bk}(v)\,e_{\lambda(\bk)}[X]e_{\mu(\bk)}[Y].
\end{equation}
Both coefficients in \eqref{eq:gf} lie in \(\N((v^{-1}))\) by
\cite[Theorem 4.4]{OAI}. Hence every weight \(W_{y,\bk}\) has nonnegative integer
Laurent coefficients.

It remains to exclude negative and odd powers of \(v\) and to bound
the degree. Setting \(U=0\) and \(V=Z\) gives \(X=Y=Z\).
For every partition \(\rho\vdash n\) we obtain
\begin{equation}\label{eq:diag}
 \sum_{\substack{y\ {\rm active},\ |\bk|=n\\ \sort(\bk)=\rho}} W_{y,\bk}(v)
   =[e_\rho[Z]]\chi_G[Z;v^2]\in\Z[v^2],
\end{equation}
where \(\sort(\bk)\) is the partition obtained by discarding zeros and
sorting the remaining entries in weakly decreasing order. Since \(G\)
has \(e\) edges, the ascent statistic is at most \(e\). The products \(e_\rho\)
form an integral basis, so the right-hand side has degree at
most \(2e\) in \(v\). For \(j\notin\{0,2,\ldots,2e\}\), its coefficient
of \(v^j\) vanishes. On the left this coefficient is a finite sum of
nonnegative integers, so \([v^j]W_{y,\bk}=0\) for each summand.
Thus every \(W_{y,\bk}\) lies in \(\N[q]\) and has degree at most \(e\)
in \(q\). Summing the weights proves the theorem.
\end{proof}

To index the individual copies of each term in \eqref{eq:blocks}, we
use a \emph{record} \(R=(y,\bk,d,j)\), where \(y\) is active,
\(|\bk|=n\), and \(d,j\) are integers satisfying \(0\le d\le e\) and
\begin{equation}\label{eq:copies}
 1\le j\le [v^{2d}]W_{y,\bk}(v).
\end{equation}
Write \(\bk(R)=\bk\), \(\deg R=d\), and
\((\lambda(R),\mu(R))=(\lambda(\bk),\mu(\bk))\). The set \(\mathcal R_M\) of all
records is finite, and we may rewrite \eqref{eq:blocks} as
\begin{equation}\label{record}
 \cC_{G,M}=\sum_{R\in\mathcal R_M}q^{\deg R}e_{\lambda(R)}[X]e_{\mu(R)}[Y].
\end{equation}
The index \(j\) distinguishes copies with the same incoming index,
anchor multiplicities, and degree. Different choices of \(y\) and
\(\bk\) can give the same bipartition.

\begin{lemma}[Effective enumeration]\label{lem:effective}
For a partition \(\rho\vdash n\) and an integer \(d\), one can enumerate
all records with \(\sort(\bk)=\rho\) and \(\deg R=d\) by finitely many
rational operations, without taking the coefficients of
\(e_\lambda[X]e_\mu[Y]\) as input.
\end{lemma}
\begin{proof}
To make the choices deterministic, write each rational number in
lowest terms with positive denominator. Order rational tuples by the
largest of their length, the absolute values of their numerators, and
their denominators. Break ties first by length and then lexicographically
by the sequence of numerator-denominator pairs. Each tuple has only
finitely many predecessors.

For the embedding, take the first tuple satisfying Lemma~\ref{lem:embed}.
Its entries are \(D,r\), the rational phases in the order
\eqref{eq:order}, and the \(n\) selected pairs \((j,i)\) in vertex order.
Such a tuple exists by the proof of the lemma. For lattice calculations,
list the current vertices in order, followed by \(t\). All vectors tested
lie in the original lattice, so we can omit the auxiliary dual directions.

We can test for activity before performing any rotations. In the initial chart,
\begin{equation}\label{eq:test}
 y\text{ is active}\quad\Longleftrightarrow\quad
 A_y^{C_0}(E_1^n\Theta_t^{C_0})\ne0 .
\end{equation}
Indeed, at \(U=0,V=Z\) the right-hand side tests the coefficient of
\(z_1\cdots z_n\) in \(A_y^{C_0}(\cF_n)\), since this monomial chooses
one \(E_1\) from each of \(n\) color factors. A nonzero coefficient
implies activity. Conversely, Proposition~\ref{prop:leaf} expresses
any nonzero incoming coefficient as a sum of elementary products with
nonnegative Laurent coefficients. On the diagonal each product
\(\prod_i e_{k_i}[Z]\) contributes \(n!/\prod_i k_i!>0\) to
\(z_1\cdots z_n\), so the coefficient cannot vanish.

To perform the test, transport the finite initial polynomial \(E_1^n x_t\) to an
incoming point for \(y\), restricting the computation to \([a_0,y]_{C_0}\). The
finite wall calculation of \cite[Lemma~4.3]{OAI} gives a rational function
of \(v\), which we can test for equality to zero. The test detects
activity even if \(g_y=0\).

For each active \(y\), track \(y,t\) for \(r\) periods. By Lemma~\ref{lem:sort},
the marker label has then stabilized at \(t_*\). At each period boundary,
starting with this one, let \(m\) denote the current image of \(y\). Stop at
the first boundary where \(K_i(m-t_*)=0\) for all levels and
\[
 \varpi(b'-d_i,m)\ge0,\qquad \varpi(\delta_i,m)\ge0
\]
for every current bridge \(b'\) on level \(i\). These inequalities ensure that every
subsequent move fixes \(m\). Indeed, by induction on the moves, all subsequent
cut roots have the form \(b'-d_i+j\delta_i\) for \(j\ge0\). Lemma~\ref{lem:stable}
guarantees that the search terminates. Take the least \(L\) allowed by \eqref{eq:L}
and the first rational \(Q'\) satisfying the finite conditions of
Section~\ref{sec:cones}, with the endpoint time specified there. This choice works
simultaneously for all \(\bk\). Indeed, the displacement of the marker exponent in
\eqref{eq:gf} is
\[
 (m_y-t_*-nd_1)-\sum_i k_i(d_i-d_1).
\]
If this displacement lies outside \(C_y^+\), the coefficient vanishes. Otherwise it
lies in the finite interval used to choose the endpoint.

Finally, use the recursion of \cite[Lemma~4.3]{OAI} on finite intervals,
with incoming coefficient one at the prescribed theta label and zero
elsewhere. This computes \(g_y\) and \(f_{y,\bk}\) as rational functions.
If either vanishes, there is no record. For a nonzero rational function
\(a\), let \(u_\infty(a)\) be the degree of its numerator minus that of
its denominator. With \(s=2d-b+\eta\cdot\bk\), the number of copies
in \eqref{eq:copies} is
\begin{equation}\label{eq:bounds}
 \sum_{i=s-u_\infty(f_{y,\bk})}^{u_\infty(g_y)}
       ([v^i]g_y)([v^{s-i}]f_{y,\bk}).
\end{equation}
Indeed, the exponents \(i,s-i\) of a contributing pair are bounded above by
\(u_\infty(g_y)\) and \(u_\infty(f_{y,\bk})\), respectively. An empty range
contributes zero. We compute the coefficients by division at \(v^{-1}=0\).

Keep only vectors with \(\sort(\bk)=\rho\). Order the records
lexicographically by the gap coordinates of \(y-a_0\) in increasing
vertex order, then by \(\bk\), and finally by \(j\). This gives the
required enumeration.
\end{proof}

\begin{example}[The two alphabets on the marked path]\label{ex:path3}
For the section in Example~\ref{ex:path}, we obtain
\begin{equation}\label{path3}
 \cC_{P_3,\{3\}}[X,Y;q]=e_3[X]+(q+q^2)e_3[Y]+q\,e_1[X]e_2[Y].
\end{equation}
Enumerating the proper colorings gives
\(\chi_{P_3}[Z;q]=(1+q+q^2)e_3[Z]+q e_2[Z]e_1[Z]\). For three fixed
distinct colors the six orders have total weight \(1+4q+q^2\).
A repeated color must occupy both endpoints and gives weight \(q\).
By Theorem~\ref{thm:graph} and \eqref{eq:diag}, exactly one of the
four assignments of the parts \(2,1\) to the two alphabets contributes,
with coefficient \(q\). With one letter in each palette, both
\(e_3[X]\) and \(e_3[Y]\) vanish, and only \(q e_1[X]e_2[Y]\) among
the four assignments gives \eqref{eq:marker-path}. For general palettes,
the diagonal specialization and
\(\cC_{P_3,\{3\}}[qU,U;q]=q\chi_{P_3}[U;q]\)
determine the two coefficients of shape \((3)\). This yields \eqref{path3}.
\end{example}

\subsection{From records to individual words}\label{sec:words}

We assign a record to each admissible word by matching two lists
indexed by the same partition and degree. To use this matching also in
Section~\ref{sec:forest-poirier}, we describe the unmarked bijection
for every mask \(J\). For a word \(s\) on an ordered alphabet \([h]\),
write \(Q(s)=\{j:s_j<s_{j+1}\}\) for its strict ascent set and
\(\mult(s)=(\#\{j:s_j=i\})_{i=1}^h\) for its multiplicity vector.
For \(n=0\), use the empty word and one empty record of degree zero,
with both partitions and both masks empty. Assume \(n>0\) below.

Before choosing a suffix, fix the unmarked rule of \cite[\S6]{OAI}
for \(G\), including its embedding with \(D_0\ge n\) anchors, its
generic choices, and the order of its histories. Pad each partition
\(\rho\vdash n\) with zeros to length \(D_0\). Let \(\mathcal T_\rho\)
denote the set of histories with anchor multiplicities \(\rho\)
in this construction. We use only the order on these histories and
the integer energy \(E(\tau)\) attached to each history \(\tau\),
together with the following bijections. The exact-mask refinement of
\cite[Lemma~6.6]{OAI} applied to \cite[(6.13)]{OAI} gives, for every
\(J\subseteq[n-1]\), a bijection
\begin{equation}\label{eq:plain}
 \{w\in\mathfrak S_n:P_G(w)=J\}
 \ \xrightarrow[\sim]{\Phi_J}\
 \coprod_{\rho\vdash n}
 \mathcal T_\rho\times
 \{s:\mult(s)=\rho,\ Q(s)=J\}.
\end{equation}
Here \(s\) is a word on \([D_0]\). Its strict ascent set equals the
mask of \(w\), and the history set \(\mathcal T_\rho\) is independent
of \(J\). If
\(\Phi_J(w)=(\tau,s)\), then \(E(\tau)=2\inv_G(w)-e\) by
\cite[(6.12)]{OAI}. In particular, for an admissible word \(w\)
the partition indexing its history in \(\Phi_\varnothing(w)\) is
\(\Lambda_G(w)\).

Both \(\Phi_J\) and its inverse are computable. By
\cite[Lemma 6.1, (6.9), Proposition 6.5]{OAI}, we can list the histories of each
fixed energy in the code order of \cite[\S6.1]{OAI}. We use the same order for every
\(J\).

\begin{proposition}[Matching by partition and degree]\label{prop:match}
Put
\[
 \mathcal T_{\rho,d}=\{\tau\in\mathcal T_\rho:E(\tau)=2d-e\},\qquad
 \mathcal R_{M,\rho,d}=\{R\in\mathcal R_M:\sort(\bk(R))=\rho,\ \deg R=d\}.
\]
For each \(\rho,d\), these two sets have the same cardinality. Pairing
the histories and records of equal rank in their respective lists
gives a computable bijection independent of \(J\).
\end{proposition}
\begin{proof}
When \(J=\varnothing\), each multiplicity vector determines a unique
weakly decreasing word. Hence \(\Phi_\varnothing\) identifies
\(\mathcal T_{\rho,d}\) with the admissible words \(w\) satisfying
\(\Lambda_G(w)=\rho\) and \(\inv_G(w)=d\). The coloring function of
\cite[Theorem~6.7]{OAI} counts color inversions. Reversing the order
of a finite color alphabet interchanges inversions and ascents, and
symmetry removes the reversal of the variables, as in
\cite[Lemma~2.5]{OAI}. This leaves the permutation word in
\(\Phi_\varnothing\) unchanged. It follows that
\[
 |\mathcal T_{\rho,d}|=[q^d e_\rho]\chi_G
   =|\mathcal R_{M,\rho,d}|.
\]
The second equality follows from \eqref{eq:diag} and \eqref{eq:copies}.
Use the unmarked order on the first list and Lemma~\ref{lem:effective}
on the second. Pairing entries in the same position is invertible and
depends only on the two lists, which are independent of \(J\).
\end{proof}

\begin{proof}[Proof of Theorem~\ref{graph}]
Given \(w\in\cA_G\), write \(\Phi_\varnothing(w)=(\tau,s)\) in
\eqref{eq:plain} and put \(\rho=\Lambda_G(w)\), \(d=\inv_G(w)\).
Match \(\tau\) to \(R\in\mathcal R_{M,\rho,d}\) by
Proposition~\ref{prop:match}. Since \(s\) is the unique weakly
decreasing word of multiplicity \(\rho\), this gives a degree-preserving
bijection from admissible words to records. Set
\((\lambda_M(w),\mu_M(w))=(\lambda(R),\mu(R))\).
Substituting in \eqref{record} gives \eqref{main}. Moreover,
\[
 \lambda_M(w)\sqcup\mu_M(w)=\sort(\bk(R))=\Lambda_G(w)
\]
for every suffix \(M\), since the unmarked history was fixed before
choosing \(M\). For \(n=0\), the empty word corresponds to the empty record.
\end{proof}

The rule requires no table of final coefficients. Determining the rank
of \(\tau\) and selecting \(R\) may require enumerating an entire class
of fixed partition and degree, so we make no claim of polynomial running
time.

\section{Signed permutations and fundamental coefficients}\label{sec:typeC}
For each bipartition \((\lambda,\mu)\) of \(n\), Main
Theorem~\ref{main:signed} and Theorem~\ref{thm:graph} give the following
formula for the coefficient introduced in Section~\ref{sec:introduction}.
\begin{equation}\label{eq:result}
 b^I_{\lambda,\mu}(q)=[h_\lambda[X]h_\mu[Y]]F_I^C=
 \sum_\ee q^{\delta_I(\ee)}
 c^{G_\ee,M_\ee}_{\lambda,\mu}(q)\ \in\ \N[q].
\end{equation}

\subsection{From a signed permutation to a bipartition}
To interpret each coefficient in~\eqref{eq:result} as a sum over
signed permutations, we read the statistics in~\eqref{eq:wstats}
from the inverse permutation.

\begin{proof}[Proof of Main Theorem~\ref{main:witness}]
For \(g\in W_n\), define its \emph{inverse word} \(w=(w_1,\ldots,w_n)\) by
\(g^{-1}e_j=e_{w_j}\), where \(e_{\bar i}=-e_i\). Each pair \(i,\bar i\)
contributes exactly one letter. Set \(\ee_i=1\) if that letter is \(i\)
and \(\ee_i=-1\) if it is \(\bar i\). Thus \(g\) determines a signing
\(\ee\) and an ordering \(w\) of its section. Conversely, such a pair
determines \(g^{-1}\) on the standard basis. To apply the graph rule, we
replace each letter by its rank in the section order.

First consider \(D_I(g)\). For \(1\le j<n\),
\[
 g^{-1}(e_j-e_{j+1})=e_{w_j}-e_{w_{j+1}}.
\]
The root on the right is positive precisely when \(w_j<w_{j+1}\) in
\(V_n\). In that case it belongs to \(I\) precisely when the two letters
are adjacent in \(G_\ee\). Thus \(D_I(g)=P_{G_\ee}(w)\), the set of
ascents across nonedges.

To compute \(d_I(g)\), set \(\mathbf 1_n=\sum_i e_i\). Since
\(g^{-1}\mathbf 1_n=\ee\), we have
\(\langle g\beta,\mathbf 1_n\rangle=\langle\beta,\ee\rangle\).
If this pairing is nonzero, then \(g\beta\) is a sum root, a long
root, or the negative of one of these. In each case the pairing has the sign of \(g\beta\). The negative
pairings for \(\beta\in I\) therefore contribute \(\delta_I(\ee)\)
by \eqref{eq:mark-cost}.

The pairing \(\langle\beta,\ee\rangle\) vanishes on a difference root
when the two signs agree and on a sum root when they differ. It never
vanishes on a long root. Hence the roots \(\beta\in I\) with
\(\langle\beta,\ee\rangle=0\) correspond bijectively to the edges
of \(G_\ee\). For an edge \(a<c\) in the
section order, let \(\operatorname{pos}_w(a)\) and
\(\operatorname{pos}_w(c)\) denote the positions of its endpoints in \(w\).
The corresponding root \(e_a-e_c\) has image
\(e_{\operatorname{pos}_w(a)}-e_{\operatorname{pos}_w(c)}\) under \(g\).
This image is negative exactly when \(w\) inverts the edge. We obtain
\begin{equation}\label{degree}
 d_I(g)=\delta_I(\ee)+\inv_{G_\ee}(w).
\end{equation}

If \(D_I(g)=\varnothing\), then \(w\in\cA_{G_\ee}\). Assign to \(g\)
the bipartition \((\lambda_{M_\ee}(w),\mu_{M_\ee}(w))\) of
Theorem~\ref{graph}. Apply \(\Omega=\omega_X\omega_Y\) to \eqref{main}
and sum over signings with the weights \(q^{\delta_I(\ee)}\) in
\eqref{eq:result}. The mask identity selects exactly the signed permutations
in \eqref{signed}, and \eqref{degree} gives their degrees.
\end{proof}

In characteristic zero, \(h_\lambda[X]h_\mu[Y]\) is the Frobenius characteristic of
the induced representation
\[
 \operatorname{Ind}_{W_\lambda\times W_\mu}^{W_n}
 (\mathbf 1\boxtimes\delta_\mu),
\]
where \(W_\lambda=\prod_i W_{\lambda_i}\) and \(W_\mu=\prod_i W_{\mu_i}\)
act on disjoint blocks. Here \(\mathbf 1\boxtimes\delta_\mu\) is trivial on
\(W_\lambda\) and acts by the product of the coordinate signs on \(W_\mu\)
\cite[Section~9.1]{BHL}, \cite[Table~2]{Lesnevich}. By semisimplicity,
\eqref{signed} gives a direct-sum decomposition of \(H^{2d}(\Hess_I;\Q)\)
up to isomorphism. The signed permutations with empty mask, degree \(d\),
and assigned bipartition \((\lambda,\mu)\) index the copies of the
displayed representation in this decomposition.

\begin{example}[The full character of \(I_\circ\)]\label{ex:full}
Table~\ref{tab:full} groups the eight coordinate signings by their first two
signs. Changing the third sign from positive to negative increases
\(\delta_{I_\circ}\) by one and leaves the marked graph unchanged after
relabeling by section order. In this example only, write \(x_j=h_j[X]\)
and \(y_j=h_j[Y]\). Applying \(\Omega\) to \eqref{path3} gives
\(S_\circ=x_3+(q+q^2)y_3+qx_1y_2\) for the first row.

\begin{table}[!htbp]
\centering\small
\caption{Contributions of the sections of \(I_\circ\). Edges and marks are indexed by
position in the section. The two entries in the shift column give
\(\delta_{I_\circ}\) for \(\eps_3=+,-\), respectively.}\label{tab:full}
\begin{tabular}{@{}ccccc@{}}
\toprule
\((\eps_1,\eps_2)\)&Edges&Marks&Shifts&\(S_{G_\eps,M_\eps}\)\\
\midrule
\((+,+)\)&\(12,23\)&\(3\)&\(0,1\)&\(S_\circ\)\\
\((-,+)\)&\(12\)&\(2,3\)&\(1,2\)&\((x_2+qy_2)x_1\)\\
\((+,-)\)&\(23\)&\(2,3\)&\(1,2\)&\([2]_qy_1x_2\)\\
\((-,-)\)&\(12,23\)&\(1,2,3\)&\(1,2\)&\([3]_qx_3+qx_2x_1\)\\
\bottomrule
\end{tabular}
\end{table}

In the second row the isolated marked vertex \(\bar1\) contributes \(x_1\),
and the edge contributes \(x_2+qy_2\) by \eqref{eq:edge} and
\eqref{eq:localbridge}. Weighting each signing by \(q^{\delta_{I_\circ}(\eps)}\)
and summing gives
\begin{equation}\label{eq:full-path}
 F_{I_\circ}^C=[2]_q\,[4]_qx_3+
 q[2]_q^2(y_3+x_2x_1+x_2y_1+x_1y_2).
\end{equation}
For \(\eps=(+,+,-)\), the increasing inverse word \((1,2,\bar3)\) has
empty mask and no edge inversions. The unique term of degree zero in
\eqref{path3} assigns it the bipartition \(((3),\varnothing)\).
The shift \(\delta_{I_\circ}(\eps)=1\) gives the contribution \(qh_3[X]\).
\end{example}

\subsection{Signed fundamental expansions}\label{sec:forest-poirier}

Fix a section \((G,M)\). To include all permutations, we retain the mask
\(J=P_G(w)\) in \eqref{eq:plain}. Proposition~\ref{prop:match} matches each
history of shape \(\rho\) to a record \(R\) independently of \(J\).
It remains to change the letter multiplicities of the accompanying word
from \(\rho\) to \(\bk(R)\) while preserving its strict ascent set \(J\).

\begin{lemma}\label{ascswap}
Let \(\alpha,\beta\) be nonnegative integer vectors of the same length
with the same decreasing rearrangement. There is a computable bijection
from words of multiplicity \(\alpha\) to words of multiplicity \(\beta\)
that preserves the strict ascent set.
\end{lemma}
\begin{proof}
First interchange the multiplicities of consecutive letters \(i\) and \(i+1\).
Keep fixed every adjacent occurrence of \(i\) followed by \(i+1\).
These pairs are disjoint. Among the remaining positions, every maximal
consecutive run of these two letters has the form \((i+1)^a i^b\).
Replace it by \((i+1)^b i^a\).

Neither run has an internal ascent. A fixed pair immediately to the left
ends in \(i+1\), and one immediately to the right begins with \(i\).
A neighboring letter outside \(\{i,i+1\}\) compares in the same way with
both letters. Hence the ascent set and the positions of the fixed pairs
are unchanged. The operation is an involution. It interchanges the two
multiplicities because each fixed pair contains one of each letter.

To determine the sequence of interchanges, scan the target vector from left
to right. At each position, move the first matching entry of the remaining
suffix of the current vector to that position by adjacent swaps. Perform
the corresponding involutions on words in the same order. The reverse
sequence gives the inverse bijection.
\end{proof}

\begin{proposition}[Exact masks]\label{prop:lift}
For each suffix \(M\), there is a computable bijection with computable inverse
\begin{equation}\label{eq:allwords}
 \mathfrak S_n\ \longleftrightarrow\
 \coprod_{R\in\mathcal R_M}\{s':\mult(s')=\bk(R)\}.
\end{equation}
If \(w\mapsto(R,s')\), then \(Q(s')=P_G(w)\) and \(\deg R=\inv_G(w)\).
Moreover, \(\sort(\bk(R))\) is the partition indexing the history of \(w\)
in \eqref{eq:plain}.
\end{proposition}
\begin{proof}
For \(n=0\), match the empty permutation with the empty record and
the empty word. For \(n>0\), put \(J=P_G(w)\) and write
\(\Phi_J(w)=(\tau,s)\) as in \eqref{eq:plain}.
Let \(\rho\) be \(\mult(s)\) with trailing zeros removed, and put
\(d=\inv_G(w)\). Match \(\tau\) to the record \(R\) of equal rank in
\(\mathcal R_{M,\rho,d}\) by Proposition~\ref{prop:match}. The unmarked
and marked constructions have \(D_0\) and \(D\) anchors, respectively.
Pad \(\rho\) and \(\bk(R)\) with trailing zeros to length \(D_0+D\).
Their decreasing rearrangements agree, so Lemma~\ref{ascswap} takes \(s\)
to a word \(s'\) with multiplicities \(\bk(R)\) and \(Q(s')=J\). All
its letters lie in \([D]\).

Conversely, recover \(\rho=\sort(\bk(R))\) and \(d=\deg R\) from \(R\).
Its rank in \(\mathcal R_{M,\rho,d}\) determines \(\tau\).
The two padded vectors determine the swaps to undo on \(s'\), giving
a word \(s\) on \([D_0]\) with \(Q(s)=Q(s')\). Apply
\(\Phi_{Q(s')}^{-1}\) to \((\tau,s)\) to recover \(w\).
\end{proof}

Tracking the masks gives expansions of \(F_I^C\) and
\(\mathbb X^C_{\Gamma(I)}\) in Poirier's signed fundamental functions \cite{Poirier}. Following
\cite[Definition~2.1 and equation~(2.9)]{ForestAAER}, for a sign word
\(\zeta\in\{+,-\}^n\) we call \(D\subseteq[n-1]\) \emph{admissible}
if it contains every position \(j\) with \((\zeta_j,\zeta_{j+1})=(+,-)\)
and none with \((\zeta_j,\zeta_{j+1})=(-,+)\).
Write \(z_i^+=x_i\) and \(z_i^-=y_i\) for the letters of \(X\) and
\(Y\), respectively. Define
\[
 F^{\rm P}_{\zeta,D}(X,Y)=
 \sum_{\substack{1\le i_1\le\cdots\le i_n\\
                   i_j<i_{j+1}\ (j\in D)}}\prod_{j=1}^n z_{i_j}^{\zeta_j}.
\]
For \(n=0\) we set the function equal to \(1\).

Given \(g\in W_n\), apply Proposition~\ref{prop:lift} to its inverse word
in its section, and denote the output by \((R,s)\). Recall that the
anchor pairing \(\eta_i\) is \(1\) for an \(X\)-factor and \(0\) for a
\(Y\)-factor in \eqref{eq:final}. Set \(\zeta_j(g)=+\) if
\(\eta_{s_j}=1\) and \(\zeta_j(g)=-\) otherwise. These signs record the
alphabet at each position of \(s\) and need not agree with the coordinate
signs. Write \(E(g)=\{1\le j<n:\zeta_j(g)=\zeta_{j+1}(g)\}\) and
let \(\triangle\) denote symmetric difference.

\begin{corollary}[Graded Poirier positivity]\label{signedfund}
In each of the following expansions, the indices are admissible and the coefficients
belong to \(\N[q]\).
\begin{align}
 F_I^C[X,Y;q]&=\sum_{g\in W_n}q^{d_I(g)}
 F^{\rm P}_{\zeta(g),D_I(g)}(X,Y),\label{poirier}\\
 \mathbb X^C_{\Gamma(I)}[X,Y;q]&=\sum_{g\in W_n}q^{d_I(g)}
 F^{\rm P}_{\zeta(g),\,D_I(g)\triangle E(g)}(X,Y).
 \label{poirier-dual}
\end{align}
\end{corollary}

\begin{proof}
By Lemma~\ref{lem:sort}, the sequence \(\eta\) is weakly decreasing. Hence a transition \(+\to-\)
forces \(s_j<s_{j+1}\), and a transition \(-\to+\) forces \(s_j>s_{j+1}\).
Thus \(Q(s)=D_I(g)\) is admissible. Taking its symmetric difference with
\(E(g)\) changes membership only at positions with equal consecutive signs,
so the second index set is admissible as well.

For \eqref{poirier}, apply \(\Omega\) to \eqref{record}. Fix \(R\) and
label each factor by its anchor, keeping equal factors distinct. A term
of the complete homogeneous factor at anchor \(i\) is specified by a
weakly increasing list of \(k_i\) indices in its alphabet. Merge the lists
in increasing order of index, breaking ties in decreasing order of anchor.
Reading the anchors gives a word \(s\) with \(\mult(s)=\bk(R)\).
The merged indices increase strictly at every position in \(Q(s)\).
Conversely, these strict inequalities force the anchors in each run of
equal indices to be weakly decreasing. Taking the subsequence at each
anchor recovers the original lists uniquely.

For \eqref{poirier-dual}, the elementary factors in \eqref{record} give
strictly increasing lists. Merge them in increasing order of index, breaking
ties first by sign, with \(-\) preceding \(+\), and then by increasing
anchor within each sign. A strict increase of indices is required at each
\(+\to-\) transition and at each position with equal signs and
\(s_j\ge s_{j+1}\). These positions form \(Q(s)\triangle E(g)\).
Conversely, in any run of equal indices the minus signs must precede the
plus signs, and the anchors of each sign must increase strictly. Since
each anchor has a fixed sign, none can repeat in the run. Thus the
subsequence at each anchor recovers a strictly increasing list.

By \eqref{eq:allwords}, as \(g\) ranges over \(W_n\), every triple
\((\eps,R,s)\) occurs exactly once. Its exponent is
\(\delta_I(\eps)+\deg R=d_I(g)\) by \eqref{degree}.
Summing over the sections as in \eqref{eq:global} and using
\eqref{eq:localbridge} and Main Theorem~\ref{main:signed} gives the
two expansions. The finite-alphabet identities determine every monomial
coefficient, since both alphabets can be taken large enough to contain
its support.
\end{proof}

\begin{example}[A nonempty mask]\label{ex:C3}
For the section \(1<2<\bar3\) of Example~\ref{ex:path}, the terms of
\eqref{path3} with a single part give constant anchor words. Only the
record for \(q\,e_1[X]e_2[Y]\) admits a nonempty mask. Its two occupied
anchors \(A<B\) have multiplicities \(1,2\) and signs \(+,-\), respectively.

Consider the signed permutation \(g\) with inverse word \((1,\bar3,2)\), whose
standardization in the section order is \(132\). Its edge inversion number is \(1\).
The images of the two adjacent differences are
\[
 g^{-1}(e_1-e_2)=e_1+e_3\notin I_\circ,\qquad
 g^{-1}(e_2-e_3)=-(e_2+e_3).
\]
Thus \(D_{I_\circ}(g)=\{1\}\), and adding the shift to the edge inversion
number gives \(d_{I_\circ}(g)=2\). The only word with these multiplicities
and strict ascent set \(\{1\}\) is \(ABB\). Its contribution to
\eqref{poirier} is \(q^2F^{\rm P}_{+--,\{1\}}\). Since \(E(g)=\{2\}\),
its contribution to \eqref{poirier-dual} is \(q^2F^{\rm P}_{+--,\{1,2\}}\).
The nonempty mask excludes this signed permutation from \eqref{signed}.
\end{example}

\section{Applications and further questions}\label{sec:applications}

\subsection{Complete sections}
For a complete section graph, two specializations determine the entire
marked character. The first restricts the possible bipartitions, and the
second separates their coefficients.

\begin{proposition}\label{prop:forest-poirier-clique}
Let \(r\ge1\) and \(0\le k\le r\), and let \(M\) consist of the last
\(k\) vertices of \(K_r\). Then
\[
 S_{K_r,M}[X,Y]=[r-1]_q!\bigl([k]_qh_r[X]+q^k[r-k]_qh_r[Y]\bigr).
\]
\end{proposition}
\begin{proof}
A proper coloring of \(K_r\) uses \(r\) distinct colors. Summing over
their orders with the ascent weight gives \([r]_q!\) for each color set.
Thus \(\chi_{K_r}[Z;q]=[r]_q!e_r[Z]\) and
\(H_{K_r}[Z]=[r]_q!h_r[Z]\).
By \eqref{eq:section}, \(S_{K_r,M}[Z,Z]=H_{K_r}[Z]\).
On this diagonal, \(h_\lambda[X]h_\mu[Y]\) becomes
\(h_{\lambda\sqcup\mu}[Z]\). Theorem~\ref{thm:graph} and
\eqref{eq:localbridge} ensure that the coefficients are nonnegative, so
only \(\lambda\sqcup\mu=(r)\) can occur.

Write \(S_{K_r,M}=a h_r[X]+b h_r[Y]\). The specializations at
\((Z,Z)\) and \((qZ,Z)\), the latter by \eqref{native:local-diagonal},
give \(a+b=[r]_q!\) and \(q^ra+b=q^k[r]_q!\), respectively.
Solving over \(\Q(q)\) gives the stated coefficients.
\end{proof}

For \(n\ge1\), take \(J_n=\Phi^+(C_n)\setminus\{2e_1\}\).
Each section is complete. By \eqref{eq:mark-cost}, its number of marks
and degree shift are
\[
 |M_\eps|=n-1+\ind_{\eps_1=-1},\qquad
 \delta_{J_n}(\eps)=(n-1)\ind_{\eps_1=-1}
      +\sum_{i=2}^n(n-i+1)\ind_{\eps_i=-1}.
\]
In the sum over \(\eps_2,\ldots,\eps_n\), the common factor is
\([n-1]_q!\prod_{j=1}^{n-1}(1+q^j)=\prod_{j=1}^{n-1}[2j]_q\).
Summing over \(\eps_1\) and using \([n-1]_q+q^{n-1}[n]_q=[2n-1]_q\)
recovers the type \(C_n\) formula of \cite[Proposition~7.1]{BHL},
\[
 F_{J_n}^C[X,Y;q]=\Bigl(\prod_{j=1}^{n-1}[2j]_q\Bigr)
       \bigl([2n-1]_qh_n[X]+q^{n-1}h_n[Y]\bigr).
\]

\subsection{The right quotient and unicellular LLT polynomials}\label{sec:tc-right}

The spline module \(\mathcal M_I\) carries two polynomial actions.
The left action is pointwise multiplication, and the quotient
\(V_I=\mathcal M_I/P_+\mathcal M_I\) gives ordinary cohomology
by \eqref{geom:ordinary}. For the right action
\((f\cdot p)(w)=f(w)w(p)\), the variable \(x_i\) acts by multiplication
by the spline \(t_i(w)=w(x_i)\). Define the corresponding quotient and
its graded Frobenius characteristic by
\[
 R_I=\mathcal M_I\Big/\sum_{i=1}^n t_i\mathcal M_I,\qquad
 \mathcal L_I^C[X,Y;q]=\sum_{d\ge0}q^d\ch((R_I)_d).
\]
Each \(t_i\) is invariant under the dot action \eqref{geom:dot}, so
\(R_I\) inherits this action. Since the simple roots span the space
\(P_1\) of linear forms, the complexification of \(R_I\) is the LLT
representation of Precup and Sommers \cite[(A.3), (A.6)]{PS}.
For a NUIG \(G\), the unicellular LLT polynomial
\(\operatorname{LLT}_G[T;q]\), named after Lascoux, Leclerc and Thibon,
is obtained by summing over all colorings in the definition of
\(\chi_G[T;q]\) in Section~\ref{sec:star}. In particular, adjacent
vertices may have the same color. The graph on no vertices contributes \(1\).

\begin{corollary}[Right quotient]\label{cor:tc-right}
For each signing \(\eps\) and decomposition \([n]=A\sqcup B\), set
\(b_\eps(A,B)=\delta_I(\eps)+e_{G_\eps}(A,B)+|A\cap M_\eps|\).
For independent alphabets \(X,Z\), we have
\begin{equation}\label{eq:tc-right-sum}
 \mathcal L_I^C[X,X+(1+q)Z;q]
 =\sum_{\eps}\ \sum_{A\sqcup B=[n]} q^{b_\eps(A,B)}
 \operatorname{LLT}_{G_\eps[A]}[Z;q]\,
 \operatorname{LLT}_{G_\eps[B]}[X;q].
\end{equation}
\end{corollary}
\begin{proof}
For a graded representation \(U\), write
\(\operatorname{Tr}_q(w,U)=\sum_d q^d\operatorname{Tr}(w\mid U_d)\).
The two polynomial actions give decompositions of \(\mathcal M_I\)
whose polynomial factors have graded traces \(1/\det(1-qw)\) on
the left and \(1/(1-q)^n\) on the right, since the \(t_i\) are invariant
\cite[Lemma~A.1 and (A.7)--(A.8)]{PS}. Comparing the two expressions gives
\[
 \frac{\operatorname{Tr}_q(w,V_I)}{\det(1-qw)}
 =\operatorname{Tr}_q(w,\mathcal M_I)
 =\frac{\operatorname{Tr}_q(w,R_I)}{(1-q)^n}.
\]
A cycle of length \(r\) in the underlying permutation, with product of
coordinate signs \(\sigma\), contributes \(1-\sigma q^r\) to the
determinant. Its Frobenius factor is \(p_r[X]+\sigma p_r[Y]\).
Dividing this factor by \(1-\sigma q^r\) for each cycle amounts to
the following plethystic substitution, by \eqref{eq:plethysm}.
\begin{equation}\label{eq:tc-right-transform}
 \mathcal L_I^C[X,Y;q]=(1-q)^n F_I^C\!
 \left[\frac{X+qY}{1-q^2},\frac{Y+qX}{1-q^2};q\right].
\end{equation}
Set \(Y=X+(1+q)Z\). Applying \eqref{eq:UV} to the two alphabets on
the right of \eqref{eq:tc-right-transform} gives \(U=Z/(1-q)\)
and \(V_0=X/(1-q)\). In type \(A\), the trivial line in the
permutation representation cancels in the ratio of traces. For a NUIG
on \(m\) vertices, the same comparison gives
\(\operatorname{LLT}_G[T;q]=(1-q)^mH_G[T/(1-q);q]\)
by \cite[Corollary~7.9(2)]{PS}. Split the factor \((1-q)^n\) according
to \(n=|A|+|B|\) and apply this formula to both factors of
\eqref{eq:local-reference}. Summing over signings by
\eqref{eq:intro-sections} gives \eqref{eq:tc-right-sum}.
\end{proof}

To recover the multiplicities in \cite[Question~A.7]{Lesnevich}, substitute
\(Z=(Y-X)/(1+q)\) into \eqref{eq:tc-right-sum} and extract the coefficient
of \(q^d s_\lambda[X]s_\mu[Y]\). This is a finite calculation in each
degree \(d\), since \(p_r[Z]=(p_r[Y]-p_r[X])/(1+q^r)\) and
\(1+q^r\) is invertible modulo \(q^{d+1}\).

Two further specializations follow. Combining \eqref{eq:tc-right-transform} with
\eqref{eq:tc-paired-shift} gives
\(\mathcal L_I^C[0,Z;q]=q^{|L(I)|}\mathcal L_I^C[Z,0;q]\). Applying \(\omega_Z\) to
\eqref{eq:tc-paired-shift} and canceling the common power of \(q\) in
Remark~\ref{sec:color-comparison} yields
\(\mathbb X^C_{\Gamma(I)}[Z,qZ;q]=\rho_Z A_I^{\rm all}\).

\subsection{Marked growth in two tableaux}\label{sec:source-tableaux}

Hikita's insertion rule in \eqref{eq:ordinary} gives a probabilistic
interpretation of the path sum in the alphabets \(X-Y\) and \(Y\).
Fix a signing \(\eps\), put \(G=G_\eps\) and \(M=M_\eps\), and write
\(V(G)=A\sqcup B\) as in \eqref{eq:section}. We record the difference
source \(A\) in a tableau \(T^D\) and the ordinary source \(B\) in
a tableau \(T^O\).

Visit the vertices in decreasing section order, labeling them
\(1,\ldots,n\) in order of arrival. For a vertex \(v\), let \(E_v\)
be the set of columns occupied by its previously inserted neighbors
in the same tableau. Choose a column \(c_v\in\cW(E_v)\) and insert the
label of \(v\) at the bottom of that column.

At each step, column \(j\) of either tableau has one box for every path
of size at least \(j\) in the corresponding cover. The column heights
therefore form a weakly decreasing sequence. The labels increase along
rows and down columns, so the pair \(T=(T^D,T^O)\) is a standard Young
bitableau. Conversely, the tableau containing each label determines
whether its vertex lies in \(A\) or \(B\). Its column determines the
parent whenever \(c_v>1\), by the rule following \eqref{eq:corners}.
Thus \(T\) recovers both covers. If \(\alpha,\beta\) are the respective
partitions of row lengths, then \((\eps,T)\) contributes to
\eqref{eq:global} the term
\begin{equation}\label{eq:source-tableau-sum}
 q^{\delta_I(\eps)+e_G(A,B)}
 \prod_{v\in V(G)}\bigl([c_v-1+m_v]_q\phi_{c_v}(E_v)\bigr)
 \,h_\alpha[X-Y]h_\beta[Y],
\end{equation}
where \(m_v=\ind_{\{v\in M\}}\) on \(A\) and \(m_v=1\) on \(B\), as in
\eqref{eq:seed} and \eqref{eq:ordinary}.

\begin{proposition}[Normalized growth]\label{prop:marked-growth-law}
Fix a NUIG \(G\) with marked suffix \(M\) and a real number \(q>0\).
Set \(d_v=|N_G^+(v)|\), \(m_v=\ind_{\{v\in M\}}\), and
\(\mathcal Z_{G,M}=\prod_v[d_v+m_v]_q\). If \(\mathcal Z_{G,M}>0\),
the transition probabilities
\begin{equation}\label{eq:marked-kernel}
 K_v(c\mid E_v)=\frac{[c-1+m_v]_q\phi_c(E_v)}{[d_v+m_v]_q},
 \qquad c\in\cW(E_v),
\end{equation}
applied in decreasing vertex order define a probability measure on
recording tableaux \(T\) satisfying
\begin{equation}\label{eq:marked-expectation}
 P_{G,M}[Z]=\mathcal Z_{G,M}\,
     \mathbb E_K\!\left[h_{\operatorname{shape}(T)}[Z]\right].
\end{equation}
If \(\mathcal Z_{G,M}=0\), then \(P_{G,M}=0\).
\end{proposition}
\begin{proof}
Work first over \(\Q(q)\). For a finite set \(E\subset\mathbb Z_{>0}\),
write \(\phi_c(E;q)\) for the weight in \eqref{eq:corner}. Each maximal interval
\([a,b]\) of \(E\) contributes \(b+1\) to \(\cW(E)\) and, if \(a>1\),
\(a\) to \(\cR(E)\). Thus
\[
 \sum_{a\in\cW(E)}(a-1)-\sum_{b\in\cR(E)}(b-1)=|E|.
\]
Since \([u]_{q^{-1}}=q^{1-u}[u]_q\) and \(|\cW(E)|=|\cR(E)|+1\),
\eqref{eq:corner} gives
\(\phi_c(E;q^{-1})=q^{c-1-|E|}\phi_c(E;q)\) for \(c\in\cW(E)\).
Applying Hikita's normalization \cite[Remark~4.8]{Hikita} at \(q\)
and \(q^{-1}\) yields
\[
 \sum_{c\in\cW(E)}\phi_c(E;q)=1,\qquad
 \sum_{c\in\cW(E)}q^{c-1}\phi_c(E;q)=q^{|E|}.
\]
For \(m=0,1\), subtracting \(q^m\) times the second identity from
the first and dividing by \(1-q\) gives
\begin{equation}\label{eq:marked-moment}
 \sum_{c\in\cW(E)}[c-1+m]_q\phi_c(E)=[|E|+m]_q,
\end{equation}
which extends to \(q=1\) by continuity. Now let \(q>0\) be real.
The later neighbors of \(v\) form a clique, so they occupy distinct
columns and \(|E_v|=d_v\). The interlacing in \eqref{eq:corners} gives
\(\phi_c(E_v)>0\). When \(\mathcal Z_{G,M}>0\), the weights in
\eqref{eq:marked-kernel} are nonnegative and sum to one by
\eqref{eq:marked-moment}. Multiplying them along an insertion sequence
gives the weight in \eqref{eq:seed} divided by \(\mathcal Z_{G,M}\),
proving \eqref{eq:marked-expectation}. If \(\mathcal Z_{G,M}=0\),
some \(v\) has \(d_v=m_v=0\). Its only available column is \(1\),
of weight zero, so every cover has weight zero.
\end{proof}

To sample a pair of tableaux, first choose \((\eps,A,B)\) with probability
proportional to
\(q^{\delta_I(\eps)+e_G(A,B)}
 \mathcal Z_{G[A],M\cap A}\mathcal Z_{G[B],B}\).
The choices with \(A=\varnothing\) ensure positive total mass.
Conditional on this choice, grow the two tableaux independently by
\eqref{eq:marked-kernel} on their respective induced graphs.
With \(X=U+V\) and \(Y=V\), equation~\eqref{eq:source-tableau-sum} gives
\begin{equation}\label{eq:shifted-probability}
 \cS_I[U+V,V;q]=\cS_I[1+1,1;q]\,
 \mathbb E\!\left[h_\alpha[U]h_\beta[V]\right].
\end{equation}
Indeed, setting \(U=V=1\), each a one-letter alphabet, gives
\(h_\alpha[1]h_\beta[1]=1\). Hence \(\cS_I[1+1,1;q]\) is the total mass.

For fixed \(T\), expand \(h_\alpha[X-Y]\) row by row using
\eqref{eq:cut}. In the resulting expansion of \(h_\alpha[X-Y]h_\beta[Y]\),
each term of shape \((\lambda,\mu)\) has sign
\((-1)^{\ell(\mu)-\ell(\beta)}\), since \(T^O\) accounts for
\(\ell(\beta)\) of the \(Y\)-parts.

\begin{example}[Growth on the marked path]\label{sec:examples}
Take \(G=P_3\) and \(M=\{3\}\) as in Example~\ref{ex:path}.
When \(A=V(G)\), only the second cover in Figure~\ref{fig:corners}
has nonzero marked weight, so the normalized growth rule gives
shape \((3)\) with probability one.

Every path in \(A\) must start at \(3\) to contribute to~\eqref{eq:section}.
The four possible sets are \(A=\varnothing,\{3\},\{2,3\},V(G)\).
Their contributions, in this order, give
\[
 S_{G,M}=H_G[Y]+[2]_qh_1[X-Y]h_2[Y]
          +h_2[X-Y]h_1[Y]+h_3[X-Y].
\]
By \eqref{eq:cut}, the second and fourth terms contribute \([2]_q\)
and \(-1\) to the coefficient of \(h_1[X]h_2[Y]\). Their sum is
\([2]_q-1=q\), in agreement with \eqref{path3} after applying \(\Omega\).
\end{example}

\subsection{Specializations and parent choices}

For a NUIG \(G\) with marked suffix \(M\), let \(G^{\rm op}\) be the
same graph with the vertex order reversed. The complement
\(M^c=V(G)\setminus M\) is a suffix in this order.

\begin{corollary}[Pure alphabets]\label{cor:pure-marked-boundaries}
For any NUIG \(G\) and suffix \(M\),
\[
 S_{G,M}[X,0]=P_{G,M}[X],\qquad
 S_{G,M}[0,Y]=q^{|M|}P_{G^{\rm op},M^c}[Y].
\]
Both functions have coefficients in \(\N[q]\) in the complete homogeneous basis.
\end{corollary}
\begin{proof}
When \(Y=0\), only the empty ordinary source contributes in
\eqref{eq:section}, giving the first identity. For the second, let
\(U,V_0\) be as in \eqref{eq:UV} and write \(P^{\rm op}_{M^c}\) for the
marked family on \(G^{\rm op}\). Reversing the vertex order reverses the
order of convolution factors because \(e_{G^{\rm op}}(A,B)=e_G(B,A)\).
It preserves \(H\) by color reversal and symmetry. Apply
Theorem~\ref{thm:local} and \eqref{eq:reference} to \(G^{\rm op}\)
with \((Y-X)/(q-1)=-U\). In the original convolution order this gives
\(P^{\rm op}_{M^c}[Y-X]=H[U]\star D_{M^c}H[-U]\).
Since \(D_MD_{M^c}=D_{\mathrm{all}}\), we obtain
\begin{align*}
 (D_M P^{\rm op}_{M^c}[Y-X])\star H[X]
 &=(D_MH[U])\star H[-qU]\star H[X]\\
 &=(D_MH[U])\star H[V_0]=S[X,Y].
\end{align*}
In the last line we used \(X-qU=V_0\) together with \eqref{eq:ordinary-coproduct} and
\eqref{eq:local-reference}. Setting \(X=0\) and evaluating on the full vertex set
gives the second identity. Positivity follows from \eqref{eq:localbridge} and
Theorem~\ref{thm:graph}.
\end{proof}

For independent alphabets \(X,D\) we also have the sign rule
\begin{equation}\label{eq:virtual-sign-uniformity}
 (-1)^{\ell(\mu)}[h_\lambda[X]h_\mu[D]]\,
       \cS_I[X,X-D;q]\in\N[q].
\end{equation}
Indeed, in the positive complete homogeneous expansion given by Main
Theorems~\ref{main:witness} and~\ref{main:signed}, expand each \(h_r[X-D]\) using
\eqref{eq:cut}. Each part in the alphabet \(D\) contributes one minus sign, so all
terms contributing to the indicated coefficient have the same sign.

Can we read the parts in the elementary expansion of \(\cC_{G,M}\)
directly from the sizes of trees in a forest? For related forest
expansions in type \(A\), see \cite[Theorem~3.4]{Tom} and \cite{TV}.

Let \(O\) be an acyclic orientation of \(G\). A \emph{sink} is a vertex
with no outgoing edge. At every other vertex retain one outgoing edge.
Following the retained edges leads to a sink, and the endpoints of
each retained edge lead to the same sink. Thus each component has one
sink and one fewer edge than vertices. The resulting graph is a forest
\(\mathcal F_O\). For each tree \(T\), let \(|T|\) be its number of
vertices and set \(Z_T=X\) if its sink is marked and \(Z_T=Y\) otherwise.
Write \(\operatorname{des}(O)\) for the number of arrows in the original
orientation pointing toward smaller vertices, including discarded arrows.

\begin{problem}\label{prob:intrinsic-parents}
For each section, can one choose the retained edges using only the
ordered marked graph and \(O\), without a table of target coefficients,
so that summing over all acyclic orientations gives
\begin{equation}\label{eq:forest-poirier-secthyp}
 \cC_{G,M}[X,Y;q]=\sum_O q^{\operatorname{des}(O)}
          \prod_{T\in\mathcal F_O} e_{|T|}[Z_T]\,?
\end{equation}
\end{problem}

For \(P_3\) with \(M=\{3\}\), the three orientations with a unique sink contribute
\(e_3[X]+(q+q^2)e_3[Y]\). In the remaining orientation \(1\leftarrow2\to3\),
retaining \(2\to1\) yields \(q e_2[Y]e_1[X]\), the remaining term in \eqref{path3}.

\appendix
\section{Rigidity of the two-source path sum}\label{sec:local-rigidity}\label{local:section}

Let $G$ be a natural unit interval graph on an ordered vertex set $V$ with
marked suffix $M$. Write $m_v=\ind_{\{v\in M\}}$ and
$N^+(v)=N_G^+(v)$. We prove the convolution identity \eqref{local:cocycle}
used in the proof of Theorem~\ref{thm:local}. There, induction on the
number of vertices deduces $P_{G,M}=B_{G,M}$ from this identity.

We introduce a parameter $s$ so that the two sides of the convolution
identity occur as the limits of a single path sum at infinity and zero.
Each coefficient is a rational function of $s$ over $\Q(q)$. To show
that it is constant, we group the histories at each possible pole and
sum over independent flips of certain trees. The flips preserve
the partition of path sizes and cancel every negative power in the
Laurent expansion.

\subsection{Two-source histories and their limits}

\begin{definition}\label{local:histories}
A \emph{two-source history} $\mathcal H$ assigns to each vertex $v$ a
source $f_v\in\{0,1\}$ and a positive integer $c_v$, its \emph{relative
column} within that source. We require the following conditions.
\begin{enumerate}
\item Adjacent vertices have distinct pairs $(f_v,c_v)$.
\item If $c_v>1$, some $u\in N^+(v)$ satisfies
$(f_u,c_u)=(f_v,c_v-1)$.
\item If $(f_v,c_v)=(1,1)$, then $v\in M$.
\end{enumerate}
In the decomposition \(V(G)=A\sqcup B\) of~\eqref{eq:section},
source $0$ is the ordinary source $O$ on \(B\), and source $1$ is the
difference source $D$ on \(A\). We call vertices of source $1$
\emph{flagged}. A vertex with $c_v=1$ is a \emph{root}. For $c_v>1$,
the vertex $u$ in the second condition is the \emph{parent} of $v$.
\end{definition}

The parent is unique because the later neighbors of $v$ form a clique.
Two children of the same parent would be adjacent earlier neighbors
with the same source and column. The parent edges therefore give an
admissible decreasing path cover on the vertices of each source. Write
$\lambda(\mathcal H)$ for the partition of all path sizes in the two
covers, counting vertices in each path.

The mark $m_v$ is fixed by $M$, whereas the source $f_v$ varies with
the history. Since $M$ is a suffix, a flagged path meets $M$ precisely
when its root is marked. The last condition excludes exactly the flagged
paths of weight zero in \eqref{eq:seed}.

Give the empty history weight $1$. For any history $\mathcal H$, put
\[
 t_v=s^{f_v}q^{c_v},\qquad
 \mathcal A_v=(q,sq,(qt_u)_{u\in N^+(v)}).
\]
The \emph{candidate list} $\mathcal A_v$ contains two root entries,
$q$ and $sq$, and one entry $qt_u$ for each later neighbor $u$. Over $\Q(q,s)$ its entries are distinct. Indeed, the later
neighbors have distinct pairs $(f_u,c_u)$, and each $qt_u$ corresponds
to a relative column of at least $2$. Exactly one entry equals $t_v$.
It is the root entry of source $f_v$ if $c_v=1$, and the entry of the
parent otherwise. Omit that entry from the denominator and define
\begin{equation}\label{local:weight}
 \wt(\mathcal H;q,s)=
 \prod_{v\in V}
 \frac{(1-t_v)(1-s^{-1}q^{m_v-1}t_v)
       \displaystyle\prod_{u\in N^+(v)}(1-t_v/t_u)}
      {(1-q)\displaystyle\prod_{a\in\mathcal A_v\setminus\{t_v\}}
          (1-t_v/a)}.
\end{equation}
We omit the chosen entry before specializing $s$ and retain all other
entries with their multiplicities, even when their values coincide.
Consider the sum
\begin{equation}\label{local:master}
 \cI_{G,M}(s;T)=
 \sum_{\mathcal H}\wt(\mathcal H;q,s)\,h_{\lambda(\mathcal H)}[T].
\end{equation}
Each step from a vertex to its parent decreases the relative column by one. Thus
$c_v\le |V|$, and the sum is finite.

\begin{lemma}[Endpoint limits]\label{local:endpoints}
Each coefficient of \eqref{local:master} can have finite nonzero poles only at
$s=q^r$ with $r\in\mathbb Z$. The limits at infinity and zero exist and satisfy
\begin{align}
 \cI_{G,M}(\infty;T)
   &=\bigl((D_{\mathrm{all}}P_M[T])\star H[T]\bigr)(V),\label{local:endpoint-infty}\\
 \cI_{G,M}(0;T)
   &=\bigl((D_MH[T])\star P_M[T]\bigr)(V).
       \label{local:endpoint-zero}
\end{align}
Each subset inherits its order and marking from the full graph.
\end{lemma}

\begin{proof}
At a vertex $v$, let $E$ consist of the relative columns of its later
neighbors of the same source. The candidates of this source have columns
$J=\{1\}\cup\{d+1:d\in E\}$. With $c=c_v$, we have
\[
 \frac{\prod_{d\in E}(1-q^{c-d})}
      {\prod_{a\in J\setminus\{c\}}(1-q^{c-a})}
=\phi_c(E).
\]
Indeed, canceling common indices leaves $E\setminus J=\cR(E)$ in the
numerator and $(J\setminus E)\setminus\{c\}=\cW(E)\setminus\{c\}$ in
the denominator, by \eqref{eq:corners}. The two products have the same
number of factors, so the powers of $1-q$ cancel in \eqref{eq:corner}.

Set aside the factors from edges between the two sources. At a flagged
vertex, the remaining weight is $[c_v-1+m_v]_q\phi_{c_v}(E)$ times
\[
 \frac{1-sq^{c_v}}{1-sq^{c_v-1}}.
\]
At an ordinary vertex, it is $[c_v]_q\phi_{c_v}(E)$ times
\[
 \frac{1-s^{-1}q^{c_v-1+m_v}}
      {1-s^{-1}q^{c_v-1}}.
\]
These two ratios tend to $q$ and $1$, respectively, at infinity, and to $1$ and
$q^{m_v}$ at zero. Each edge $v<u$ joining vertices of different sources contributes
the factor
\[
 \frac{1-t_v/t_u}{1-t_v/(qt_u)}.
\]
At infinity this factor tends to $q$ if the flagged vertex comes first and to $1$ if
the ordinary vertex comes first. The limits are interchanged at zero.

Let $A$ and $B$ be the sets of flagged and ordinary vertices, respectively.
At infinity and at zero, the extra factors multiply to
\[
 q^{|A|+e_G(A,B)}\qquad\text{and}\qquad
 q^{|M\cap B|+e_G(B,A)},
\]
respectively. For fixed $A,B$ the two covers can be chosen independently.
Their complete homogeneous factors multiply because $\lambda(\mathcal H)$
combines the two multisets of path sizes. Summing over covers gives
$P_{G[A],M\cap A}[T]$ on $A$ and $H_{G[B]}[T]$ on $B$, the latter by
Hikita's tableau formula \cite[Theorem~1.6]{Hikita} in the form
\eqref{eq:ordinary}. The two edge exponents place $A$ first in the
convolution at infinity and $B$ first in the convolution at zero.

Finally, each denominator factor that depends on the parameter has the form
$1-s^{\pm1}q^a$ for some integer $a$. The other factors are nonzero elements of
$\Q(q)$. This gives the asserted list of possible finite nonzero poles.
\end{proof}

\subsection{The constraint graph and the pole order}

Fix $r\in\mathbb Z$. At $s=q^r$, different candidates can coincide.
To keep track of these coincidences, group the histories by the vector
$\kappa$ of exponents in $t_v|_{s=q^r}=q^{\kappa_v}$, where
\[
 \kappa_v=c_v+rf_v.
\]
Fix a nonempty group and put $R=|r|$. To treat both signs of $r$ at
once, call the source with the smaller root exponent \emph{low} and the
other \emph{high}. For $r\ge0$ the ordinary source is low, with this
choice breaking the tie at $r=0$. For $r<0$ the flagged source is low.
Write $b_v=0$ for the low source and $b_v=1$ for the high source. Shift
all exponents so that the low root has level $1$. The resulting
\emph{effective level} of $v$ is
\begin{equation}\label{local:levels}
 k_v=\kappa_v-\min(r,0)=c_v+Rb_v.
\end{equation}
The two root entries have levels $1$ and $R+1$. When $r=0$, both
have level $1$ and $k_v=c_v$. Fixing $\kappa$ is equivalent to fixing
the level vector $k$. Once $k$ is fixed, the bits $b_v$ determine the
sources and the columns $c_v=k_v-Rb_v$.

Let $\nu_v$ count the entries of $\mathcal A_v$ equal to $t_v$ at
$s=q^r$, with multiplicities. These are the low root if $k_v=1$, the
high root if $k_v=R+1$, and the entries of all $u\in N^+(v)$ with
$k_u=k_v-1$. For $\nu_v=2$ we say that $v$ has two choices.
For $\nu_v=1$ the sole candidate forces either a parent or a root.

\begin{lemma}[Exact constraints]\label{local:constraints}
At each vertex, $1\le \nu_v\le2$. Temporarily allow unmarked flagged
roots. Histories with level vector $k$ then correspond bijectively to
bit assignments satisfying the following constraints on a graph
$\mathscr Q$ with vertex set $V$.
\begin{enumerate}
\item For each edge $vu$ of $G$ with $k_v=k_u$, add an
\emph{inequality edge} requiring $b_v\ne b_u$.
\item If the sole candidate at $v$ is a parent $u$, add an
\emph{equality edge} requiring $b_v=b_u$.
\item If the sole candidate at $v$ is a root, impose a \emph{root pin}
at $v$, fixing $b_v$ to $0$ for the low root and $1$ for the high root.
\end{enumerate}
Every component without a root pin admits exactly two complementary bit assignments.
We call the operation of complementing all bits in such a component a \emph{flip}.
Different components may be flipped independently.
\end{lemma}

\begin{proof}
Choose a reference history in the group. Its chosen entry shows that
$\nu_v\ge1$. At most two later neighbors of $v$ can lie at a given
level. Indeed, these neighbors form a clique, and two at the same level
and of the same source would also have the same relative column.

Suppose $R>0$. Every vertex at a level at most $R$ must be low, so its only candidate
is the low root or a unique low parent. At level $R+1$ the candidates are the high
root and at most one low parent at level $R$. At higher levels only parents are
possible. For $R=0$, both roots occur at level $1$, and only parents occur at higher
levels. This proves the bound on $\nu_v$.

Every history satisfies the stated constraints. Conversely, fix a bit
assignment satisfying them. When $R>0$, following the forced parent
edges from any level at most $R$ leads to a low root. Its pin forces
all vertices along the path to be low. Hence \eqref{local:levels}
gives positive relative columns.

If a vertex has two choices, their sources are opposite. Two candidate
parents are joined by an inequality edge because the later neighbors
form a clique. If a root and a parent are candidates, the root is high
and the parent is low. Two root entries already have opposite sources.
Thus each vertex has exactly one candidate of its own source.
Inequality edges exclude repetition of the same pair $(f_v,c_v)$
on adjacent vertices, so we recover a unique history satisfying the
first two conditions of Definition~\ref{local:histories}.

The reference history ensures that the constraints are consistent. Along each
equality or inequality edge, either bit determines the other. Hence one bit
determines all the bits in a connected component. A root pin fixes that bit. In the
absence of a root pin, either choice is possible independently of all other
components.
\end{proof}

To impose the last condition of Definition~\ref{local:histories}, we add
constraints called \emph{mark pins}. For $r>0$, every unmarked vertex at
level $R+1$ must be low, since the high choice would start a flagged
path. For $r=0$, every unmarked vertex at level $1$ must be ordinary.
For $r<0$, the flagged roots at level $1$ already have root pins.
An unmarked one would exclude the entire group, so our nonempty group
requires no further pins in this case.

For each component $Q$ without a root pin, choose one of its two bit assignments
before imposing any mark pins and define
\[
 g_Q(j)=\#\{v\in Q:k_v=j,\ b_v=0\}
        -\#\{v\in Q:k_v=j,\ b_v=1\}.
\]
A flip negates the sequence $g_Q$, which measures the excess of low
vertices over high vertices at each level. We call $Q$ \emph{balanced}
if $g_Q(j)=0$ for every $j$. This property is independent of the chosen
assignment. Call a tree component a \emph{good tree} if it has neither
a root pin nor a mark pin and, when $R>0$, is balanced. Let $b$ count
these trees. Their flips will supply the cancellations at $s=q^r$.

\begin{lemma}[Shape preservation]\label{local:shape}
Flipping any collection of good trees preserves both admissibility
and the partition $\lambda(\mathcal H)$.
\end{lemma}

\begin{proof}
A good tree has no pins, so we may flip it. When $R>0$, balance ensures that the
flip preserves the number of vertices of each source at every effective level. Hence
it preserves each relative column multiplicity, since a low vertex at level $j$ lies
in relative column $j$ and a high vertex at that level lies in relative column $j-R$.
When $R=0$, the relative column of each vertex is its effective level, independently
of the source. In this case no balance condition is necessary.

Across the two covers, the number of vertices in relative column $c$ equals the
number of paths with at least $c$ vertices. These column multiplicities are the parts
of the conjugate partition of $\lambda(\mathcal H)$ and hence determine the shape.
\end{proof}

We next count the vanishing factors in \eqref{local:weight}. Let $D$
be the number of vertices with $\nu_v=2$. At each such vertex, one of
the two coincident entries remains in the denominator, giving a simple
zero. Let $E$ count the inequality edges of $\mathscr Q$. These are
exactly the edges for which $1-t_v/t_u$ vanishes, again to first order.
Write $Z$ for the number of zeros contributed by the two remaining
numerator factors, $1-t_v$ and $1-s^{-1}q^{m_v-1}t_v$, which we call
the root and mark factors, respectively. We claim that
\begin{equation}\label{local:zeros}
 Z=\begin{cases}
 Z_m+Z_u,&r>0,\\
 \#\{v:k_v=R\},&r<0,\\
 \#\{v\notin M:k_v=1\},&r=0,
 \end{cases}
\end{equation}
where $Z_m=\#\{v\in M:k_v=R\}$ and $Z_u=\#\{v\notin M:k_v=R+1\}$ for $r>0$.
Thus every weight in the group has lowest Laurent exponent $-p$ at
$s=q^r$, where
\begin{equation}\label{local:pole-order}
 p=D-E-Z.
\end{equation}
In particular, if $p\le0$, each summand is already regular.

For $r>0$ the root factor never vanishes, and the mark factor becomes
$1-q^{k_v-R+m_v-1}$. It vanishes at marked vertices of level $R$
and unmarked vertices of level $R+1$. The latter are low by the mark
pins. For $r<0$, the factors become $1-q^{k_v-R}$ and
$1-q^{k_v+m_v-1}$. Only the first can vanish, since the second would
require an unmarked flagged root. For $r=0$ only an unmarked ordinary
root gives a zero. In each case the vanishing factor depends on $s$
through $s$ or $s^{-1}$ to the first power, so its zero is simple.
Each vertex counted by $Z$ lies in a component with a root pin or
carries a mark pin itself. Its source is therefore fixed.

\begin{lemma}[Bound on the pole order]\label{local:budget}
For every nonempty group of histories with the same level vector,
\[
 p\le b.
\]
\end{lemma}

\begin{proof}
For each component $Q$ of $\mathscr Q$, let $D_Q$ count its vertices
with two choices and $R_Q$ its root pins. Let $E_Q$ and $L_Q$ count its
inequality and equality edges, respectively. Each vertex with a forced
parent contributes one equality edge. Conversely, the endpoint of higher
level on an equality edge is the vertex with that forced parent.
Counting the three types of vertices gives
\[
 |Q|=D_Q+L_Q+R_Q.
\]
The cycle rank $\beta_Q=E_Q+L_Q-|Q|+1$ counts the edges outside a
spanning tree of $Q$. Substitution gives
\begin{equation}\label{local:euler}
 D_Q-E_Q=1-\beta_Q-R_Q.
\end{equation}
Thus a component with a root pin makes a nonpositive contribution to $D-E$.
A component without a root pin contributes at most one, with equality if and only
if it is a tree.

Suppose first that $R=0$. Among the trees without a root pin, those with no mark
pin are precisely the good trees. In each of the others choose a vertex with a
mark pin. These vertices are distinct and all contribute to $Z$, so
\eqref{local:euler} gives $D-E\le b+Z$.

Now suppose $R>0$. Let $U$ count the unbalanced components without a root pin,
including those with cycles or mark pins. Let $B_{\mathrm{pin}}$ count the balanced
components without a root pin that have at least one mark pin. Every remaining
component without a root pin is either a good tree or a balanced component without
pins that contains a cycle. Hence
\begin{equation}\label{local:budget-first}
 D-E\le b+U+B_{\mathrm{pin}}.
\end{equation}
It remains to prove $U+B_{\mathrm{pin}}\le Z$. We first bound the
number of low vertices at level $R+1$, then use the variation in that
number across higher levels to bound $U$.

Suppose $r>0$. Let $z_{\mathrm{pin}}$ count all vertices with a mark
pin in the $B_{\mathrm{pin}}$ balanced components. Each such component
contains at least one, so $z_{\mathrm{pin}}\ge B_{\mathrm{pin}}$.
Start with a history satisfying all pins and temporarily drop the mark
pins. Flip the $B_{\mathrm{pin}}$ components and fix the resulting bits
on them. The $z_{\mathrm{pin}}$ unmarked vertices at level $R+1$ that
were low are now high. Independently flip any of the $U$ unbalanced
components, keeping all others fixed. By Lemma~\ref{local:constraints},
each assignment still gives two path covers, even if it now contains
an unmarked flagged root.

Let $O_j$ count the low vertices at level $j$. Each marked low vertex at level $R+1$
has a later low parent at level $R$. Since $M$ is a suffix, this parent is marked.
Distinct vertices have distinct parents because the paths do not branch. There are at
most $Z_m$ possible marked parents, and at most $Z_u-z_{\mathrm{pin}}$ unmarked
vertices at level $R+1$ can be low. Thus, for every choice of flips on the $U$
unbalanced components,
\begin{equation}\label{local:histogram-boundary}
 O_{R+1}\le Z_m+Z_u-z_{\mathrm{pin}}
           \le Z-B_{\mathrm{pin}}.
\end{equation}
For $r<0$ there are no additional mark pins, so $B_{\mathrm{pin}}=0$. The low
vertices at level $R+1$ have distinct low parents at level $R$. This gives the
corresponding bound $O_{R+1}\le Z$.

For either sign of $r$, each low path contains one vertex at every level
from $1$ through its size. Consequently $O_j\ge O_{j+1}$ for every
choice of flips. All vertices of level at most $R$ are connected to a
low root with a pin. Thus each of the $U$ unbalanced components lies
entirely above level $R$.

For such a component $Q$, write $\sigma_Q=1$ for the reference assignment
used to define $g_Q$ and $\sigma_Q=-1$ for its complement. The difference
in the two low vertex counts at level $j$ is $g_Q(j)$. Hence, for
$j\ge R+1$,
\[
 O_j(\sigma)=a_j+\frac12\sum_{Q\text{ unbalanced}}\sigma_Qg_Q(j).
\]
The sum runs over the $U$ components, and $a_j$ is the average of
$O_j$ over the independent signs. For the boundary inequality only,
set $a_R=Z-B_{\mathrm{pin}}$ and $g_Q(R)=0$. The bounds above give
$a_R\ge O_{R+1}(\sigma)$ for all signs. For $j\ge R+1$, we likewise
have $O_j(\sigma)\ge O_{j+1}(\sigma)$. In each inequality we may choose
the sign of every term independently to minimize the difference.
This gives, for all $j\ge R$,
\[
 a_j-a_{j+1}\ge
 \frac12\sum_Q|g_Q(j)-g_Q(j+1)|.
\]
All the sequences vanish above the highest level. Summing these inequalities from
$j=R$ and telescoping gives
\[
 Z-B_{\mathrm{pin}}\ge
 \frac12\sum_Q\sum_{j\ge R}|g_Q(j)-g_Q(j+1)|\ge U.
\]
The last inequality follows because a nonzero integer sequence of finite support that
vanishes at both endpoints has total variation at least two. Together with
\eqref{local:budget-first} and \eqref{local:pole-order}, this proves $p\le b$.
\end{proof}

\Needspace{6\baselineskip}
\subsection{Cancellation of poles and the convolution identity}

\begin{lemma}[Cancellation at \(s=q^r\)]\label{local:cancellation}
For each $r\in\mathbb Z$, the sum of the weights of histories with
a fixed level vector and a fixed shape is regular at $s=q^r$.
\end{lemma}

\begin{proof}
Start with a history of the prescribed level vector and shape. Fix the
bits outside its $b$ good trees. Lemmas~\ref{local:constraints}
and~\ref{local:shape} show that the remaining choices give exactly $2^b$
histories, all of the same shape. Index this cube by signs
$\sigma_Q\in\{\pm1\}$, with $+1$ for the original assignment on $Q$
and $-1$ for its flip. Introduce the formal parameter $z$ by
\[
 s=q^r\exp(z).
\]
Since $s-q^r=q^r z+O(z^2)$, this change of parameter preserves the
order of a zero or pole. The fixed exponents $\kappa_v$ give
$t_v=q^{\kappa_v}\exp(f_vz)$. Outside the good trees, $f_v$ is fixed.
On a good tree $Q$ it is $(1+\sigma_Q)/2$ or $(1-\sigma_Q)/2$.
Each factor of \eqref{local:weight} thus has the form $1-A\exp(az)$,
where $A$ is a power of $q$ independent of the signs and $a$ is
affine-linear in them.

The only subtlety is the omitted denominator entry at a vertex with
two choices. Each entry distinct from $t_v$ at $s=q^r$ retains its
index throughout the cube. Of the two coincident entries the one
left in the denominator always belongs to the opposite source. Its
factor is therefore $1-\exp((2f_v-1)z)$, regardless of which entry
was omitted. This is why the candidate list retains multiplicities.

For $A\ne1$, divide the factor by $1-A$. For $A=1$ we have $a=\pm1$
at every point of the cube, so divide by the leading term $-az$.
In both cases the resulting series has constant coefficient $1$, and
its coefficient of $z^j$ is a polynomial of total degree at most $j$
in the signs. For $A=1$, for instance, that coefficient is
$a^j/(j+1)!$. Products preserve this bound because degrees and orders
add. The recurrence for the coefficients of a reciprocal series shows
that reciprocals preserve it as well.

Now consider the leading terms removed in these divisions.
The nonzero constant terms are independent of the signs. The $Z$ zeros
from the root and mark factors also have fixed leading terms because
their vertices have fixed sources. Flipping a good tree $Q$ changes
the signs of exactly $E_Q$ leading terms in the numerator, from its
inequality edges, and $D_Q$ in the denominator, from its vertices with
two choices. Each changed term is $\pm z$. Since
$D_Q-E_Q=1$ by \eqref{local:euler}, the leading coefficient of the
weight changes sign under every flip. Thus for some nonzero
$C\in\Q(q)$ independent of $\sigma$ we obtain
\begin{equation}\label{local:cube-expansion}
 \wt(\mathcal H(\sigma);q,q^r\exp(z))
 =Cz^{-p}\left(\prod_{Q\text{ good}}\sigma_Q\right)
       \sum_{j\ge0}z^j A_j(\sigma),
 \qquad \deg A_j\le j.
\end{equation}
A polynomial $A_j$ can involve several signs at once. If $j<b$,
however, each monomial omits at least one sign. After multiplication
by $\prod_Q\sigma_Q$, the two choices of that missing sign give
opposite contributions. Hence the sum over the cube vanishes for $j<b$.

A negative Laurent power in \eqref{local:cube-expansion} requires
$j<p$. By Lemma~\ref{local:budget}, $p\le b$, so all such powers cancel.
The shape factor is constant on each cube. Partitioning the histories
into cubes by their bits outside the good trees proves regularity
separately for each shape.
\end{proof}

\begin{theorem}[Rigidity]\label{local:rigidity}
The sum $\cI_{G,M}(s;T)$ is independent of $s$. Consequently, the
following identity of families holds on every subset of $V$.
\begin{equation}\label{local:cocycle}
 (D_{\mathrm{all}}P_M[T])\star H[T]=(D_MH[T])\star P_M[T].
\end{equation}
\end{theorem}

\begin{proof}
Each coefficient in the complete homogeneous basis is a rational
function of $s$ over $\Q(q)$. Lemma~\ref{local:endpoints} identifies
all possible finite nonzero poles, and Lemma~\ref{local:cancellation}
shows that they are removable. The limit at zero is finite as well.
Thus each coefficient is a polynomial in $s$, and its finite limit at
infinity forces it to be constant. Equating \eqref{local:endpoint-infty}
and \eqref{local:endpoint-zero} gives \eqref{local:cocycle}. The same
argument applies on every induced subgraph because the inherited marks
still form a suffix.
\end{proof}

\section{Canonical ideals and the character map}\label{app:canon}
To prove Main Theorem~\ref{main:uniqueness}, we construct one lower ideal
for each conjugacy class of $W_n$. Their characters give a nonsingular
$p_2(n)\times p_2(n)$ minor of the multiplicity matrix at $q=1$.
This makes the bound in Proposition~\ref{rank:upper-bound} sharp and
gives a basis over $\Q(q)$ as well.

\subsection{Construction of the canonical ideals}\label{sec:canonical}

A cycle is positive or negative according to the product of its
coordinate signs. The \emph{signed cycle type} of a signed permutation
is the bipartition $C=(\alpha,\mu)$ listing the lengths of the positive cycles
in $\alpha$ and of the negative cycles in $\mu$. We use $C$ also for
the corresponding conjugacy class of $W_n$.

For the construction only, take the simple reflections to be the sign
change in the first coordinate and the adjacent transpositions. Write
a signed permutation $w$ in \emph{window notation} as
$(w(1),\ldots,w(n))$, using $-i$ for $\bar i$ and extending by
$w(-i)=-w(i)$. We use the ordinary order of signed integers in this
convention.

First construct the negative block $w_\mu$. List the parts of $\mu$
as $d_1\le\cdots\le d_r$ and put $m=|\mu|$. Draw left-justified rows
of these lengths from top to bottom. Fill the columns from left to right,
each from top to bottom, with $1,\ldots,m$. Let $z_i$ be the final
entry in row $i$ and list the other entries as
$c_1<\cdots<c_{m-r}$. The window of $w_\mu$ is
\[
 (-z_1,\ldots,-z_r,c_1,\ldots,c_{m-r}).
\]
For each part $a$ of $\alpha$ in decreasing order, append the rotation
$(a,1,\ldots,a-1)$, adding the number of entries already present to
each entry of the rotation. Conjugate the resulting signed permutation
by $\rho(i)=\operatorname{sgn}(i)(n+1-|i|)$ to return to the simple
system of Section~\ref{sec:cohomology}. Call this element $w_C$.
Writing $\le_{\mathrm{Br}}$ for Bruhat order in the original system,
define
\begin{equation}
 I_C=\{\beta\in\Phi^+(C_n):s_\beta\leq_{\mathrm{Br}}w_C\}.
 \label{rank:canonical}
\end{equation}
Here $x\le_{\mathrm{Br}}w$ means that a reduced expression for $w$
contains one for $x$ as a subword. Recall that the Coxeter length
$\ell(w)$ is the number of simple reflections in a reduced expression,
equivalently the number of positive roots sent to negative roots.
We call $w$ \emph{smooth} if the Schubert variety
$X_w=\overline{BwB/B}\subseteq G_{\mathrm{alg}}/B$ is smooth.

We will use the character formula of Brosnan, Hong, and Lee for smooth
elements \cite[Theorem~4.4, Corollary~C, and equation~(8.1)]{BHL}.
Hong, Lee, and Lee \cite[Theorem~1.2]{HLL} classify the Hessenberg
spaces in types $B,C,D$ arising from tangent spaces to smooth Schubert
varieties at the identity flag. For the minor we need a smooth element
of minimum length in each class. We first verify these two properties
and then use the tangent space at the identity to show that $I_C$ is a
lower ideal.

\begin{proposition}
\label{rank:smooth-minimal}
The element $w_C$ defined before \eqref{rank:canonical} has signed cycle type $C$,
attains the minimum Coxeter length in its conjugacy class, and indexes a smooth
Schubert variety.
\end{proposition}

\begin{proof}
Work first with the sign change in the first coordinate. In the diagram
of $\mu$, sending each entry outside the first column to its immediate
left neighbor preserves order and has image $\{c_1,\ldots,c_{m-r}\}$.
The first column contains $1,\ldots,r$. Thus $w_\mu$ sends each
first-column entry $i$ to $-z_i$ and every other entry to its left
neighbor. Each row gives one negative cycle of the prescribed length,
and the appended rotations give the positive cycles.

In this convention, counting the long, difference, and sum roots
sent to negative roots gives the length of a window $(w_1,\ldots,w_m)$ as
\[
 \ell(w)=\#\{i:w_i<0\}+\#\{i<j:w_i>w_j\}
                        +\#\{i<j:w_i+w_j<0\}.
\]
Since $z_1<\cdots<z_r$, the first two counts for $w_\mu$ are $r$ and
$\binom r2$. The third counts all pairs of negative entries and, for
each $-z_i$, the $z_i-i$ positive entries smaller than $z_i$. Thus it
is $\binom r2+\sum_i(z_i-i)$. The first $d_i$ columns contain
$\sum_j\min(d_i,d_j)$ boxes, of which $r-i$ occur after $z_i$ in its
column. Substituting $z_i=\sum_j\min(d_i,d_j)-(r-i)$ yields
\begin{equation}
 \ell(w_\mu)=\sum_i d_i+2\sum_{i<j}\min(d_i,d_j).
 \label{rank:minimum-length}
\end{equation}
Each appended rotation of size $a$ contributes $a-1$ to the length,
and there are no inversions between blocks. Since $d_1\le\cdots\le d_r$,
\eqref{rank:minimum-length} gives the total length
\[
 n-\ell(\alpha)+2\sum_{i=1}^r(r-i)d_i.
\]
The Coxeter systems of types $B_n$ and $C_n$ are identical. Hence this
is the minimum length in $C$ by Hart and Rowley~\cite[Corollary~3.4]{HR},
with $\nu_C=r$, $z_C=r+\ell(\alpha)$, and $\lambda_i=d_i$ for
$1\le i\le r$ in their notation.

For smoothness, read $w_\mu$ as an ordinary permutation of the alphabet
$-m<\cdots<-1<1<\cdots<m$. Its values form the three consecutive runs
\[
 (-c_{m-r},\ldots,-c_1)\ \big|\
 (z_r,\ldots,z_1,-z_1,\ldots,-z_r)\ \big|\
 (c_1,\ldots,c_{m-r}),
\]
which are increasing, decreasing, and increasing, respectively. Both
patterns $3412$ and $4231$ change direction twice. A subsequence
contained in two consecutive runs changes direction at most once,
so an occurrence would meet both outer runs. Its first value would
then be negative and its last positive, whereas both patterns require
the first value to exceed the last. Avoidance on the full signed
alphabet implies smoothness in type $C$
\cite[Propositions~3.1--3.2]{Skandera}.

Each positive rotation also avoids the two patterns, since its entries
after the first increase. The blocks determine a standard Levi subgroup
with a type $C$ factor for the negative block and type $A$ factors for
the rotations, omitting empty blocks. In its flag variety the Schubert
variety is a product of the smooth factors just described. The closed
embedding into the full flag variety identifies this product with
the Schubert variety for the concatenated window. Conjugation by $\rho$
identifies the two simple systems and preserves cycle type, length,
and smoothness. This proves all three assertions for $w_C$.
\end{proof}

\subsection{The character minor at \texorpdfstring{\(q=1\)}{q = 1}}
Let $w=w_C$. In the notation of Hong, Lee, and Lee, \eqref{rank:canonical}
gives $I_C=\Phi(w)$. By Proposition~\ref{rank:smooth-minimal}, $X_w$
is smooth. Since $G_{\mathrm{alg}}$ has no factor of type $G_2$,
Carrell's theorem as stated in \cite[Theorem~2.1]{HLL} shows that
$I_C$ is a lower root ideal and that
\[
 T_{eB}X_w=\bigoplus_{\beta\in I_C}\mathfrak g_{-\beta}
 \subseteq\mathfrak g/\mathfrak b.
\]
Its inverse image $H_w$ under $\mathfrak g\to\mathfrak g/\mathfrak b$
is therefore $\mathfrak H_{I_C}$.

Write $\chi_I(q)$ for the graded character of the dot action on $V_I$,
so $\ch\chi_I(q)=F_I^C$. Let $\operatorname{Irr}W$ be the set of
irreducible characters of $W=W_n$. For $\psi\in\operatorname{Irr}W$,
write $\psi_t$ for the corresponding character of the equal-parameter
Hecke algebra, with $t$ the square root of its parameter. On the
standard basis elements $T_x$, we have
$\psi_t(T_x)\in\mathbb C[t,t^{-1}]$ and
$\psi_t(T_x)|_{t=1}=\psi(x)$
\cite[\S\S15, 20.3 and Proposition~20.6(a)]{Lusztig}.
Since $X_{w_C}$ is smooth, the Kazhdan--Lusztig polynomials
$P_{v,w_C}$ equal $1$ for all $v\le_{\mathrm{Br}}w_C$.
The normalized Hecke element therefore specializes at $t=1$ to the
sum over this Bruhat interval, with no additional length factor.
The smooth character formula gives
\begin{equation}
 \chi_{I_C}(1)=
 \sum_{\lambda,\psi\in\operatorname{Irr}W}
 \psi\!\left(\sum_{v\leq_{\mathrm{Br}}w_C}v\right)
       \{\lambda,\psi\}\,\lambda.
 \label{rank:BHL}
\end{equation}
Here $\psi$ acts linearly on the group algebra, and $\{\ ,\ \}$
denotes Lusztig's Fourier pairing. We need the nonsingularity of
its restriction to $\operatorname{Irr}W$.

The pairing is block diagonal with blocks indexed by Lusztig families.
In types $B$ and $C$, a symbol is represented by an unordered pair of
strictly increasing rows of nonnegative integers, up to simultaneous
shift. A shift adds one to every entry and inserts zero at the start
of each row. Within a family, choose representatives with the same
multiset of entries across the two rows. Let $Z$ be the set of entries
common to both rows and $E$ the set of entries occurring only once.
Write $|E|=2d+1$.
The ordinary Weyl group characters correspond to symbols of defect one,
meaning that the row lengths differ by one. These symbols are in
bijection with the $d$-subsets $U$ of $E$. The shorter and longer rows
are $Z\cup U$ and $Z\cup(E\setminus U)$, respectively.
Let $U_0$ correspond to the special symbol of the family, whose
two rows interlace.
For two characters indexed by $U,V$, the Fourier block has entries
\[
 2^{-d}(-1)^{|(U\mathbin{\triangle} U_0)
                   \cap(V\mathbin{\triangle} U_0)|},
 \qquad |U|=|V|=d.
\]
For $d\ge1$, this is Shoji's symbol formula
\cite[Sections~4.1--4.2, equation~(4.2.1), and Section~7.1]{Shoji}.
For $d=0$, the family contains one Weyl group character $\lambda$.
Take $w=e$, so $H_e=\mathfrak b$ and the regular semisimple Hessenberg
variety consists of points indexed by $W$. Its degree-zero cohomology
carries the regular representation under \eqref{geom:dot}. Comparing
the coefficient of $\lambda$ in \eqref{rank:BHL} and using the
orthogonality of distinct families gives
$\{\lambda,\lambda\}\dim\lambda=\dim\lambda$.
Thus the formula also holds for $d=0$, with block $(1)$.

Multiply the row and column indexed by $U$ by $(-1)^{|U\cap U_0|}$
for every $U$. Expanding the symmetric differences modulo two leaves
the following matrix up to the nonzero scalar $(-1)^d2^{-d}$.

\begin{lemma}
\label{rank:Fourier-minor}
If $|E|=2d+1$, the matrix
$M_{UV}=(-1)^{|U\cap V|}$, indexed by the $d$-subsets of $E$,
is nonsingular over $\Q$.
\end{lemma}

\begin{proof}
View $M$ as an operator on functions of the $d$-subsets $U$ of $E$.
For $T\subseteq E$, set $f_T(U)=\ind_{\{T\subseteq U\}}$.
Let $L_j$ be the span of these functions for $|T|\le j$, with
$L_{-1}=0$. Fix $|T|=j\le d$, put $e=d-j$ and $k=|U\cap T|$.
To form a $d$-subset $V\supseteq T$, choose $e$ more elements,
assigning weight $-1$ to each choice in $U\setminus T$ and $1$ to
each choice outside $U\cup T$. This gives
\[
 (Mf_T)(U)=g(k)
   =(-1)^k[x^e](1-x)^{d-k}(1+x)^{d+1-j+k}.
\]
Let $\Delta g(k)=g(k+1)-g(k)$ be the forward difference.
Newton's formula and a count of subsets of $U\cap T$ give
\[
 g(k)=\sum_{i=0}^j\Delta^i g(0)\binom{k}{i},
\qquad \binom{k}{i}=\sum_{\substack{S\subseteq T\\|S|=i}}f_S(U).
\]
Thus $M$ preserves $L_j$ and acts on $L_j/L_{j-1}$ by
$\Delta^j g(0)$. Before coefficient extraction, the expression for
$g(k)$ is geometric in $k$ with ratio $-(1+x)/(1-x)$. Each forward
difference multiplies it by $-2/(1-x)$. Hence
\[
 \Delta^jg(0)=(-2)^j[x^e](1-x^2)^e(1+x)
     =(-2)^j(-1)^{\lfloor e/2\rfloor}
          \binom{e}{\lfloor e/2\rfloor}\ne0.
\]
For $|T|=d$, the function $f_T$ is the indicator of the single point $T$.
Thus $L_d$ is the full function space. Invertibility on every successive
quotient proves the claim.
\end{proof}

\begin{proposition}
\label{rank:canonical-minor}
The matrix whose $(C,\lambda)$ entry is the multiplicity of the
irreducible character $\lambda$ in $\chi_{I_C}(1)$ is nonsingular.
In particular, the canonical ideals are pairwise distinct.
\end{proposition}

\begin{proof}
For conjugacy classes $C,D$, let $A_{CD}=|D\cap[e,w_C]|$, where
$[e,w_C]$ is a Bruhat interval. Write $X_{D\psi}=\psi(D)$ for the
character table and set $\mathsf F_{\psi\lambda}=\{\lambda,\psi\}$.
Grouping the interval sum in \eqref{rank:BHL} by conjugacy class
factors the multiplicity matrix as $AX\mathsf F$.

Order the classes by increasing minimum length. For
$v<_{\mathrm{Br}}w_C$, the class of $v$ has minimum length at most
$\ell(v)<\ell(w_C)$. Since $w_C$ has minimum length in $C$, it is
the only element of the interval belonging to a class of that minimum
length. Thus $A$ is lower unitriangular, with identity blocks for ties.
Character orthogonality makes $X$ invertible, and
Lemma~\ref{rank:Fourier-minor} gives the invertibility of each block of
$\mathsf F$. The product is nonsingular. In particular no two ideals
can coincide, since equal ideals give identical rows.
\end{proof}

As in Main Theorem~\ref{main:uniqueness}, take $\Bbbk=\Q(q)$ for formal
$q$, or $\Bbbk=\Q$ at $q=1$. Let $R_{\Bbbk}(W(C_n))$ be the
$\Bbbk$-vector space with basis the irreducible characters of $W(C_n)$.

\begin{theorem}[Rank equality and canonical uniqueness]
\label{rank:uniqueness}
For every $n\geq0$, the character map induces an isomorphism
\[
 \mathcal Q_n({\Bbbk})\ \longrightarrow\ R_{\Bbbk}(W(C_n)),
 \qquad [I]\longmapsto\chi_I(q),
\]
where $\chi_I(q)$ is the graded character corresponding to $F_I^C$.
In particular,
\[
 \dim_{\Bbbk}\mathcal Q_n({\Bbbk})=\dim_{\Bbbk}\ker\mathsf R_n(q)=p_2(n).
\]
The classes $[I_C]$, indexed by bipartitions of $n$, form a basis of
$\mathcal Q_n(\Bbbk)$. Equivalently, restriction to the canonical ideals
induces an isomorphism
\[
 \ker\mathsf R_n(q)\ \longrightarrow\ {\Bbbk}^{\{C\}},
 \qquad f\longmapsto(f(I_C))_C.
\]
No smaller set of ideal coordinates suffices to determine every scalar solution.
\end{theorem}

\begin{proof}
Let $N_n=|\mathfrak I_n|$ be the number of lower ideals. Write
$\mathsf H_n(q)_{I,\lambda}$ for the multiplicity of $\lambda$ in
$\chi_I(q)$. By Proposition~\ref{rank:actual-laws}, each column
satisfies the basic and 4T relations. With the relation matrix of
Section~\ref{sec:two-relations}, this gives $\mathsf R_n(q)\mathsf H_n(q)=0$.
At $q=1$, Propositions~\ref{rank:upper-bound}
and~\ref{rank:canonical-minor} give
\[
 p_2(n)\leq\operatorname{rank}\mathsf H_n(1)
 \leq\dim\ker\mathsf R_n(1)\leq p_2(n).
\]
Thus the canonical minor of $\mathsf H_n(q)$ and some minor of
$\mathsf R_n(q)$ of size $N_n-p_2(n)$ are nonzero at $q=1$, with
the empty minor taken to be $1$. Both remain nonzero over $\Q(q)$.
Their rank bounds, together with $\mathsf R_n(q)\mathsf H_n(q)=0$,
force the same equalities over this field. In either case the column
space of $\mathsf H_n(q)$ equals $\ker\mathsf R_n(q)$.
Taking orthogonal complements in $\Bbbk^{N_n}$ gives
\[
 \ker(\mathsf H_n(q)^{\mathsf T})=\operatorname{rowspan}\mathsf R_n(q).
\]
The left side is the kernel of the character map on the vector space
spanned by all ideals. The right side is the relation space defining
$\mathcal Q_n(\Bbbk)$. Thus the induced map is injective, and both
spaces have dimension $p_2(n)$.

The submatrix $\mathsf B_n(q)$ of canonical rows of $\mathsf H_n(q)$
is invertible, so the classes $[I_C]$ form a basis. For prescribed
values $b=(b_C)_C$ on the canonical ideals, the unique extension is
$\mathsf H_n(q)\mathsf B_n(q)^{-1}b$. Fewer than $p_2(n)$ coordinates
cannot determine a solution space of dimension $p_2(n)$.
\end{proof}

This proves Main Theorem~\ref{main:uniqueness}. The vector-valued case
follows by applying the scalar result in each coordinate.

\Needspace{29\baselineskip}
\section*{Formalization and computational tools}
\label{sec:formalization}
The accompanying Lean~4 development \cite{Lean4,Mathlib} formalizes
selected parts of the proofs. In the cohomological model, it assumes
the realization of the dot action, the geometric and representation-theoretic
inputs to the modular laws, and the ambient index formula.
The earlier formal proof of Main Theorem~\ref{main:uniqueness} also
assumes the character data for smooth elements used in the canonical
minor. For Lemma~\ref{geom:sector}, Lean derives the Hilbert series of
the internal splines from the ambient index formula and triangular
bounds, then proves that \eqref{geom:sector-map} is surjective in
each degree.

Assuming the ordinary type~\(A\) evaluation on finite alphabets, the
combined development proves the weighted coproduct formula and the
local and global comparison identities for marked graphs. It verifies
the reflected coloring formula of Main Theorem~\ref{main:signed}
for every pair of finite palettes. A separate formal argument verifies
the local path identity on every induced subgraph.

For Main Theorem~\ref{main:witness} and Corollary~\ref{signedfund},
Lean verifies the signed permutation sum and both rules for merging
lists on finite alphabets, using the same word data throughout.
These arguments assume the results on walls in \cite[Section~4]{OAI}
and take the unmarked bijections, their energy law, and the finite
enumerations as parameters. The written proof identifies these data
with the construction and ordering in \cite[Section~6]{OAI} and
justifies the passage to infinitely many variables. Both steps lie
outside the formal verification.

For Lemma~\ref{lem:dictionary}, Lean verifies \eqref{eq:dictionary}
for the selected finite graph in the quotient by the squares of the
vertex generators. It proves \eqref{eq:path-conjugation} for the path
model under the coproduct, order, and suffix hypotheses, assuming
that the edge and mark data agree and that the coefficient map sends
\(q\) to \(v^2\). The identification of the path family with
\(H\), the construction of this coefficient map into \(\mathbb K\),
and the embedding of the quotient for the selected graph into the
ambient quotient lie outside this verification.

\smallskip\noindent\emph{Use of computational tools.}\enspace
ChatGPT and Codex assisted with mathematical arguments, formalization,
literature comparisons, manuscript preparation, diagrams, and finite
calculations. The authors are responsible for the statements and proofs.

\section*{Acknowledgments}
S.~J.~Lee was supported by the National Research Foundation of Korea
(NRF) grant funded by the Korean government (MSIT) \mbox{(No.0450-20240021)}.

\end{document}